\documentclass[11pt]{article}
\usepackage{epsfig,epsfig}
\usepackage{epstopdf}
\usepackage{amsmath}
\usepackage{mathrsfs}
\usepackage{bm}
\usepackage{amssymb}
\usepackage{booktabs}
\usepackage{color}
\usepackage{multirow}
\usepackage{graphicx}
\usepackage{subfigure}
\usepackage{enumerate}
\usepackage{float}
\usepackage{appendix}
\usepackage{tikz}
\usetikzlibrary{calc}
\usetikzlibrary{matrix}
\usepackage[linesnumbered,ruled,vlined]{algorithm2e}
\usepackage{lineno}
\usepackage{srcltx,graphicx}

\usepackage{indentfirst}

\newtheorem{thm}{Theorem}[section]
\newtheorem{prop}[thm]{Proposition}

\newtheorem{proof}[thm]{Proof}

\newtheorem{rem}[thm]{Remark}
\newtheorem{example}[thm]{Example}

\newcommand{\beq}{\begin{equation}}
\newcommand{\eeq}{\end{equation}}

\usepackage{hyperref}

\numberwithin{equation}{section} \topmargin=-2cm \oddsidemargin=1cm
\begin{document}
\baselineskip=1.5pc

\title{
\textbf{A fifth-order conservative Hermite WENO remapping method based on pseudo-time PDEs on deforming meshes}
\footnote{K. Zhang and J. Qiu were partially supported by National Key R\&D Program of China (No. 2022YFA1004500). M. Zhang was supported in part by the National Natural Science Foundation of China (Grant Number: 12301493). The computational resources were partially supported by High-performance Computing Platform of Peking University.}
}

\author{
Kexin Zhang\footnote{School of Mathematical Sciences, Xiamen University, Xiamen, Fujian 361005, China. Email: zhangkexin0707@stu.xmu.edu.cn.},~
Min Zhang\footnote{Corresponding author. National Engineering Laboratory for Big Data Analysis and Applications, Peking University, Beijing, 100871, China. Chongqing Research Institute of Big Data, Peking University, Chongqing, 401121, China. Email: minzhang@pku.edu.cn.},~
and~
Jianxian Qiu\footnote{Corresponding author. School of Mathematical Sciences and Fujian Provincial Key Laboratory of Mathematical Modeling and High-Performance Scientific Computing, Xiamen University, Xiamen, Fujian 361005, China. Email: jxqiu@xmu.edu.cn.}
}

\date{}
\maketitle

\begin{abstract}
In this paper, we develop a fifth-order conservative Hermite
weighted essentially non-oscillatory (HWENO) remapping method based on the numerical solution of pseudo-time partial differential equations (PDEs) on deforming meshes with identical connectivity.
By regarding the old and new meshes as the initial and final
configurations of a continuously deforming mesh, the remapping of the cell averages and its spatial derivatives is accomplished simultaneously within a finite volume framework, without explicitly computing the intersections
between the old and new cells. 
Compact fifth-order derivative-based HWENO reconstructions
are developed on one-dimensional nonuniform meshes and
two-dimensional quadrilateral meshes, employing stencils
consisting of only three and nine cells, respectively.
A linear scaling positivity-preserving limiter is incorporated in conjunction with a suitable pseudo-time step restriction.
As an application, the proposed remapping method is
incorporated into a rezoning moving mesh HWENO (RMM-HWENO)
method for hyperbolic conservation laws, in which a common
HWENO reconstruction is employed in both the remapping
and physical evolution stages.
Extensive numerical experiments are conducted to examine
the accuracy, conservation, non-oscillatory performance,
and positivity-preserving property of the proposed remapping
method, as well as the capability of the resulting RMM-HWENO
method to resolve complex flow structures.
\end{abstract}

\vspace{5pt}



\normalsize \vskip 0.2in
\newpage


\section{Introduction}
\label{sec:Introduction}

Solutions to hyperbolic conservation laws often develop discontinuities and complicated local structures, such as shock waves, contact discontinuities, and sharp gradients, posing considerable challenges to the design of high-order numerical methods.
Adaptive moving mesh methods provide an effective means of resolving such structures by dynamically redistributing mesh points according to the features of the underlying solution, without increasing the total number of mesh points \cite{HuangRussell2011}.
Among various moving mesh approaches, we are particularly interested in the rezoning moving mesh (RMM) method, which typically consists of three steps: mesh redistribution, solution remapping from the old mesh to the new one, and numerical solution of the physical equations on the new mesh \cite{ZhangZhangQiu2026,Zhangmin2020-MMPPDG-RTE}.
A major advantage of the RMM approach is that it decouples mesh movement from the discretization of the physical equations, allowing numerical techniques for each step to be developed relatively independently.
Within this framework, the remapping procedure serves as an essential link between mesh adaptation and physical evolution, and its accuracy, conservation, robustness, and positivity-preserving property are crucial to the overall performance of the moving mesh method.

Depending on the underlying mechanism of solution transfer and the geometric relationship between the old and new meshes, conservative remapping methods can be broadly classified into three categories: swept-based (or flux-based), intersection-based, and pseudo-time-PDE-based methods. 
Swept-based methods accomplish the transfer of solution information through numerical fluxes associated with the regions swept by moving cell interfaces. Representative developments include the incremental remapping
method of Dukowicz and Baumgardner \cite{DukowiczBaumgardner2000},
the linearity- and bound-preserving remapping method of Kucharik et al. \cite{KucharikShashkovWendroff2003}, and the high-order remapping method for discontinuous Galerkin (DG) schemes of Lipnikov and Morgan \cite{Lipnikov2019}.
These methods typically require identical mesh connectivity and relatively small mesh deformation. 
Intersection-based methods, in contrast, obtain the solution
information on the new mesh by integrating reconstructed functions over the overlapping regions between the old and new cells.
Following the pioneering work of Dukowicz \cite{Dukowicz1984}
and its subsequent development by Dukowicz and Kodis
\cite{DukowiczKodis1987}, considerable efforts have been devoted to incorporating high-order essentially non-oscillatory (ENO) \cite{ChengShu2008}, weighted ENO (WENO)
\cite{Lei2021,LeiChengShu2022-3D}, and, more recently, Hermite WENO (HWENO) \cite{ZhangZhangQiu2026} reconstructions into this remapping framework.
Although intersection-based methods accommodate meshes with
different connectivities, the explicit construction of intersection regions may introduce considerable geometric complexity and computational overhead, particularly in higher dimensions.
For meshes with identical connectivity, an alternative approach is to formulate the remapping problem as the numerical solution of a PDE on a continuously deforming mesh in pseudo-time, thereby avoiding explicit mesh intersection calculations
\cite{Zhangmin2020-MMPPDG-RTE,GuLiChengShu2023}.

The basic idea of pseudo-time-PDE-based remapping is to regard the old and new meshes as the initial and final configurations of a moving mesh over a pseudo-time interval.
Although the underlying function remains unchanged in physical space during the remapping process, its numerical representation evolves with the deformation of the computational mesh.
The remapping problem can thus be reformulated as the numerical solution of a simple time-dependent PDE on a moving mesh.
Early developments of this approach can be found in the moving mesh finite element method of Li et al. \cite{LiTangZhang2001}, the conservative interpolation scheme for moving mesh finite volume methods of Tang and Tang \cite{TangTang2003}, and the second-order conservative interpolation scheme for moving mesh DG methods of Li and Tang \cite{LiTang2006}.
To accommodate larger mesh deformations, Zhang et al.
\cite{Zhangmin2020-MMPPDG-RTE} developed a high-order conservative DG-interpolation method employing multiple pseudo-time steps, with particular attention to the geometric conservation law and positivity preservation.
The resulting interpolation method was successfully incorporated into a rezoning moving mesh DG method for radiative transfer equations.
Within the finite volume framework, Gu et al.
\cite{GuLiChengShu2023} developed a high-order positivity-preserving conservative remapping method by employing multi-resolution WENO (MRWENO) reconstruction.
These developments provide a solid foundation for high-order
remapping on deforming meshes.
When employing Hermite-type finite volume discretizations,
however, the remapping procedure must transfer not only the
cell averages of the solution but also the additional Hermite information required for subsequent high-order reconstruction.

Hermite weighted essentially non-oscillatory (HWENO) schemes, originating from the weighted essentially non-oscillatory (WENO) framework, provide an attractive approach to constructing compact high-order numerical methods for hyperbolic conservation laws.
Since the pioneering work of Liu et al. \cite{LiuOsherChan1994} and the subsequent development by Jiang and Shu \cite{JiangShu1996}, WENO schemes have been extensively studied and successfully applied to a wide range of problems; see \cite{Shu2020} and the references therein.
Unlike conventional finite volume WENO schemes, which rely solely on cell averages in spatial reconstruction, HWENO schemes incorporate additional information, such as derivatives or first-order moments of the solution, thereby achieving the same order of accuracy on more compact stencils.
The original HWENO schemes were developed by Qiu and Shu
\cite{QiuShu2004,QiuShu2005} for one- and two-dimensional
hyperbolic conservation laws.
Inspired by the developments of multi-resolution WENO schemes \cite{ZhuShu2018,ZhuShu2019}, Zhao and Qiu \cite{ZhaoQiu2020} constructed an HWENO scheme allowing arbitrary positive linear weights with a unit sum, which considerably simplifies the determination of linear weights.
Despite these attractive features, the use of additional Hermite information also poses challenges to the robustness of HWENO schemes, since derivatives or first-order moments may become unreliable near discontinuities.
To alleviate this difficulty, Zhao et al. \cite{ZhaoChenQiu2020} introduced a hybrid HWENO scheme in which the first-order moments in troubled cells are modified prior to spatial reconstruction.
Related limiting strategies have also been incorporated into
subsequent finite volume and finite difference HWENO schemes
\cite{ZhaoQiu2020,Zhangmin2023-FDHWENO}.
These developments highlight the importance of appropriately
controlling the additional Hermite information while retaining the compactness and high-order accuracy of HWENO reconstruction.

Another important issue in the development of HWENO schemes
is the unification of reconstruction stencils. Many earlier HWENO schemes employ different sets of stencils
for the discretization of the governing and derived equations \cite{QiuShu2004,QiuShu2005} or require an additional reconstruction procedure for limiting the Hermite information \cite{ZhaoChenQiu2020,ZhaoQiu2020}, resulting in increased algorithmic complexity.
To simplify the reconstruction procedure, Li et al.
\cite{LiShuQiu2021} developed multi-resolution HWENO schemes
in which the influence of derivative information is controlled through hierarchical stencils and the associated nonlinear weights.
More recently, Fan et al. \cite{FanQiuZhao2025} proposed a
fifth-order moment-based HWENO scheme with unified stencils
(HWENO-U), in which the first-order moments are modified during time discretization by reusing the information obtained from spatial reconstruction.
The modification serves both to suppress spurious oscillations and to enhance the stability of the scheme.
Along a related line, Chen and Zhao \cite{ChenZhao2026}
developed a fifth-order derivative-based finite volume HWENO
scheme with unified stencils.
Consequently, spatial discretization and Hermite information
modification can be accomplished within a common reconstruction framework.
These recent advances offer a promising basis for extending
compact HWENO reconstructions from fixed meshes to deforming
meshes.

The above developments in high-order remapping and HWENO
schemes motivate us to explore the combination of
pseudo-time-PDE-based remapping with derivative-based HWENO
reconstruction.
A key issue in HWENO remapping is how to consistently transfer both the cell averages of the solution and the additional Hermite information between meshes.
In our previous work \cite{ZhangZhangQiu2026}, this issue
was addressed within a moment-based HWENO framework through
integration over the intersection regions of the old and new
cells.
In the present work, we pursue an alternative approach based
on the observation that, {\em for a sufficiently smooth function, its spatial derivatives satisfy the same pseudo-time PDE as the function itself.}
This observation provides a natural mathematical basis for
the simultaneous remapping of the cell averages of the
solution and its spatial derivatives within a common finite
volume framework.
Moreover, the governing equations for the derivative variables in the physical evolution stage can be obtained by differentiating the original conservation laws with respect to the spatial coordinates.
Consequently, the remapping and physical evolution stages
can share the same types of degrees of freedom and the same
HWENO reconstruction procedure.
Such a formulation is particularly appealing for the development of high-order rezoning moving mesh HWENO methods.

In addition to high-order accuracy and conservation,
positivity preservation is an important consideration in the
design of remapping algorithms.
For the compressible Euler equations, the occurrence of
negative density or pressure may lead to a loss of
hyperbolicity and eventually cause the numerical computation
to break down.
Therefore, positivity preservation should also be taken into
account in the remapping stage.
Zhang and Shu \cite{ZhangShu2010,ZhangShu2011} developed
a general framework for constructing high-order
positivity-preserving schemes by combining a convex
decomposition of the cell averages, a positivity-preserving
low-order scheme, and a linear scaling limiter, without
compromising conservation or the formal order of accuracy.
This framework has subsequently been employed in high-order
remapping methods, including DG-interpolation
\cite{Zhangmin2020-MMPPDG-RTE}, finite volume WENO remapping
\cite{GuLiChengShu2023}, and intersection-based HWENO
remapping \cite{ZhangZhangQiu2026}.
For pseudo-time-PDE-based remapping, positivity preservation
involves both the admissibility of the reconstructed values
at prescribed quadrature points and a suitable restriction
on the pseudo-time step.
Following these developments, we also consider the
positivity-preserving property of the proposed derivative-based HWENO remapping method on deforming meshes.

In this paper, we develop a fifth-order conservative HWENO
remapping method based on the numerical solution of pseudo-time PDEs on deforming meshes with identical connectivity.
Within the finite volume framework, the cell averages of the
solution and its spatial derivatives are simultaneously
transferred from the old mesh to the new one.
Compact derivative-based HWENO reconstructions with unified
stencils are constructed on one-dimensional nonuniform meshes and two-dimensional quadrilateral meshes, with particular emphasis on a genuinely two-dimensional reconstruction.
The conservation and positivity-preserving property of the proposed remapping method are investigated.
As an application, the proposed remapping method is further
incorporated into a finite volume rezoning moving mesh HWENO
(RMM-HWENO) method for one- and two-dimensional hyperbolic
conservation laws, in which the same HWENO reconstruction
is employed in both the remapping and physical evolution
stages.

The remainder of this paper is organized as follows.
In Section~\ref{sec:1D-remapping-derivative}, we develop the
one-dimensional derivative-based HWENO remapping method,
which is subsequently incorporated into the one-dimensional
RMM-HWENO method in Section~\ref{sec:1D-remapping-RMM-HWENO}.
In Section~\ref{sec:2D-remapping-derivative}, we extend the proposed
remapping method to two-dimensional quadrilateral meshes,
with particular emphasis on the genuinely two-dimensional
HWENO reconstruction and the positivity-preserving property.
The corresponding two-dimensional RMM-HWENO method is
presented in Section~\ref{sec:2D-remapping-RMM-HWENO}.
In Section~\ref{sec:tests}, numerical
experiments are conducted to assess the performance of
the proposed remapping and RMM-HWENO methods.
Conclusions and perspectives are given in Section~\ref{sec:Conclusions}.

\section{One-dimensional HWENO remapping}
\label{sec:1D-remapping-derivative}

Let $\mathcal{D} \in \mathbb{R}$ be a bounded domain. Assume that we are given nonsingular simplicial meshes $\mathcal{M}^{old}$ and $\mathcal{M}^{new}$ on $\mathcal{D}$ that have the same number of elements and vertices and the same connectivity. They differ only in the location of vertices and can be considered a deformation of each other. They can also be regarded as a moving mesh at different time instants. So we regard the old mesh as the initial mesh configuration at the time $\varsigma=0$ and denote it as $\mathcal{M}(0)$. The new mesh is taken as the final mesh configuration at the final pseudo time $\varsigma=1$ and denoted as $\mathcal{M}(1)$. 

We assume that there is a function $u$, such as density, momentum or total energy, defined on the computational domain, whose cell information need to be remapped from the old mesh to the new mesh. The remapping problem of $u(x,\varsigma)$ between the old and new meshes is equivalent to solving a PDE in pseudo time
\begin{equation}\label{1D-PDE-u}
\frac{\partial u(x,\varsigma)}{\partial \varsigma} = 0, \quad
(x,\varsigma) \in \mathcal{D} \times (0,1].
\end{equation}

\subsection{Intermediate mesh movement}
\label{sec:1D-remapping-mesh}

The old mesh $\mathcal{M}(0)$ is divided into $N$-intervals 
$\{ I_i(0) = [x_{i-\frac12}(0) , x_{i+\frac12}(0)]
\}_{i=1,\dots,N}$. Similarly, we denote the new mesh $\mathcal{M}(1)$ as $\{ I_i(1) = [x_{i-\frac12}(1) , x_{i+\frac12}(1)] \}_{i=1,\dots,N}$. The mesh movement velocity between two corresponding nodes is constant (independent of pseudo time $\varsigma$) and given by
\begin{equation}
\dot{\mathbf{X}} (x_{i-\frac12} )= x_{i-\frac12}(1) - x_{i-\frac12}(0).
\end{equation}
According to the mesh movement velocity, we can have the nodes on the intermediate mesh $\mathcal{M}(\varsigma)$, which can be obtained as a linear interpolant of the old mesh $\mathcal{M}(0)$ and the new mesh $\mathcal{M}(1)$
\begin{equation}
x_{i-\frac12}(\varsigma) = (1-\varsigma)x_{i-\frac12}(0) + 
\varsigma x_{i-\frac12}(1).
\end{equation}
Then mesh size is denoted as 
$\Delta x_i(\varsigma) 
= x_{i+\frac12}(\varsigma)-x_{i-\frac12}(\varsigma)$.

\subsection{Finite volume formulation of the pseudo-time PDEs}
\label{sec:1D-remapping-FV}

As the variables of our designed finite volume HWENO scheme are the zeroth and first order moments, we introduce the derivative $v(x,\varsigma) = u_x (x,\varsigma)$ of the function $u$. From \eqref{1D-PDE-u}, the transport equation of $v(x,\varsigma)$ takes the form
\begin{equation}\label{1D-PDE-v}
\frac{\partial v(x,\varsigma)}{\partial \varsigma} = 0.
\end{equation}
Define
\begin{equation}
\begin{split}
&\overline{U}_{i} (\varsigma) 
= \frac{1}{\Delta x_i(\varsigma)}
\int_{I_i (\varsigma)} u(x,\varsigma) dx,\\
&\overline{V}_{i} (\varsigma)
= \frac{1}{\Delta x_i(\varsigma)}
\int_{I_i (\varsigma)} v(x,\varsigma) dx.
\end{split}
\end{equation}
as the cell average (zeroth-order moment) and first-order moment over time-related control volume $I_i (\varsigma)$.
Integrating \eqref{1D-PDE-u} and \eqref{1D-PDE-v} over $I_i (\varsigma)$ yields
\begin{subequations}
\begin{align}
&\int_{I_i (\varsigma)} 
\frac{\partial u(x,\varsigma)}{\partial \varsigma} dx = 0, \\
&\int_{I_i (\varsigma)} 
\frac{\partial v(x,\varsigma)}{\partial \varsigma} dx = 0.
\end{align}
\end{subequations}
From the Reynolds transport theorem, we have
\begin{subequations}\label{1D-semi}
\begin{align}
&\frac{d}{d \varsigma} 
\left(
\Delta x_i(\varsigma)\overline{U}_{i} (\varsigma) 
\right)
= - \left(
\widehat{F}
\big(
u^{-}_{i+\frac12}(\varsigma),u^{+}_{i+\frac12}(\varsigma)
\big) 
- \widehat{F}
\big(
u^{-}_{i-\frac12}(\varsigma),u^{+}_{i-\frac12}(\varsigma)
\big) 
\right)
\equiv \mathcal{L} ^1_{i},\\
&\frac{d}{d \varsigma} 
\left(
\Delta x_i(\varsigma)\overline{V}_{i} (\varsigma) 
\right)
= - \left(
\widehat{F}
\big(
v^{-}_{i+\frac12}(\varsigma),v^{+}_{i+\frac12}(\varsigma)
\big) 
- \widehat{F}
\big(
v^{-}_{i-\frac12}(\varsigma),v^{+}_{i-\frac12}(\varsigma)
\big) 
\right)
\equiv \mathcal{L} ^2_{i},
\end{align}
\end{subequations}
where $\widehat{F}
\big( u^{-}_{i+\frac12}(\varsigma),u^{+}_{i+\frac12}(\varsigma) \big) $ is the Lax-Friedrichs numerical flux to approximate the value of the flux 
$F(u(x,\varsigma)) = - \dot{\mathbf{X}}(x) u(x,\varsigma)$ at point $x_{i+\frac12}(\varsigma)$ and defined as
\begin{equation}
\widehat{F}
\left(
u^{-}_{i+\frac12}(\varsigma),u^{+}_{i+\frac12}(\varsigma)
\right) 
= 
\frac{1}{2} \left(
F\big(
u_{i+\frac12} ^{-} (\varsigma) \big) 
+ F\big(
u_{i+\frac12} ^{+} (\varsigma) \big) 
\right)
- \frac{\alpha}{2} \left(
u_{i+\frac12} ^{+} (\varsigma) 
- u_{i+\frac12} ^{-} (\varsigma) 
\right)
\end{equation}
in which $\alpha = \max\limits_u |F'(u)|$. 

We will use the HWENO reconstruction procedure, described in detail in Subsection~\ref{sec:1D-remapping-HWENO}, to evaluate point value approximations $u_{i\pm\frac12} ^{\mp} (\varsigma)$ and $v_{i\pm\frac12} ^{\mp} (\varsigma)$ from the cell averages and first-order moments. After that, we will further use the SSP Runge-Kutta time discretization described in Subsection~\ref{sec:1D-remapping-SSPRK3} to obtain a high-order scheme both in space and time.

\subsection{Derivative-based HWENO reconstruction}
\label{sec:1D-remapping-HWENO}

Since the entire discussion in HWENO reconstruction is conducted at a fixed time $\varsigma$, we omit $\varsigma$ for simplicity of presentation in this subsection. We select a large stencil $S_0 = \{I_{i-1}, I_i, I_{i+1}\}$ and two small stencils $S_1 = \{I_{i-1}, I_i\}$ and $S_2 = \{I_i, I_{i+1}\}$. Here $S_0$ contains the values $\{\overline{U}_{i-1},\overline{U}_{i},\overline{U}_{i+1},
\overline{V}_{i-1},\overline{V}_{i+1}\}$, while $S_1$ and $S_2$ contain $\{\overline{U}_{i-1},\overline{U}_{i}\}$ and $\{\overline{U}_{i},\overline{U}_{i+1}\}$, respectively. It is worth pointing out that we must discard the first-order moment $\overline{V}_{i}$ in the central cell $I_{i}$ to guarantee stability.

Firstly, we use $S_0$ to obtain a quartic polynomial
$p_0(x) = \sum\limits^{4}
_{l=0} c^0 _{l} \xi^{l}$, where the basis functions are
$\left \{ 1, \xi, \xi^2,
\xi^3, \xi^4\right \}$ with 
$\xi = \dfrac{x - x_{i}}{\Delta x_i }$. 
In a physically conservative manner, the quartic polynomial $p_0(x)$ satisfies the following five constraints
\begin{equation}
\begin{cases}
\displaystyle
\int_{I_{i+k}} p_0 (x) dx
= \Delta x_{i+k} \overline{U}_{i+k} ,
\quad k = -1,0,1, \\
\displaystyle
\int_{I_{i+k}}  p_0 '(x) dx
= \Delta x_{i+k} \overline{V}_{i+k} ,
\quad k = -1,1.
\end{cases}
\end{equation}

Next, we construct two linear polynomials
$\{p_{n} (x)\}_{n=1,2}=c^n _{0} + c^n _{1} \xi$ based on 
$S_1$ and $S_2$, respectively, having
\begin{subequations}
\begin{align}
\displaystyle
&\int_{I_{i+k}} p_1 (x) dx
= \Delta x_{i+k} \overline{U}_{i+k} ,
\quad k = -1,0; \\
&\int_{I_{i+k}} p_2 (x) dx
= \Delta x_{i+k} \overline{U}_{i+k} ,
\quad k = 0,1.
\end{align}
\end{subequations}

Smoothness indicators aim to measure how smooth the polynomials are over the target cell $I_{i}$
\begin{equation}\label{beta}
\beta_n = \sum^r _{l=1}
\Delta x_{i} ^{2l-1}
\int_{I_{i}}
\left( \frac{\partial^{l}}
{\partial x^{l}} p_n(x) \right)^2 dx, \quad
n = 0,1,2.
\end{equation}
where $r$ stands for the degree of the polynomial $p_n(x)$. 


Take arbitrary positive linear weights $\left \{ \gamma_{n} \right \}_{n=0} ^{2}$ with $\gamma_0 \neq 0$, provided their sum is one.
According to a new parameter $\tau$, which measures the absolute difference between smoothness indicators
\begin{equation*}
\tau = \left(|\beta_0-\beta_1|+|\beta_0-\beta_2|
\right)^2  / 4.
\end{equation*}
And the nonlinear weights shall be computed by
\begin{equation*}
\omega_n=\frac{\bar{\omega}_n}{\sum^2 _{l=0} \bar{\omega}_l}
,\quad
\text{with} \
\bar{\omega}_n=\gamma_n
\left(1+\frac{\tau}{\beta_n + \varepsilon}\right),
\end{equation*}
where $\varepsilon$ is a small positive number to prevent the denominator from being zero, taken as $10^{-3}$ in the computation.

Ultimately, based on a convex combination of a quartic polynomial with two linear polynomials, we can readily obtain the final polynomial
$P _{i} (x)$ for the target cell $I_{i}$
\begin{equation}\label{1D-p}
P _{i} (x) =
\omega_0 \left (\frac{1}{\gamma_0} p_0 (x) 
- \frac{\gamma_1}{\gamma_0} p_1 (x) 
- \frac{\gamma_2}{\gamma_0} p_2 (x) 
\right)
+ \omega_1 p_1 (x) + \omega_2 p_2 (x).
\end{equation}
Therefore, we can get the approximation for interface point values (fifth-order for $u_{i\pm\frac12} ^{\mp} (\varsigma)$ and fourth-order for $v_{i\pm\frac12} ^{\mp} (\varsigma)$)
$$
u_{i-\frac12} ^{+} = P _{i} (x_{i-\frac12}) , \quad
u_{i+\frac12} ^{-} = P _{i} (x_{i+\frac12}) , \quad
v_{i-\frac12} ^{+} = P' _{i} (x_{i-\frac12}) , \quad
v_{i+\frac12} ^{-} = P' _{i} (x_{i+\frac12}) .
$$

\subsection{Pseudo-time discretization and derivative correction}
\label{sec:1D-remapping-SSPRK3}

To obtain high accuracy in time discretization for the semi-discrete scheme \eqref{1D-semi}, the time marching is implemented by a strong stability preserving (SSP) Runge-Kutta method. As suggested in \cite{{FanQiuZhao2025,Zhangmin2023-FDHWENO}}, we correct the first-order moments in each Runge-Kutta stage to ensure stability. Finally, the fully-discrete scheme can be written as
\begin{equation}\label{1D-full-dis}
\begin{cases}
\Delta x_i^{n+1} 
\begin{bmatrix}
\overline{U}_{i} ^{(1)} \\
\overline{V}_{i} ^{(1)} \\
\end{bmatrix}
=
\Delta x_i^{n} 
\begin{bmatrix}
\overline{U}_{i} ^{n} \\
\widehat{V}_{i} ^{n} \\
\end{bmatrix}
+ \Delta \varsigma
\begin{bmatrix}
\mathcal{L}^1_{i} (\overline{U}^{n},\overline{V}^{n},\varsigma^{n}) \\
\mathcal{L}^2_{i} (\overline{U}^{n},\overline{V}^{n},\varsigma^{n}) \\
\end{bmatrix}
, \\
\dfrac{\Delta x_i^{n} + \Delta x_i^{n+1}}{2}
\begin{bmatrix}
\overline{U}_{i} ^{(2)} \\
\overline{V}_{i} ^{(2)} \\
\end{bmatrix}
=
\dfrac{3}{4} \Delta x_i^{n} 
\begin{bmatrix}
\overline{U}_{i} ^{n} \\
\widehat{V}_{i} ^{n} \\
\end{bmatrix}
+
\dfrac{1}{4} \Delta x_i^{n+1} 
\begin{bmatrix}
\overline{U}_{i} ^{(1)} \\
\widehat{V}_{i} ^{(1)} \\
\end{bmatrix}
+
\dfrac{1}{4} \Delta \varsigma
\begin{bmatrix}
\mathcal{L}^1_{i} (\overline{U}^{(1)},
\overline{V}^{(1)},\varsigma^{n+1}) \\
\mathcal{L}^2_{i} (\overline{U} ^{(1)},
\overline{V}^{(1)},\varsigma^{n+1}) \\
\end{bmatrix}
, \\
\Delta x_i^{n+1} 
\begin{bmatrix}
\overline{U}_{i} ^{n+1} \\
\overline{V}_{i} ^{n+1} \\
\end{bmatrix}
=
\dfrac{1}{3} \Delta x_i^{n} 
\begin{bmatrix}
\overline{U}_{i} ^{n} \\
\widehat{V}_{i} ^{n} \\
\end{bmatrix}
+
\dfrac{\Delta x_i^{n} + \Delta x_i^{n+1}}{3}
\begin{bmatrix}
\overline{U}_{i} ^{(2)} \\
\widehat{V}_{i} ^{(2)} \\
\end{bmatrix}
+
\dfrac{2}{3}
\Delta \varsigma
\begin{bmatrix}
\mathcal{L}^1_{i} (\overline{U}^{(2)},
\overline{V}^{(2)},\frac12(\varsigma^{n}+\varsigma^{n+1})) \\
\mathcal{L}^2_{i} (\overline{U}^{(2)},
\overline{V} ^{(2)},\frac12(\varsigma^{n}+\varsigma^{n+1})) \\
\end{bmatrix} .
\end{cases}
\end{equation}
where $\overline{U}_{i} ^{(1)},\overline{V}_{i} ^{(1)}$ are stage values at $\varsigma = \varsigma^{n+1}$; $\overline{U}_{i} ^{(2)},\overline{V}_{i} ^{(2)}$ are stage values at $\varsigma = \frac12(\varsigma^{n}+\varsigma^{n+1})$; and $\overline{U}_{i} ^{n+1},\overline{V}_{i} ^{n+1}$ are final values at $\varsigma = \varsigma^{n+1}$.

It is worth pointing out that $\widehat{V}_{i} ^{*}$ ($\scriptstyle *=n,(1),(2)$) in \eqref{1D-full-dis} are the corrections of the first-order moments $\overline{V}_{i} ^{*}$
\begin{equation}\label{1D-V-correction}
\displaystyle
\widehat{V}_{i} ^{*}
= \frac{1}{\Delta x_i ^*}
\int_{I_{i} ^*} {P^* _{i}}' (x) dx
= \frac{1}{\Delta x_i ^*}
P^* _{i} (x) \Big|_{I_{i} ^*}
\end{equation}
where $P^* _{i} (x)$ represents the reconstructed polynomial on cell $I_{i} ^*$ (with mesh size $\Delta x_i ^*$) obtained by \eqref{1D-p} in each Runge-Kutta stage.

We calculate the time step $\Delta \varsigma$ by the CFL condition,
\begin{equation}\label{1d-CFL}
\Delta \varsigma = \frac{C_{cfl}}{\max 
\vert \dot{\mathbf{X}}(x) \vert} \cdot 
\min (h_{\min}^{old} , h_{\min}^{new})^{\frac53}
\end{equation}
where $C_{cfl}$ is a constant typically chosen to be 0.8 and $h_{\min}^{old}$ and $ h_{\min}^{new}$ are the minimum mesh size of the old and new meshes, respectively. 
It is necessary to reduce $\Delta \varsigma$ in order to ensure temporal accuracy. Referring to \cite{GuLiChengShu2023}, if $\Delta \varsigma$ is larger than $5h^{\frac53}$ in our numerical tests, we will set it to be $5h^{\frac53}$.


\begin{rem}\label{rem:multi-component}
{\em (Multi-component remapping) }

When it comes to solving the system of equations, such as compressible Euler equations, we need to remap the vector of conserved variables $\mathbf{U} = (\rho,\mathbf{m},E)^T$, where $\rho$ is density, $\mathbf{m} = \rho\mathbf{u}$ is momentum, $\mathbf{u}$ is velocity, $E$ is total energy. The HWENO remapping method remains the same recipe for all variables and is performed just component by component. 
\end{rem}

\subsection{Positivity-preserving property}
\label{sec:1D-remapping-pp}

It should be pointed out that the above-described HWENO remapping method \eqref{1D-full-dis} cannot preserve the positivity of certain physical quantities (e.g., density and internal energy) from the old mesh to a new rezoned mesh. In this subsection, we consider a scaling positivity-preserving limiter \cite{ZhangShu2010,ZhangShu2011} to modify the reconstructed polynomials \eqref{1D-p} while maintaining the positivity property without losing conservation and accuracy of the original HWENO remapping method. The approach we used here is similar to the general techniques developed in \cite{ChengShu2014,GuLiChengShu2023} based on the positivity-preserving limiter valid under suitable time
step restriction.

Take the remapping for the vector of conserved variables $\mathbf{U} = (\rho,m,E)^T$ as an example. 
To ensure the positivity of both density $\rho$ and internal energy $e=e(\mathbf{U}) = E - \frac{m^2}{2\rho}$, we define the set of admissible states by $\mathcal{G} = \{ \mathbf{U}|~\rho>0,~e>0 \}$, which can be proven to be a convex set.  
The fully-discrete HWENO remapping method \eqref{1D-full-dis} is called positivity-preserving if 
$\left\{
\overline{\mathbf{U}}_{i}^{n} \in \mathcal{G},\;
i=1,\dots,N
\right\}$ 
implies 
$\left\{
\overline{\mathbf{U}}_{i}^{n+1} \in \mathcal{G},\;
i=1,\dots,N
\right\}$. 
To save space, we only discuss the forward Euler time discretization for all the positivity-preserving theoretical proof. The conclusion also holds for the high-order SSP-Runge-Kutta scheme since they are the convex combinations of the forward Euler scheme.

We first consider the first-order remapping method in the one-dimensional case. For the first-order spatial approximation, $u_{i\pm\frac12} ^{\mp} (\varsigma)$ are taken as the cell averages in corresponding cells, then the scheme becomes 
\begin{equation}\label{pp-1d1or}
\begin{split} 
\Delta x_i ^{n+1} \overline{\mathbf{U}}_{i} ^{n+1}
&= 
\Delta x_i ^{n} \overline{\mathbf{U}}_{i} ^{n}
- \Delta \varsigma
\left(
\widehat{\mathbf{F}}
\left(
\overline{\mathbf{U}}_{i} ^{n},\overline{\mathbf{U}}_{i} ^{n+1}
\right) 
- \widehat{\mathbf{F}}
\left(
\overline{\mathbf{U}}_{i} ^{n-1},\overline{\mathbf{U}}_{i} ^{n}
\right) 
\right) \\
&= 
\left(
\Delta x_i ^{n} + \frac{\Delta \varsigma}{2}
\left(
\dot{\mathbf{X}}_{i+\frac12} - \dot{\mathbf{X}}_{i-\frac12} 
- 2 \alpha
\right) 
\right) 
\overline{\mathbf{U}}_{i} ^{n} \\
& + \frac{\Delta \varsigma}{2}
\left(
\alpha - \dot{\mathbf{X}}_{i-\frac12} 
\right) 
\overline{\mathbf{U}}_{i-1} ^{n}
+ \frac{\Delta \varsigma}{2}
\left(
\alpha + \dot{\mathbf{X}}_{i+\frac12} 
\right) 
\overline{\mathbf{U}}_{i+1} ^{n}.
\end{split}
\end{equation}
In order to prove the positivity-preserving property of the scheme \eqref{pp-1d1or}, we only need to ensure that the coefficients of the terms on the right-hand side are nonnegative, due to the fact that $\mathcal{G}$ is a convex set. Thus we have the following proposition for the scheme \eqref{pp-1d1or}.

\begin{prop}\label{prop:1d1or}
The first-order remapping method in the one-dimensional case \eqref{pp-1d1or} is positivity-preserving under the time step restriction
$$
\Delta \varsigma \leqslant 
\frac12 
\frac{\min\limits_i \Delta x_i ^{n}}
{\max \vert \dot{\mathbf{X}}(x) \vert} .
$$
\end{prop}

Next, we derive the sufficient conditions to enable our fifth-order HWENO remapping method in the one-dimensional case to have positivity-preserving property, which has the form \eqref{1D-semi}. In Subsection~\ref{sec:1D-remapping-HWENO}, we can obtain a quartic polynomial $\mathbf{P}_i ^n (x) = \big(\rho_{i}^n(x),m_{i}^n(x),E_{i}^n(x)\big)^T$ on cell $I_i ^n$ to get the fifth-order approximation for point values. Since the reconstruction of $\mathbf{P}_i ^n (x)$ is in a conservative manner, $\overline{\mathbf{U}}_{i} ^{n}$ can be decomposed into
\begin{equation}
\overline{\mathbf{U}}_{i} ^{n} 
= \frac{1}{\Delta x_i ^n}
\int_{I_i ^n} \mathbf{U}(x,\varsigma) dx
= \frac{1}{\Delta x_i ^n}
\int_{I_i ^n} \mathbf{P}_i ^n (x) dx
= \sum\limits_{s=1}^4 \sigma_s \mathbf{P}_i ^n (\hat{x}_i ^s)
= \sum\limits_{s=2}^3 \sigma_s \mathbf{U}_i ^s
+ \sigma_1 \mathbf{U}_{i-\frac12} ^{+}
+ \sigma_4 \mathbf{U}_{i+\frac12} ^{-}.
\end{equation}
Here we adopt a four-point Gauss-Lobatto quadrature rule on $I_i ^n$, which is exact for the integral of the quartic polynomial $\mathbf{P}_i ^n (x)$ (see in Appendix~\ref{app:A}). 
Denote $S_{i} = \{ x_{i-\frac12} = \hat{x}_i ^1,\hat{x}_i ^2,\hat{x}_i ^3,\hat{x}_i ^4 = x_{i+\frac12}\}$ as the set of these quadrature points, and $\mathbf{U}_i ^s = \mathbf{P}_i ^n (\hat{x}_i ^s)$.   

The evolution equation of the cell average $\overline{\mathbf{U}}$ in the forward Euler time stepping for \eqref{1D-semi} is given by
\begin{equation}\label{pp-1dhigh}
\begin{split}
\Delta x_i ^{n+1} \overline{\mathbf{U}}_{i} ^{n+1}
& = 
\Delta x_i ^{n} \overline{\mathbf{U}}_{i} ^{n}
- \Delta \varsigma
\left(
\widehat{\mathbf{F}}
\left(
\mathbf{U}^{-}_{i+\frac12}(\varsigma),\mathbf{U}^{+}_{i+\frac12}(\varsigma)
\right) 
- \widehat{\mathbf{F}}
\left(
\mathbf{U}^{-}_{i-\frac12}(\varsigma),\mathbf{U}^{+}_{i-\frac12}(\varsigma)
\right) 
\right) \\
& = 
\sum\limits_{s=1}^4 \sigma_s \mathbf{U}_i ^s
\Delta x_i ^{n}
- \Delta \varsigma
\Bigg(
\widehat{\mathbf{F}}
\left(
\mathbf{U}^{-}_{i+\frac12}(\varsigma),\mathbf{U}^{+}_{i+\frac12}(\varsigma)
\right) 
-
\widehat{\mathbf{F}}
\left(
\mathbf{U}^{+}_{i-\frac12}(\varsigma),\mathbf{U}^{-}_{i+\frac12}(\varsigma)
\right) \\
& + 
\widehat{\mathbf{F}}
\left(
\mathbf{U}^{+}_{i-\frac12}(\varsigma),\mathbf{U}^{-}_{i+\frac12}(\varsigma)
\right) 
- \widehat{\mathbf{F}}
\left(
\mathbf{U}^{-}_{i-\frac12}(\varsigma),\mathbf{U}^{+}_{i-\frac12}(\varsigma)
\right) 
\Bigg) \\
& = \sum\limits_{s=2}^3 \sigma_s \mathbf{U}_i ^s \Delta x_i ^{n} 
+ \sigma_4 \widehat{\mathcal{F}}^4
+ \sigma_1 \widehat{\mathcal{F}}^1
\end{split}
\end{equation}
where
\begin{subequations}
\begin{align}
& \widehat{\mathcal{F}}^1 
= 
\mathbf{U}^{+}_{i-\frac12}(\varsigma) \Delta x_i ^{n}
- \frac{\Delta \varsigma}{\sigma_1}
\Bigg(
\widehat{\mathbf{F}}
\left(
\mathbf{U}^{+}_{i-\frac12}(\varsigma),\mathbf{U}^{-}_{i+\frac12}(\varsigma)
\right) 
- \widehat{\mathbf{F}}
\left(
\mathbf{U}^{-}_{i-\frac12}(\varsigma),\mathbf{U}^{+}_{i-\frac12}(\varsigma)
\right) 
\Bigg) 
\\
& \widehat{\mathcal{F}}^4
= \mathbf{U}^{-}_{i+\frac12}(\varsigma) \Delta x_i ^{n}
- \frac{\Delta \varsigma}{\sigma_4}
\Bigg(
\widehat{\mathbf{F}}
\left(
\mathbf{U}^{-}_{i+\frac12}(\varsigma),\mathbf{U}^{+}_{i+\frac12}(\varsigma)
\right) 
-
\widehat{\mathbf{F}}
\left(
\mathbf{U}^{+}_{i-\frac12}(\varsigma),\mathbf{U}^{-}_{i+\frac12}(\varsigma)
\right) 
\Bigg)
\end{align}
\end{subequations}
are the one-dimensional first-order remapping methods which are of the same form as \eqref{pp-1d1or}. 
It is worth noting that although the HWENO remapping method incorporates first-order moment information during the polynomial reconstruction in contrast to the WENO-type remapping methods, the HWENO remapping method \eqref{pp-1dhigh} remains positivity-preserving as long as the sufficient condition $\left\{
\mathbf{U}_i ^s \in \mathcal{G},\;
s=1,\dots,4,\
i=1,\dots,N
\right\}$ is satisfied. 

\begin{prop}\label{prop:1dhigh}
If $\mathbf{U}_i ^s \in \mathcal{G}$ for all $\hat{x}_i ^s \in S_i$ and all $i=1,\dots,N$, the fifth-order HWENO remapping method in the one-dimensional case \eqref{pp-1dhigh} is positivity-preserving under the time step restriction
$$
\Delta \varsigma \leqslant 
\frac{\sigma_1}{2} 
\frac{\min\limits_i \Delta x_i ^{n}}
{\max \vert \dot{\mathbf{X}}(x) \vert} .
$$
\end{prop}

To ensure that the sufficient condition $\left\{
\mathbf{U}_i ^s \in \mathcal{G} \ \vert \
\hat{x}_i ^s \in S_i,\
i=1,\dots,N
\right\}$ is satisfied, we impose a scaling positivity-preserving limiter on the reconstructed polynomial $\mathbf{P}_i ^n (x) = \big(\rho_{i}^n(x),m_{i}^n(x),E_{i}^n(x)\big)^T$. 
Assume that $\{ \overline{\rho}_{i} \geqslant \varepsilon_{pos}, ~\forall i \}$ where  $\varepsilon_{pos}$ is a small positive number taken as $10^{-13}$ to avoid the denominator be zero in the computation of internal energy $e$, the specific procedure will be implemented in two independent steps as follows, and we omit the subscript $i$ and superscript $n$ for notational simplicity: 

\begin{enumerate}
    \item Modification of density polynomial $\rho(x)$

Define $\rho^{\min}=\min\limits_{x \in S} \rho(x)$. 
If $\rho^{\min}<\varepsilon_{pos}$, we modify the density polynomial $\rho(x)$ into $\widehat{\rho}(x)$ as
\begin{equation}
\widehat{\rho}(x) = \theta_1 \rho(x) + (1-\theta_1) \bar{\rho} ,\quad
\theta_1 = \frac{\bar{\rho}-\varepsilon_{pos}}
{\bar{\rho}-\rho^{\min}}.
\end{equation}
Otherwise, define $\widehat{\rho}(x) = \rho(x)$.
Then we can get the intermediate polynomials 
$\widehat{\mathbf{P}}(x) = \left(\widehat{\rho}(x),m(x),E(x)\right)^T$.

\item Modification of internal energy

Compute the internal energy $\hat{e}(x) = e(\widehat{\mathbf{P}}(x))$ of polynomial $\widehat{\mathbf{P}}(x)$ at all Gauss quadrature points in $S$ and define $e^{\min} = \min\limits_{x\in S} \hat{e}(x)$. 
If $e^{\min}<0$, the final modified polynomial $\widetilde{\mathbf{P}}(x)$ is defined as
\begin{equation}
\widetilde{\mathbf{P}}(x) = 
\theta_2 \widehat{\mathbf{P}}(x) + 
(1 - \theta_2) \overline{\mathbf{U}},\quad
\theta_2 = 
\frac{e(\overline{\mathbf{U}})}
{e(\overline{\mathbf{U}}) - e^{\min}} .
\end{equation}
Otherwise, define $\widetilde{\mathbf{P}}(x) = \widehat{\mathbf{P}}(x)$.
\end{enumerate}

It is easy to check that $\tilde{\rho}(x)>0$ and $\tilde{e}(x)>0$ for any $x\in S$, due to the convexity of $\mathcal{G}$. Now we use the modified polynomial $\widetilde{\mathbf{P}}_{i}^{n}(x)$ to update all the Gauss-Lobatto quadrature point values, i.e., $\mathbf{U}_i ^s = \widetilde{\mathbf{P}}_i ^n (\hat{x}_i ^s)$, so that the sufficient condition for Proposition~\ref{prop:1dhigh} can be enforced. It is also easy to prove that 
$\int_{I_{i}} \widetilde{\mathbf{P}}_{i}^{n}(x) dx = 
\int_{I_{i}} \mathbf{P}_{i}^{n}(x) dx$, 
so that the positivity-preserving process indeed maintains conservation.



\section{One-dimensional RMM-HWENO method}
\label{sec:1D-remapping-RMM-HWENO}

The RMM-HWENO method can be decoupled into three independent
components: mesh redistribution, conservative HWENO
remapping, and physical evolution on the new mesh while
keeping the mesh fixed.
The HWENO remapping procedure has been described in detail
in the preceding section.
Since mesh redistribution is not the primary focus
of this work, the interested reader is referred to \cite{HuangKamenski2015,HuangRenRussell1994,LiTangZhang2001,TangTang2003} and the references therein. 
In this section, we focus on extending the existing
derivative-based HWENO scheme on fixed uniform meshes
\cite{ChenZhao2026} to nonuniform meshes for solving
hyperbolic conservation laws.

\subsection{Derivative-based HWENO scheme on nonuniform fixed meshes}
\label{sec:1D-fixed}

Consider one-dimensional scalar hyperbolic conservation laws,
\begin{equation}\label{1D-law}
\begin{cases}
u_t + f(u)_x = 0 , \\
u(x,0) = u_0 (\bm{x}) .
\end{cases}
\end{equation}
Taking the derivative of \eqref{1D-law} with respect to x, we have
\begin{equation}\label{1D-law-uv}
\begin{cases}
u_t + f(u)_x = 0 , \\
v_t + h(u,v)_x = 0,
\end{cases}
\end{equation}
where $v = u_x$ and $h(u,v) = f'(u) \cdot v$.

Integrating the governing equation \eqref{1D-law-uv} over the target cell $I_{i}$, we have
\begin{equation}
\begin{cases}
\displaystyle
\frac{d \overline{U}_{i} (t)}{dt} =
-\frac{1}{\Delta x_i} 
\left[
f \left(
u(x_{i+\frac12},t)
\right) - 
f \left(
u(x_{i-\frac12},t)
\right) 
\right], \\
\displaystyle
\frac{d \overline{V}_{i} (t)}{dt} =
-\frac{1}{\Delta x_i} 
\left [
h \left(
u(x_{i+\frac12},t) , v(x_{i+\frac12},t) 
\right) - 
h \left(
u(x_{i-\frac12},t), v(x_{i-\frac12},t)
\right) 
\right ], \\
\end{cases}
\end{equation}
where $\overline{U}_{i} (t) = \frac{1}{\Delta x_i} \int_{I_i} u(x,t) dx$ and $\overline{V}_{i} (t) = \frac{1}{\Delta x_i} \int_{I_i} v(x,t) dx$ are the cell avarages of function $u(x,t)$ and $v(x,t)$ over the cell $I_{i}$, respectively.

The flux function values $f \left(u(x_{i+\frac12},t)\right)$ and $h \left(
u(x_{i+\frac12},t) , v(x_{i+\frac12},t) 
\right)$ are approximated by numerical fluxes $\hat{f}_{i+\frac12} = \hat{f}(u_{i+\frac12}^{-},u_{i+\frac12}^{+})$ and $\hat{h}_{i+\frac12} = \hat{h}(u_{i+\frac12}^{-},u_{i+\frac12}^{+};v_{i+\frac12}^{-},v_{i+\frac12}^{+})$, respectively. Consequently, we obtain the semi-discrete finite volume HWENO scheme
\begin{equation}\label{1D-law-semi}
\begin{cases}
\displaystyle
\frac{d \overline{U}_{i} (t)}{dt} =
-\frac{1}{\Delta x_i} 
\left(
\hat{f}_{i+\frac12} - 
\hat{f}_{i-\frac12}
\right) \equiv \mathcal{L} ^1_{i}, \\
\displaystyle
\frac{d \overline{V}_{i} (t)}{dt} =
-\frac{1}{\Delta x_i} 
\left (
\hat{h}_{i+\frac12} - 
\hat{h}_{i-\frac12}
\right ) \equiv \mathcal{L} ^2_{i}, \\
\end{cases}
\end{equation}
where $\hat{f}_{i+\frac12}$ and $\hat{h}_{i+\frac12}$ are the Lax-Friedrichs numerical flux and defined as for
\begin{equation}
\begin{cases}
\displaystyle
\hat{f}_{i+\frac12} = 
\frac{1}{2} \left(
f(u_{i+\frac12} ^{-} ) 
+ f(u_{i+\frac12} ^{+} ) 
\right)
- \frac{\alpha}{2} \left(
u_{i+\frac12} ^{+} 
- u_{i+\frac12} ^{-} 
\right) ,\\
\displaystyle
\hat{h}_{i+\frac12} = 
\frac{1}{2} \left(
h(u_{i+\frac12} ^{-},v_{i+\frac12} ^{-} ) 
+ h(u_{i+\frac12} ^{+},v_{i+\frac12} ^{+} ) 
\right)
- \frac{\alpha}{2} \left(
v_{i+\frac12} ^{+} 
- v_{i+\frac12} ^{-} 
\right) , \\
\end{cases}
\end{equation}
in which $\alpha = \max\limits_{u} |f'(u)|$. Similarly, we use the HWENO reconstruction procedure, described in detail in Subsection~\ref{sec:1D-remapping-HWENO}, to evaluate point value approximations $u_{i\pm\frac12} ^{\mp}$ and $v_{i\pm\frac12} ^{\mp}$. 

Finally, the fully-discrete scheme for \eqref{1D-law-semi} can be written as
\begin{equation}\label{1D-law-full-dis}
\begin{cases}
\begin{bmatrix}
\overline{U}_{i} ^{(1)} \\
\overline{V}_{i} ^{(1)} \\
\end{bmatrix}
=
\begin{bmatrix}
\overline{U}_{i} ^{n} \\
\overline{V}_{i} ^{n,c} \\
\end{bmatrix}
+ \Delta t
\begin{bmatrix}
\mathcal{L}^1_{i} (\overline{U}^{n},\overline{V}^{n}) \\
\mathcal{L}^2_{i} (\overline{U}^{n},\overline{V}^{n}) \\
\end{bmatrix}
, \\
\begin{bmatrix}
\overline{U}_{i} ^{(2)} \\
\overline{V}_{i} ^{(2)} \\
\end{bmatrix}
=
\dfrac{3}{4}
\begin{bmatrix}
\overline{U}_{i} ^{n} \\
\overline{V}_{i} ^{n,c} \\
\end{bmatrix}
+
\dfrac{1}{4}
\begin{bmatrix}
\overline{U}_{i} ^{(1)} \\
\overline{V}_{i} ^{(1),c} \\
\end{bmatrix}
+
\dfrac{1}{4}
\Delta t
\begin{bmatrix}
\mathcal{L}^1_{i} (\overline{U}^{(1)},
\overline{V}^{(1)}) \\
\mathcal{L}^2_{i} (\overline{U} ^{(1)},
\overline{V}^{(1)}) \\
\end{bmatrix}
, \\
\begin{bmatrix}
\overline{U}_{i} ^{n+1} \\
\overline{V}_{i} ^{n+1} \\
\end{bmatrix}
=
\dfrac{1}{3}
\begin{bmatrix}
\overline{U}_{i} ^{n} \\
\overline{V}_{i} ^{n,c} \\
\end{bmatrix}
+
\dfrac{2}{3}
\begin{bmatrix}
\overline{U}_{i} ^{(2)} \\
\overline{V}_{i} ^{(2),c} \\
\end{bmatrix}
+
\dfrac{2}{3}
\Delta t
\begin{bmatrix}
\mathcal{L}^1_{i} (\overline{U}^{(2)},
\overline{V}^{(2)}) \\
\mathcal{L}^2_{i} (\overline{U}^{(2)},
\overline{V} ^{(2)}) \\
\end{bmatrix} .
\end{cases}
\end{equation}
where $\overline{V}_{i} ^{*,c}$ ($\scriptstyle *=n,(1),(2)$) in \eqref{1D-law-full-dis} are the corrections of the first-order moments $\overline{V}_{i} ^{*}$
\begin{equation}\label{1D-V-correction-fix}
\displaystyle
\overline{V}_{i} ^{*,c}
= \frac{1}{\Delta x_i ^*}
\int_{I_{i} ^*} {P^* _{i}}' (x) dx
= \frac{1}{\Delta x_i ^*}
P^* _{i} (x) \Big|_{I_{i} ^*}
\end{equation}
where $P^* _{i} (x)$ represents the reconstructed polynomial on cell $I_{i} ^*$ obtained by \eqref{1D-p} in each Runge-Kutta stage.

We calculate the time step $\Delta t$ by the CFL condition,
\begin{equation}
\Delta t = \frac{C_{cfl}}{\alpha} \cdot h^{\frac53}
\end{equation}
where $C_{cfl}$ is a constant typically chosen to be 0.6 and $h$ is the minimum mesh size of the mesh.

\begin{rem}\label{rem:projection}
{\em (System of equations) }

When it comes to solving the systems of compressible Euler equations, the HWENO reconstruction in the semi-discrete finite volume HWENO scheme \eqref{1D-law-semi} should be especially decomposed on the local characteristic field in advance to avoid spurious oscillations. Local characteristic decomposition is a popular approach for all WENO-type schemes and is well-documented in the classical WENO scheme \cite{JiangShu1996}. 
\end{rem}

\section{Two-dimensional HWENO remapping}
\label{sec:2D-remapping-derivative}

\subsection{Intermediate mesh movement}
\label{sec:2D-remapping-mesh}

The old mesh $\mathcal{M}(0)$ consists of groups of quadrilateral cells $\left \{I_{i,j} (0) \vert i=1,\dots,N_x;j=1,\dots,N_y \right \}$ where $N_x$ and $N_y$ are the number of cells in $x$- and $y$-directions respectively. 
Each quadrilateral cell $I_{i,j} (0)$ consists of four vertices $\left \{ V_{i+\frac{1}{2},j+\frac{1}{2}} (0),
V_{i+\frac{1}{2},j-\frac{1}{2}} (0),
V_{i-\frac{1}{2},j-\frac{1}{2}} (0),
V_{i-\frac{1}{2},j+\frac{1}{2}} (0) \right \}$ with their coordinates, for example, the coordinates of
$V_{i+\frac{1}{2},j+\frac{1}{2}} (0)$ is
$\left(x_{i+\frac{1}{2},j+\frac{1}{2}} (0),
y_{i+\frac{1}{2},j+\frac{1}{2}} (0) \right)$.
Similarly, we can get all cells, vertices and coordinates of the new mesh $\mathcal{M}(1)$.

The mesh movement velocity between two corresponding nodes $V_{i+\frac{1}{2},j+\frac{1}{2}} (0)$ and $V_{i+\frac{1}{2},j+\frac{1}{2}} (1)$ is constant (independent of pseudo time $\varsigma$) and denoted as 
$\dot{\mathbf{S}} = (\dot{\mathbf{X}},\dot{\mathbf{Y}})^T$. $\dot{\mathbf{X}}$ and $\dot{\mathbf{Y}}$ represent the mesh movement velocity in $x$- and $y$-directions respectively, where
\begin{equation}
\dot{\mathbf{X}}_{i+\frac{1}{2},j+\frac{1}{2}} 
= x_{i+\frac{1}{2},j+\frac{1}{2}} (1)
- x_{i+\frac{1}{2},j+\frac{1}{2}} (0), \quad
\dot{\mathbf{Y}}_{i+\frac{1}{2},j+\frac{1}{2}} 
= y_{i+\frac{1}{2},j+\frac{1}{2}} (1)
- y_{i+\frac{1}{2},j+\frac{1}{2}} (0).
\end{equation}
According to the mesh movement velocity, we can have the nodes on the intermediate mesh $\mathcal{M}(\varsigma)$, which can be obtained as a linear interpolant of the old mesh $\mathcal{M}(0)$ and the new mesh $\mathcal{M}(1)$. The coordinates of $V_{i+\frac{1}{2},j+\frac{1}{2}} (\varsigma)$ can be given by
\begin{equation*}
\begin{split}
&x_{i+\frac{1}{2},j+\frac{1}{2}}(\varsigma) 
= (1-\varsigma) x_{i+\frac{1}{2},j+\frac{1}{2}}(0) + 
\varsigma x_{i+\frac{1}{2},j+\frac{1}{2}}(1)
= x_{i+\frac{1}{2},j+\frac{1}{2}}(0) + 
\varsigma \dot{\mathbf{X}}_{i+\frac{1}{2},j+\frac{1}{2}}
,\\
&y_{i+\frac{1}{2},j+\frac{1}{2}}(\varsigma) 
= (1-\varsigma) y_{i+\frac{1}{2},j+\frac{1}{2}}(0) + 
\varsigma y_{i+\frac{1}{2},j+\frac{1}{2}}(1)
= y_{i+\frac{1}{2},j+\frac{1}{2}}(0) + 
\varsigma \dot{\mathbf{Y}}_{i+\frac{1}{2},j+\frac{1}{2}}.
\end{split}
\end{equation*}

The mesh movement velocity can also be viewed as a linear function on the edge, for example, the mesh movement velocity $\dot{\mathbf{S}} = (\dot{\mathbf{X}},\dot{\mathbf{Y}})^T$. $\dot{\mathbf{X}}$ at any point $P = (x,y)$ on the edge connecting $V_{i-\frac{1}{2},j+\frac{1}{2}} (\varsigma)$ and $V_{i+\frac{1}{2},j+\frac{1}{2}} (\varsigma)$ can be expressed as
\begin{equation}\label{2D-anyvelocity}
\begin{split}
&\dot{\mathbf{X}} (x,y) = 
(1-\theta(x,y)) 
\dot{\mathbf{X}}_{i-\frac{1}{2},j+\frac{1}{2}}
+ \theta(x,y) 
\dot{\mathbf{X}}_{i+\frac{1}{2},j+\frac{1}{2}} 
,\\
&\dot{\mathbf{Y}} (x,y) = 
(1-\theta(x,y)) 
\dot{\mathbf{Y}}_{i-\frac{1}{2},j+\frac{1}{2}}
+ \theta(x,y) 
\dot{\mathbf{Y}}_{i+\frac{1}{2},j+\frac{1}{2}} ,
\end{split}
\end{equation}
where 
\begin{equation*}
\displaystyle
\theta(x,y) = \frac
{\sqrt{\left( x - x_{i-\frac{1}{2},j+\frac{1}{2}}(\varsigma) \right)^2 
+ \left( y - y_{i-\frac{1}{2},j+\frac{1}{2}}(\varsigma) \right)^2}}
{\sqrt{\left( x_{i+\frac{1}{2},j+\frac{1}{2}}(\varsigma) - x_{i-\frac{1}{2},j+\frac{1}{2}}(\varsigma) \right)^2 
+ \left( y_{i+\frac{1}{2},j+\frac{1}{2}}(\varsigma)  - y_{i-\frac{1}{2},j+\frac{1}{2}}(\varsigma) \right)^2}}.
\end{equation*}

\subsection{Finite volume formulation of the pseudo-time PDEs}
\label{sec:2D-remapping-FV}

When we move on to two-dimensional case, we solve three pseudo-time based control equations 
\begin{subequations}\label{2D-PDE-uvw}
\begin{align}
& \frac{\partial u(x,y,\varsigma)}{\partial \varsigma} = 0
,\\
& \frac{\partial v(x,y,\varsigma)}{\partial \varsigma} = 0
,\\
& \frac{\partial w(x,y,\varsigma)}{\partial \varsigma} = 0
,
\end{align}
\end{subequations}
where $v(x,y,\varsigma) = \partial_x u (x,y,\varsigma)$ and 
$w(x,y,\varsigma) = \partial_y u (x,y,\varsigma)$ are the derivative functions of $u$. 
Define
\begin{equation}
\begin{split}
&\overline{U}_{i,j} (\varsigma) 
= \frac{1}{A_{i,j}(\varsigma)}
\iint_{I_{i,j} (\varsigma)} u(x,y,\varsigma) dxdy,\\
&\overline{V}_{i,j} (\varsigma) 
= \frac{1}{A_{i,j}(\varsigma)}
\iint_{I_{i,j} (\varsigma)} v(x,y,\varsigma) dxdy,\\
&\overline{W}_{i,j} (\varsigma) 
= \frac{1}{A_{i,j}(\varsigma)}
\iint_{I_{i,j} (\varsigma)} w(x,y,\varsigma) dxdy,
\end{split}
\end{equation}
as the cell average (zeroth-order moment), the first-order moment in $x$-direction, and the first-order moment in $y$-direction over time-related control volume $I_{i,j}(\varsigma)$, where $A_{i,j}(\varsigma)$ is the area of $I_{i,j}(\varsigma)$.
Integrating \eqref{2D-PDE-uvw} over the time-related control volume $I_{i,j}(\varsigma)$, we obtain the integral form of the control equations
\begin{subequations}
\begin{align}
&\iint_{I_{i,j} (\varsigma)} \frac{\partial u(x,y,\varsigma)}{\partial \varsigma} dxdy = 0, \\
&\iint_{I_{i,j} (\varsigma)} \frac{\partial v(x,y,\varsigma)}{\partial \varsigma} dxdy = 0, \\
&\iint_{I_{i,j} (\varsigma)} \frac{\partial w(x,y,\varsigma)}{\partial \varsigma} dxdy = 0.
\end{align}
\end{subequations}
From the Reynolds transport theorem, we have
\begin{equation}
\begin{split}
&\frac{d}{d \varsigma} 
\left(
A_{i,j}(\varsigma) \overline{U}_{i,j} (\varsigma) 
\right) 
= -\int_{\partial I_{i,j} (\varsigma)} 
F (u(x,y,\varsigma)) dl, \\
&\frac{d}{d \varsigma} 
\left(
A_{i,j}(\varsigma) \overline{V}_{i,j} (\varsigma) 
\right) 
= -\int_{\partial I_{i,j} (\varsigma)} 
F (v(x,y,\varsigma)) dl, \\
&\frac{d}{d \varsigma} 
\left(
A_{i,j}(\varsigma) \overline{W}_{i,j} (\varsigma) 
\right) 
= -\int_{\partial I_{i,j} (\varsigma)} 
F (w(x,y,\varsigma)) dl.
\end{split}
\end{equation}
where $F (u(x,y,\varsigma)) = -u(x,y,\varsigma) \dot{\mathbf{S}}(x,y) \cdot \mathbf{n}$, $\mathbf{n}$ is the unit outward normal to the cell boundary $\partial I_{i,j} (\varsigma)$. 
We employ a four-point Gauss-Lobatto quadrature formula 
$\left \{( x_s ^{(k)}, y_s ^{(k)},\sigma_{s}^{(k)}) \right \}_{s=1} ^4$ to approximate the line integrals on the $k$-th edge $e^{(k)}$ of $\partial I_{i,j} (\varsigma)$, for example,
\begin{equation}\label{GL-4}
\int_{\partial I_{i,j} (\varsigma)} 
F (u(x,y,\varsigma)) dl
\approx \sum ^{4} \limits_{k=1} 
\vert e^{(k)} \vert
\sum ^{4} \limits_{s=1} \sigma_{s}^{(k)} 
F \left(u(x_s ^{(k)}, y_s ^{(k)},\varsigma) \right),
\end{equation}
with $F \left(u(x_s ^{(k)}, y_s ^{(k)},\varsigma)\right)
= -u(x_s ^{(k)}, y_s ^{(k)},\varsigma) \dot{\mathbf{S}}(x_s ^{(k)}, y_s ^{(k)}) \cdot \mathbf{n}^{(k)}$. 
Here $\vert e^{(k)} \vert$ and $\mathbf{n}^{(k)}$ are the length and unit outward normal of the $k$-th edge $e^{(k)}$, respectively. 
The mesh movement velocity of Gauss-Lobatto points $\dot{\mathbf{S}}(x_s ^{(k)}, y_s ^{(k)})$ can be calculated by \eqref{2D-anyvelocity}. 
The flux function value $F \left(u(x_s ^{(k)}, y_s ^{(k)},\varsigma)\right)$ is approximated by numerical flux $\widehat{F}$. In this paper we choose the Lax-Friedrichs flux
\begin{equation}\label{LF-flux}
\widehat{F} (u^{in},u^{out}) 
= \frac{1}{2} \left(
F (u^{in}) + F (u^{out}) \right) 
- \frac{\alpha}{2} \left(
u^{out} - u^{in} \right),
\end{equation}
where $\alpha = \max\limits_u \vert F ^{'}(u) \vert
= \max\limits_u \vert \dot{\mathbf{S}} \cdot \mathbf{n}\vert$. $u^{in}$ and $u^{out}$ denote the interface values of $u$ at the Gauss-Lobatto points approximated by the reconstruction polynomial inside and outside (in the cell sharing the common edge) the cell $I_{i,j} (\varsigma)$ respectively. 
Consequently, the semi-discrete scheme is now given by
\begin{equation}\label{2D-semi}
\begin{split}
&\frac{d}{d \varsigma} 
\left(
A_{i,j}(\varsigma) \overline{U}_{i,j} (\varsigma) 
\right) 
= - \sum ^{4} \limits_{k=1} 
\vert e^{(k)} \vert
\sum ^{4} \limits_{s=1} \sigma_{s}^{(k)} 
\widehat{F} \left(u^{in}(x_s ^{(k)}, y_s ^{(k)},\varsigma),
u^{out}(x_s ^{(k)}, y_s ^{(k)},\varsigma)
\right) 
\equiv \mathcal{L} ^1_{i,j}
,\\
&\frac{d}{d \varsigma} 
\left(
A_{i,j}(\varsigma) \overline{V}_{i,j} (\varsigma) 
\right) 
= - \sum ^{4} \limits_{k=1} 
\vert e^{(k)} \vert
\sum ^{4} \limits_{s=1} \sigma_{s}^{(k)} 
\widehat{F} \left(v^{in}(x_s ^{(k)}, y_s ^{(k)},\varsigma),
v^{out}(x_s ^{(k)}, y_s ^{(k)},\varsigma)
\right) 
\equiv \mathcal{L} ^2_{i,j}
,\\
&\frac{d}{d \varsigma} 
\left(
A_{i,j}(\varsigma) \overline{W}_{i,j} (\varsigma) 
\right) 
= - \sum ^{4} \limits_{k=1} 
\vert e^{(k)} \vert
\sum ^{4} \limits_{s=1} \sigma_{s}^{(k)} 
\widehat{F} \left(w^{in}(x_s ^{(k)}, y_s ^{(k)},\varsigma),
w^{out}(x_s ^{(k)}, y_s ^{(k)},\varsigma)
\right)
\equiv \mathcal{L} ^3_{i,j}.
\end{split}
\end{equation}

We will use the HWENO reconstruction procedure, described in detail in Subsection~\ref{sec:2D-remapping-HWENO}, to evaluate the interface point value approximations from the cell averages and first-order moments. After that, we will further use the SSP Runge-Kutta time discretization described in Subsection~\ref{sec:2D-remapping-SSPRK3} to obtain a high-order scheme both in space and time.

\subsection{Genuinely two-dimensional derivative-based HWENO reconstruction}
\label{sec:2D-remapping-HWENO}

In order to obtain a high-order approximation to the interface values $u^{in}$, $u^{out}$, $v^{in}$, $v^{out}$, $w^{in}$, $w^{out}$ at Gauss quadrature points in \eqref{2D-semi}, we develop a real-2D fifth-order derivative-based HWENO reconstruction. Since the entire discussion in HWENO reconstruction is conducted at a fixed time $\varsigma$, we omit $\varsigma$ for simplicity of presentation in this subsection. 
The HWENO reconstruction is presented on nine adjacent quadrilateral cells
$\left \{ I_{i-1,j-1},I_{i,j-1},I_{i+1,j-1},
I_{i-1,j},I_{i,j},I_{i+1,j},
I_{i-1,j+1},I_{i,j+1},I_{i+1,j+1} \right \}$.
To ease description, let us relabel the stencils in a simpler order.
All the available values are denoted as $\left \{\overline{U}_k,\overline{V}_k,\overline{W}_k\right \}_{k=1}^9$.
It is worth pointing out that we must discard the first-order moments $\overline{V}_5$ and $\overline{W}_5$ in the central cell $I_{5}$ to guarantee stability.

Firstly, we select a large stencil $S_0 = \left \{ I_k \right \}_{k=1} ^9$ with the information mentioned in Fig. to obtain a quartic polynomial
$p_0(x,y) = \sum\limits^{l_1+l_2 \leqslant4}
_{l_1,l_2 \geqslant0} c^0 _{l_1,l_2} \xi^{l_1} \eta^{l_2}$, where the basis functions are
$$
\left \{ 1, \xi, \eta, \xi^2, \xi \eta, \eta^2,
\xi^3, \xi^2 \eta, \xi \eta^2, \eta^3,
\xi^4, \xi^3 \eta, \xi^2 \eta^2, \xi \eta^3, \eta^4 \right \}
\quad \text{with} \
\xi = \dfrac{x - x_{5}}
{ {A_{5}}^{\frac{1}{2}} },\
\eta = \dfrac{y - y_{5}}
{ {A_{5}}^{\frac{1}{2}} }.
$$
In a physically conservative manner, the quartic polynomial $p_0(x,y)$ satisfies the following seventeen constraints
\begin{subequations}
\begin{align}
&\iint_{I_{k}} p_0 (x,y) dxdy
= A_{k} \overline{U}_{k}
& k = 1,\dots,9 ,\label{2D-p0-exact}\\
&\begin{cases}
\displaystyle
\iint_{I_{k}} \frac{\partial p_0 (x,y)}{\partial x} dxdy
= A_{k} \overline{V}_{k} \\
\displaystyle
\iint_{I_{k}} \frac{\partial p_0 (x,y)}{\partial y} dxdy
= A_{k} \overline{W}_{k} 
\end{cases}
& k = 2,4,6,8 ,
\label{2D-p0-lsq}
\end{align}
\end{subequations}
among which nine conditions \eqref{2D-p0-exact} must be precisely met while the remaining eight conditions \eqref{2D-p0-lsq} are in a least square sense. 
Hardly can we provide the explicit expression of the integral in the above equations. Alternatively, we compute them exactly by a Gauss quadrature rule with 3$\times$3 points, which is described in Appendix~\ref{app:A}.

Next, to construct four linear polynomials
$\left \{ p_m(x,y) \right \}_{m=1} ^{4}$, 
we simply utilize $\overline{U}_{5}$ in the central cell and the cell averages in the neighboring cells.
The linear polynomials 
$p_m(x,y) =  c^m _{0,0} + c^m _{1,0} \xi +
c^m _{0,1} \eta$ are required to strictly satisfy 
\begin{equation}
\iint_{I_{k}} p_m (x,y) dxdy
=
A_k \overline{U}_{k},
\end{equation}
for 
$
m=1,~k=2,4,5;~~m=2,~k=2,5,6;~~m=3,~k=4,5,8;~~m=4,~k=5,6,8.
$

Problems with smooth solutions guarantee all the polynomials above could obtain their designed order, however, when it comes to solutions containing discontinuities, we have to adopt the thought of WENO, which has become a state-of-the-art methodology for handling strong oscillations and maintaining accuracy in smooth regions. 
Smoothness indicators $\left \{\beta_m\right \}_{m=0} ^4$ aim to measure how smooth the polynomials $\left \{ p_m(x,y) \right \}_{m=0} ^4$ are over the target cell $I_{5}$
\begin{equation}\label{2D-beta}
\beta_m = \sum^r _{|l|=1}
\vert I_{5} \vert ^{|l|-1}
\iint_{I_{5}}
\left( \frac{\partial^{|l|}}
{\partial x^{l_1} \partial y^{l_2}} p_m(x,y) \right)^2 dxdy,
\end{equation}
where $l=(l_1,l_2)$, $|l|=l_1+l_2$ and $r$ stands for the degree of the polynomial $p_m(x,y)$.

Take arbitrary positive linear weights $\left \{ \gamma_{m} \right \}_{m=0} ^{4}$ with $\gamma_0 \neq 0$, provided their sum is one.
According to a new parameter $\tau$, which measures the absolute difference between smoothness indicators
\begin{equation*}
\tau = \left(|\beta_0-\beta_1|+|\beta_0-\beta_2|
+|\beta_0-\beta_3|+|\beta_0-\beta_4|\right)^2  / 16.
\end{equation*}
And the nonlinear weights shall be computed by
\begin{equation*}
\omega_m=\frac{\bar{\omega}_m}{\sum^4 _{l=0} \bar{\omega}_l}
,\quad
\text{with} \
\bar{\omega}_m=\gamma_m
\left(1+\frac{\tau}{\beta_m + \varepsilon}\right),
\end{equation*}
where $\varepsilon$ is a small positive number to prevent the denominator from being zero, taken as $10^{-3}$ in the computation.
Ultimately, based on a convex combination of a fourth-degree polynomial with four linear polynomials, we can readily obtain the final polynomial
$P _{i,j} (x,y)$ for the cell $I_{i,j}$
\begin{equation}\label{2D-p}
P _{i,j} (x,y) =
\omega_0 \left (\frac{1}{\gamma_0} p_0 (x,y) -
\sum_{m=1} ^{4} \frac{\gamma_m}{\gamma_0} p_m (x,y) \right)
+ \sum_{m=1} ^{4} \omega_m p_m (x,y).
\end{equation}

Therefore, we can get the approximation for interface values (fifth-order for $u^{in}$, $u^{out}$ and fourth-order for $v^{in}$, $v^{out}$, $w^{in}$, $w^{out}$ at Gauss quadrature points in \eqref{2D-semi}
\begin{equation}
\begin{split}
&u^{in} (x_s ^{(k)}, y_s ^{(k)}) = 
P _{i,j} (x_s ^{(k)}, y_s ^{(k)}) , \\
&v^{in} (x_s ^{(k)}, y_s ^{(k)}) = 
\frac{\partial P _{i,j} (x_s ^{(k)}, y_s ^{(k)})}{\partial x} , \\
&w^{in} (x_s ^{(k)}, y_s ^{(k)}) = 
\frac{\partial P _{i,j} (x_s ^{(k)}, y_s ^{(k)})}{\partial y} .
\end{split}
\end{equation}

\subsection{Pseudo-time discretization and derivative correction}
\label{sec:2D-remapping-SSPRK3}


To obtain high accuracy in time discretization for the semi-discrete scheme \eqref{2D-semi}, the time marching is implemented by a strong stability preserving (SSP) Runge-Kutta method. As suggested in \cite{{FanQiuZhao2025,Zhangmin2023-FDHWENO}}, we correct the first-order moments in each Runge-Kutta stage to ensure stability. Finally, the fully-discrete scheme can be written as
\begin{equation}\label{2D-full-dis}
\begin{cases}
A_{i,j}^{n+1} 
\begin{bmatrix}
\overline{U}_{i,j} ^{(1)} \\
\overline{V}_{i,j} ^{(1)} \\
\overline{W}_{i,j} ^{(1)} \\
\end{bmatrix}
=
A_{i,j}^{n} 
\begin{bmatrix}
\overline{U}_{i,j} ^{n} \\
\widehat{V}_{i,j} ^{n} \\
\widehat{W}_{i,j} ^{n} \\
\end{bmatrix}
+ \Delta \varsigma
\begin{bmatrix}
\mathcal{L}^1_{i,j} (\overline{U}^{n},\overline{V}^{n},\overline{W}^{n},\varsigma^{n}) \\
\mathcal{L}^2_{i,j} (\overline{U}^{n},\overline{V}^{n},\overline{W}^{n},\varsigma^{n}) \\
\mathcal{L}^3_{i,j} (\overline{U}^{n},\overline{V}^{n},\overline{W}^{n},\varsigma^{n}) \\
\end{bmatrix}
, \\
\dfrac{A_{i,j}^{n} + A_{i,j}^{n+1} }{2}
\begin{bmatrix}
\overline{U}_{i,j} ^{(2)} \\
\overline{V}_{i,j} ^{(2)} \\
\overline{W}_{i,j} ^{(2)} \\
\end{bmatrix}
=
\dfrac{3}{4} A_{i,j}^{n}
\begin{bmatrix}
\overline{U}_{i,j} ^{n} \\
\widehat{V}_{i,j} ^{n} \\
\widehat{W}_{i,j} ^{n} \\
\end{bmatrix}
+
\dfrac{1}{4} A_{i,j}^{n+1} 
\begin{bmatrix}
\overline{U}_{i,j} ^{(1)} \\
\widehat{V}_{i,j} ^{(1)} \\
\widehat{W}_{i,j} ^{(1)} \\
\end{bmatrix}
+
\dfrac{1}{4} \Delta \varsigma
\begin{bmatrix}
\mathcal{L}^1_{i,j} (\overline{U}^{(1)},
\overline{V}^{(1)},\overline{W}^{(1)},\varsigma^{n+1}) \\
\mathcal{L}^2_{i,j} (\overline{U} ^{(1)},
\overline{V}^{(1)},\overline{W}^{(1)},\varsigma^{n+1}) \\
\mathcal{L}^3_{i,j} (\overline{U} ^{(1)},
\overline{V}^{(1)},\overline{W}^{(1)},\varsigma^{n+1}) \\
\end{bmatrix}
, \\
A_{i,j}^{n+1} 
\begin{bmatrix}
\overline{U}_{i,j} ^{n+1} \\
\overline{V}_{i,j} ^{n+1} \\
\overline{W}_{i,j} ^{n+1} \\
\end{bmatrix}
=
\dfrac{1}{3} A_{i,j}^{n} 
\begin{bmatrix}
\overline{U}_{i,j} ^{n} \\
\widehat{V}_{i,j} ^{n} \\
\widehat{W}_{i,j} ^{n} \\
\end{bmatrix}
+
\dfrac{A_{i,j}^{n} + A_{i,j}^{n+1}}{3}
\begin{bmatrix}
\overline{U}_{i,j} ^{(2)} \\
\widehat{V}_{i,j} ^{(2)} \\
\widehat{W}_{i,j} ^{(2)} \\
\end{bmatrix}
+
\dfrac{2}{3}
\Delta \varsigma
\begin{bmatrix}
\mathcal{L}^1_{i,j} (\overline{U}^{(2)},
\overline{V}^{(2)},\overline{W}^{(2)},\varsigma^{n+\frac12}) \\
\mathcal{L}^2_{i,j} (\overline{U}^{(2)},
\overline{V} ^{(2)},\overline{W}^{(2)},\varsigma^{n+\frac12}) \\
\mathcal{L}^3_{i,j} (\overline{U}^{(2)},
\overline{V} ^{(2)},\overline{W}^{(2)},\varsigma^{n+\frac12}) \\
\end{bmatrix} .
\end{cases}
\end{equation}
where $\overline{U}_{i,j} ^{(1)},\overline{V}_{i,j} ^{(1)},\overline{W}_{i,j} ^{(1)}$ are stage values at $\varsigma = \varsigma^{n+1}$; $\overline{U}_{i,j} ^{(2)},\overline{V}_{i,j} ^{(2)},\overline{W}_{i,j} ^{(2)}$ are stage values at $\varsigma = \varsigma^{n+\frac12}=\frac12(\varsigma^{n}+\varsigma^{n+1})$; and $\overline{U}_{i,j} ^{n+1},\overline{V}_{i,j} ^{n+1},\overline{W}_{i,j} ^{n+1}$ are final values at $\varsigma = \varsigma^{n+1}$.

It is worth pointing out that $\widehat{V}_{i,j} ^{*}$ and $\widehat{W}_{i,j} ^{*}$ ($\scriptstyle *=n,(1),(2)$) in \eqref{2D-full-dis} are the corrections of the first-order moments $\overline{V}_{i,j} ^{*}$ and $\overline{W}_{i,j} ^{*}$
\begin{equation}\label{2D-V-correction}
\begin{split}
\displaystyle
&\widehat{V}_{i,j} ^{*}
= \frac{1}{A_{i,j}^{*}}
\iint_{I_{i,j} ^{*}} 
\frac{\partial P^* _{i,j}(x,y)}{\partial x} dxdy,\\
&\widehat{W}_{i,j} ^{*}
= \frac{1}{A_{i,j}^{*}}
\iint_{I_{i,j} ^{*}} 
\frac{\partial P^* _{i,j}(x,y)}{\partial y} dxdy
\end{split}
\end{equation}
where $P^* _{i,j} (x,y)$ represents the reconstructed polynomial on cell $I_{i,j} ^*$ (with mesh area $A_{i,j}^{*}$) obtained by \eqref{2D-p} in each Runge-Kutta stage.

We calculate the time step $\Delta \varsigma$ by the CFL condition,
\begin{equation}
\Delta \varsigma = \frac{C_{cfl}}{\max 
\vert \dot{\mathbf{S}} \cdot \mathbf{n} \vert} \cdot 
\min (h_{\min}^{old} , h_{\min}^{new})
\end{equation}
where $C_{cfl}$ is a constant typically chosen to be 0.8 and $h_{\min}^{old}$ and $ h_{\min}^{new}$ are the minimum mesh size for the old and new meshes, respectively. 
It is necessary to reduce $\Delta \varsigma$ in order to ensure temporal accuracy. Referring to \cite{GuLiChengShu2023}, if $\Delta \varsigma$ is larger than $5h^{\frac53}$ in our numerical tests, we will set it to be $5h^{\frac53}$.

\subsection{Positivity-preserving property}
\label{sec:2D-remapping-pp}

We first consider the first-order remapping method in the two-dimensional case. For the first-order spatial approximation, $\mathbf{U}^{out}$ are taken as the cell averages $\overline{\mathbf{U}}^{out}_k$ in the neighboring cells of $I_{i,j}^n$ along the $k$-th edge $e^{(k)}$ and $\mathbf{U}^{in}=\overline{\mathbf{U}}_{i,j}^{n}$, then the scheme becomes 
\begin{equation}
A_{i,j}^{n+1} 
\overline{\mathbf{U}}_{i,j}^{n+1} 
=
A_{i,j}^{n} 
\overline{\mathbf{U}}_{i,j}^{n}
- \Delta \varsigma \sum ^{4} \limits_{k=1} 
\vert e^{(k)} \vert
\widehat{F} 
\left(
\overline{\mathbf{U}}_{i,j}^{n},
\overline{\mathbf{U}}^{out}_k
\right) .
\end{equation}
Noticing that 
$\sum ^{4} \limits_{k=1} 
\vert e^{(k)} \vert
\widehat{F} 
\left(
\overline{\mathbf{U}}_{i,j}^{n},
\overline{\mathbf{U}}_{i,j}^{n}
\right) 
= - \overline{\mathbf{U}}_{i,j}^{n}
\dot{\mathbf{S}}_{i,j}
\sum ^{4} \limits_{k=1} 
\vert e^{(k)} \vert \mathbf{n}^{(k)} = 0
$, where $\dot{\mathbf{S}}_{i,j}$ denotes the mesh movement velocity at the cell center, we have
\begin{equation}\label{pp-2d1or}
A_{i,j}^{n+1} 
\overline{\mathbf{U}}_{i,j}^{n+1} 
=
A_{i,j}^{n} 
\overline{\mathbf{U}}_{i,j}^{n}
- \Delta \varsigma \sum ^{4} \limits_{k=1} 
\vert e^{(k)} \vert
\left[
\widehat{F} 
\left(
\overline{\mathbf{U}}_{i,j}^{n},
\overline{\mathbf{U}}^{out}_k
\right) 
-
\widehat{F} 
\left(
\overline{\mathbf{U}}_{i,j}^{n},
\overline{\mathbf{U}}_{i,j}^{n}
\right) 
\right]
= \sum ^{4} \limits_{k=1} 
\vert e^{(k)} \vert
\widehat{\mathcal{F}}^m  ,
\end{equation}
where
$$
\widehat{\mathcal{F}}^m  
=
\frac{A_{i,j}^{n}}{\sum ^{4} \limits_{k=1} 
\vert e^{(k)} \vert}
\overline{\mathbf{U}}_{i,j}^{n}
- \Delta \varsigma 
\left(
\widehat{F} 
\left(
\overline{\mathbf{U}}_{i,j}^{n},
\overline{\mathbf{U}}^{out}_k
\right) 
-
\widehat{F} 
\left(
\overline{\mathbf{U}}_{i,j}^{n},
\overline{\mathbf{U}}_{i,j}^{n}
\right) 
\right)
$$
are the one-dimensional first-order remapping methods which have the same type with \eqref{pp-1d1or}. Similar to Proposition~\ref{prop:1d1or}, we have the following proposition for the scheme \eqref{pp-2d1or}.

\begin{prop}\label{prop:2d1or}
The first-order remapping method in the two-dimensional case \eqref{pp-2d1or} is positivity-preserving under the time step restriction
$$
\Delta \varsigma \leqslant 
\frac12 \min\limits_{i,j} 
\left\{
A_{i,j}^{n} \Big/ 
\left(
\sum ^{4} \limits_{k=1} 
\vert e^{(k)} \vert
\cdot
\max \vert \dot{\mathbf{S}} \cdot \mathbf{n} \vert
\right)
\right\}.
$$
\end{prop}

Next, we derive the sufficient conditions to enable our fifth-order HWENO remapping method in the two-dimensional case to have positivity-preserving property. 
Considering high-order numerical integration, we have to decompose the cell average $\overline{\mathbf{U}}_{i,j}^{n}$ by a $4 \times 4$-point tensor product Gauss-Lobatto quadrature rule (detailed in Appendix.~\ref{app:A}) as follows
\begin{equation}
\begin{split}
A_{i,j}^{n} \overline{\mathbf{U}}_{i,j}^{n} 
&= 
\iint_{I_{i,j} ^n} \mathbf{U} (x,y) dxdy
\approx
\iint_{I_{i,j} ^n} \mathbf{P}_{i,j} ^n (x,y) dxdy \\
&=
\int_{-\frac{1}{2}} ^{\frac{1}{2}}
\int_{-\frac{1}{2}} ^{\frac{1}{2}}
\mathbf{P}_{i,j} ^n (\psi_{i,j} (\xi,\eta))
\bigg| \frac{\partial \psi_{i,j} (\xi,\eta)}
{\partial(\xi,\eta)} \bigg|
d \xi d \eta \\
&= 
\sum\limits_{\alpha=1} ^4 
\sum\limits_{\beta=1} ^4
\omega_{\alpha} \omega_{\beta} 
\mathbf{P}_{i,j} ^n (\psi_{i,j} (\xi_{\alpha},\eta_{\beta}))
\bigg| \frac{\partial \psi_{i,j} (\xi,\eta)}
{\partial(\xi,\eta)} \bigg|_{(\xi_{\alpha},\eta_{\beta})} \\
&=\sum\limits_{\alpha=1} ^4 
\sum\limits_{\beta=1} ^4
\widetilde{\omega_{\alpha,\beta}}
\mathbf{U}_{i,j} ^{\alpha,\beta} 
\end{split}
\end{equation}
Here, $\mathbf{P}_{i,j} ^n (x,y)$ is the reconstructed polynomial on cell $I_{i,j} ^n$ obtained by \eqref{2D-p}, 
$\mathbf{U}_{i,j} ^{\alpha,\beta}$ are the values of $\mathbf{P}_{i,j} ^n (x,y)$ at the
corresponding Gauss-Lobatto quadrature points, 
the Jacobian for the coordinate transformation is $\vert J \vert _{i,j} ^{\alpha,\beta} = \bigg| \frac{\partial \psi_{i,j} (\xi,\eta)}
{\partial(\xi,\eta)} \bigg|_{(\xi_{\alpha},\eta_{\beta})}$, and simplified weights are denoted as 
$\widetilde{\omega_{\alpha,\beta}} = \omega_{\alpha} \omega_{\beta} \vert J \vert _{i,j} ^{\alpha,\beta}$. 

Notice that the values of the reconstruction polynomial at the Gauss-Lobatto quadrature points along its cell boundaries should be obtained from the interior of $I_{i,j}$, we redefine the notation for the boundary point values and ignore the subscript $i,j$ for simplicity, namely
\begin{equation}\label{gl-bd}
\mathbf{U}_{1,\alpha} ^{in}
=
\mathbf{U}_{i,j}^{1,\alpha},
\qquad
\mathbf{U}_{2,\alpha} ^{in}
=
\mathbf{U}_{i,j}^{\alpha,1},
\qquad
\mathbf{U}_{3,\alpha} ^{in}
=
\mathbf{U}_{i,j}^{4,\alpha},
\qquad
\mathbf{U}_{4,\alpha} ^{in}
=
\mathbf{U}_{i,j}^{\alpha,4}.
\end{equation}

The SSP Runge-Kutta method can be expressed as a convex combination of Euler forward time stepping, and hence maintains positivity-preserving whenever the Euler forward time stepping is positivity-preserving. To streamline the proof, we only discuss the Euler forward time stepping for time discretization here. 
The Euler forward time stepping for the semi-discrete HWENO remapping scheme \eqref{2D-semi} of $\mathbf{U}$ is given by
\begin{equation}\label{pp-2dhigh}
A_{i,j}^{n+1} 
\overline{\mathbf{U}}_{i,j}^{n+1} 
=
A_{i,j}^{n} 
\overline{\mathbf{U}}_{i,j}^{n}
- \Delta \varsigma \sum ^{4} \limits_{k=1} 
\vert e^{(k)} \vert
\sum ^{4} \limits_{\alpha=1} \omega_{\alpha}
\widehat{F} 
\left(
\mathbf{U}^{in} _{k,\alpha},
\mathbf{U}^{out} _{k,\alpha}
\right) .
\end{equation}
where the Gauss-Lobatto points used in the line integral on the right-hand side of the equation are located along cell boundaries and can be expressed in the form given in \eqref{gl-bd}. 
Noticing that $\omega_{1} = \omega_{4}$, we reformulate the area integral $\overline{\mathbf{U}}_{i,j}^{n}$ by expressing the line integrals over cell boundaries separately,
\begin{equation}\label{areaint-new}
\begin{split}
\overline{\mathbf{U}}_{i,j}^{n} 
& = 
\frac12 \overline{\mathbf{U}}_{i,j}^{n} + 
\frac12 \overline{\mathbf{U}}_{i,j}^{n}
\\
& = 
\frac{1}{2 A_{i,j}^{n}}
\left[
\sum\limits_{\alpha=1} ^4 
\omega_{1} \omega_{\alpha} 
\vert J \vert _{i,j} ^{1,\alpha}
\mathbf{U}_{1,\alpha} ^{in}
+ 
\sum\limits_{\alpha=1} ^4 
\omega_{4} \omega_{\alpha} 
\vert J \vert _{i,j} ^{4,\alpha}
\mathbf{U}_{3,\alpha} ^{in}
+
\sum\limits_{\alpha=1} ^4
\sum\limits_{\beta=2} ^3 
\widetilde{\omega_{\beta,\alpha}}
\mathbf{U}_{i,j} ^{\beta,\alpha} 
\right] 
\\
& ~~~~ +
\frac{1}{2 A_{i,j}^{n}}
\left[
\sum\limits_{\alpha=1} ^4 
\omega_{\alpha} \omega_{1}
\vert J \vert _{i,j} ^{\alpha,1}
\mathbf{U}_{2,\alpha} ^{in}
+ 
\sum\limits_{\alpha=1} ^4 
\omega_{\alpha} \omega_{4}
\vert J \vert _{i,j} ^{\alpha,4}
\mathbf{U}_{4,\alpha} ^{in}
+
\sum\limits_{\alpha=1} ^4 
\sum\limits_{\beta=2} ^3
\widetilde{\omega_{\alpha,\beta}}
\mathbf{U}_{i,j} ^{\alpha,\beta} 
\right] 
\\
& = 
\frac{\omega_{1}}{2 A_{i,j}^{n}}
\sum\limits_{\alpha=1} ^4 
\omega_{\alpha}
\left(
\vert J \vert _{i,j} ^{1,\alpha}
\mathbf{U}_{1,\alpha} ^{in}
+
\vert J \vert _{i,j} ^{\alpha,1}
\mathbf{U}_{2,\alpha} ^{in}
+
\vert J \vert _{i,j} ^{4,\alpha}
\mathbf{U}_{3,\alpha} ^{in}
+
\vert J \vert _{i,j} ^{\alpha,4}
\mathbf{U}_{4,\alpha} ^{in}
\right) 
\\
& ~~~~
+ \frac{1}{2 A_{i,j}^{n}}
\sum\limits_{\alpha=1} ^4 
\sum\limits_{\beta=2} ^3
\left(
\widetilde{\omega_{\beta,\alpha}}
\mathbf{U}_{i,j} ^{\beta,\alpha} 
+
\widetilde{\omega_{\alpha,\beta}}
\mathbf{U}_{i,j} ^{\alpha,\beta} 
\right)
\end{split}
\end{equation}
Substituting \eqref{areaint-new} into \eqref{pp-2dhigh}, we have
\begin{equation*}
\begin{split}
A_{i,j}^{n+1} 
\overline{\mathbf{U}}_{i,j}^{n+1} 
& =
\frac{\omega_{1}}{2}
\sum\limits_{\alpha=1} ^4 
\omega_{\alpha}
\left(
\vert J \vert _{i,j} ^{1,\alpha}
\mathbf{U}_{1,\alpha} ^{in}
+
\vert J \vert _{i,j} ^{\alpha,1}
\mathbf{U}_{2,\alpha} ^{in}
+
\vert J \vert _{i,j} ^{4,\alpha}
\mathbf{U}_{3,\alpha} ^{in}
+
\vert J \vert _{i,j} ^{\alpha,4}
\mathbf{U}_{4,\alpha} ^{in}
\right) \\
& ~~~~
+ \frac{1}{2}
\sum\limits_{\alpha=1} ^4 
\sum\limits_{\beta=2} ^3
\left(
\widetilde{\omega_{\beta,\alpha}}
\mathbf{U}_{i,j} ^{\beta,\alpha} 
+
\widetilde{\omega_{\alpha,\beta}}
\mathbf{U}_{i,j} ^{\alpha,\beta} 
\right)
- \Delta \varsigma \sum ^{4} \limits_{k=1} 
\vert e^{(k)} \vert
\sum ^{4} \limits_{\alpha=1} \omega_{\alpha}
\widehat{F} 
\left(
\mathbf{U}^{in} _{k,\alpha},
\mathbf{U}^{out} _{k,\alpha}
\right) .
\end{split}
\end{equation*}

By adding and subtracting $\Delta \varsigma \widehat{F} 
\left(
\mathbf{U}^{in} _{1,\alpha},
\mathbf{U}^{in} _{k,\alpha}
\right),~k=2,3,4$, the evolution equation of the cell average $\overline{\mathbf{U}}$ in the forward Euler time stepping turns into
\begin{equation*}
A_{i,j}^{n+1} 
\overline{\mathbf{U}}_{i,j}^{n+1} 
=
\frac{1}{2}
\sum\limits_{\alpha=1} ^4 
\sum\limits_{\beta=2} ^3
\left(
\widetilde{\omega_{\beta,\alpha}}
\mathbf{U}_{i,j} ^{\beta,\alpha} 
 + 
\widetilde{\omega_{\alpha,\beta}}
\mathbf{U}_{i,j} ^{\alpha,\beta} 
\right)
+
\frac{\omega_{1}}{2}
\sum\limits_{\alpha=1} ^4 
\omega_{\alpha}
\left(
\widehat{\mathcal{F}}_{\alpha}^1 +  \widehat{\mathcal{F}}_{\alpha}^2 +  
\widehat{\mathcal{F}}_{\alpha}^3 +  
\widehat{\mathcal{F}}_{\alpha}^4
\right) ,
\end{equation*}
where
\begin{align*}
\widehat{\mathcal{F}}_{\alpha}^1
={}&
\vert J \vert _{i,j} ^{1,\alpha}
\mathbf{U}_{1,\alpha} ^{in}
-\frac{2\Delta \varsigma}{\omega_{1}}
\bigg[
\vert e^{(1)} \vert
\widehat{F} 
\left(
\mathbf{U}^{in} _{1,\alpha},
\mathbf{U}^{out} _{1,\alpha}
\right) 
+
\vert e^{(2)} \vert
\widehat{F} 
\left(
\mathbf{U}^{in} _{1,\alpha},
\mathbf{U}^{in} _{2,\alpha}
\right) 
\\
& 
+\vert e^{(3)} \vert
\widehat{F} 
\left(
\mathbf{U}^{in} _{1,\alpha},
\mathbf{U}^{in} _{3,\alpha}
\right) 
+
\vert e^{(4)} \vert
\widehat{F} 
\left(
\mathbf{U}^{in} _{1,\alpha},
\mathbf{U}^{in} _{4,\alpha}
\right) 
\bigg],
\\[1ex]
\widehat{\mathcal{F}}_{\alpha}^2
={}&
\vert J \vert _{i,j} ^{\alpha,1}
\mathbf{U}_{2,\alpha} ^{in}
-\frac{2\Delta \varsigma}{\omega_{1}}
\vert e^{(2)} \vert
\bigg[
\widehat{F} 
\left(
\mathbf{U}^{in} _{2,\alpha},
\mathbf{U}^{out} _{2,\alpha}
\right) 
-
\widehat{F} 
\left(
\mathbf{U}^{in} _{1,\alpha},
\mathbf{U}^{in} _{2,\alpha}
\right) 
\Big],
\\[1ex]
\widehat{\mathcal{F}}_{\alpha}^3
={}&
\vert J \vert _{i,j} ^{4,\alpha}
\mathbf{U}_{3,\alpha} ^{in}
-\frac{2\Delta \varsigma}{\omega_{1}}
\vert e^{(3)} \vert
\bigg[
\widehat{F} 
\left(
\mathbf{U}^{in} _{3,\alpha},
\mathbf{U}^{out} _{3,\alpha}
\right) 
-
\widehat{F} 
\left(
\mathbf{U}^{in} _{1,\alpha},
\mathbf{U}^{in} _{3,\alpha}
\right) 
\Big],
\\[1ex]
\widehat{\mathcal{F}}_{\alpha}^4
={}&
\vert J \vert _{i,j} ^{\alpha,4}
\mathbf{U}_{4,\alpha} ^{in}
-\frac{2\Delta \varsigma}{\omega_{1}}
\vert e^{(4)} \vert
\bigg[
\widehat{F} 
\left(
\mathbf{U}^{in} _{4,\alpha},
\mathbf{U}^{out} _{4,\alpha}
\right) 
-
\widehat{F} 
\left(
\mathbf{U}^{in} _{1,\alpha},
\mathbf{U}^{in} _{4,\alpha}
\right) 
\Big].
\end{align*}

$\widehat{\mathcal{F}}_{\alpha}^1$ is the two-dimensional first-order remapping methods which are of the same form as \eqref{pp-2d1or}. $\widehat{\mathcal{F}}_{\alpha}^k,~k=2,3,4$ are the one-dimensional first-order remapping methods which have the same type with \eqref{pp-1d1or}. Noticing that the introduction of first-order moment information does not affect the overall proof procedure, the HWENO remapping method \eqref{pp-2dhigh} remains positivity-preserving as long as the sufficient condition $\mathbf{U}_{i,j} ^{\alpha,\beta} \in \mathcal{G}$ is satisfied. 

\begin{prop}\label{prop:2dhigh}
If $\mathbf{U}_{i,j} ^{\alpha,\beta} \in \mathcal{G}$ for all $(x_{\alpha},y_{\beta}) \in S_{i,j}$ and all $i=1,\dots,N_x,\
j=1,\dots,N_y$, the fifth-order HWENO remapping method in the two-dimensional case \eqref{pp-2dhigh} is positivity-preserving under the time step restriction
$$
\Delta \varsigma \leqslant 
\frac{\omega_1}{4} \min\limits_{i,j,\alpha,\beta} 
\left\{
\vert J \vert _{i,j} ^{\alpha,\beta} \Big/ 
\left(
\sum ^{4} \limits_{k=1} 
\vert e^{(k)} \vert
\cdot
\max \vert \dot{\mathbf{S}} \cdot \mathbf{n} \vert
\right)
\right\}.
$$
\end{prop}

To ensure that the sufficient condition $\left\{
\mathbf{U}_{i,j} ^{\alpha,\beta} \in \mathcal{G} \ \vert \
(x_{\alpha},y_{\beta}) \in S_{i,j}
\right\}$ for all $i,~j$ is satisfied, we need to impose a scaling positivity-preserving limiter on the reconstructed polynomial $\mathbf{P}_{i,j} ^n (x,y) = \big(\rho_{i,j} ^n (x,y),\mathbf{m}_{i,j} ^n (x,y),E_{i,j} ^n (x,y)\big)^T$ to modify it into a new polynomial $\widetilde{\mathbf{P}}_{i,j} ^n (x,y)$. The modified polynomial $\widetilde{\mathbf{P}}_{i,j} ^n (x,y)$ satisfies that all its point values $\mathbf{U}_{i,j} ^{\alpha,\beta} = \widetilde{\mathbf{P}}_{i,j} ^n (x_{\alpha},y_{\beta})$ at the corresponding Gauss-Lobatto quadrature points are positive. 
The implementation is similar to that for the one-dimensional case in Subsection~\ref{sec:1D-remapping-pp} and is described in two independent steps as follows, and we omit the subscript $i,~j$ and superscript $n$ for notational simplicity:

\begin{enumerate}
    \item Modification of density polynomial $\rho(x,y)$

Define $\rho^{\min}=\min\limits_{(x,y)\in S}  \rho(x,y)$. 
Assume that $\{ \overline{\rho}_{i,j} \geqslant \varepsilon_{pos}, ~\forall i,~j \}$, where  $\varepsilon_{pos}$ is a small positive number taken as $10^{-13}$ to prevent the denominator from becoming zero in the computation of internal energy $e$. 
If $\rho^{\min}<\varepsilon_{pos}$, we modify the density polynomial $\rho(x,y)$ into $\widehat{\rho}(x,y)$ as
\begin{equation}
\widehat{\rho}(x,y) = \theta_1 \rho(x,y) + (1-\theta_1) \bar{\rho} ,\quad
\theta_1 = \frac{\bar{\rho}-\varepsilon_{pos}}{\bar{\rho}-\rho^{\min}}.
\end{equation}
Otherwise, define $\widehat{\rho}(x,y) = \rho(x,y)$.
Then we can get the intermediate polynomials 
$\widehat{\mathbf{P}}(x,y) = \left(\widehat{\rho}(x,y),\mathbf{m}(x,y),E(x,y)\right)^T$.

\item Modification of internal energy

Compute the internal energy $\hat{e}(x,y) = e(\widehat{\mathbf{P}}(x,y))$ of polynomial $\widehat{\mathbf{P}}(x,y)$ at all Gauss-Lobatto quadrature points in $S$
and
define $e^{\min} = \min\limits_{(x,y)\in S} \hat{e}(x,y)$. 
If $e^{\min}<0$, the final modified polynomial $\widetilde{\mathbf{P}}(x,y)$ is defined as
\begin{equation}
\widetilde{\mathbf{P}}(x,y) = 
\theta_2 \widehat{\mathbf{P}}(x,y) + 
(1 - \theta_2) \overline{\mathbf{U}},\quad
\theta_2 = 
\frac{e(\overline{\mathbf{U}})}
{e(\overline{\mathbf{U}}) - e^{\min}} .
\end{equation}
Otherwise, define $\widetilde{\mathbf{P}}(x,y) = \widehat{\mathbf{P}}(x,y)$.
\end{enumerate}

The preservation of conservation, positivity and accuracy of the polynomial $\widetilde{\mathbf{P}}(x,y)$ can be proven as in the one-dimensional case.



\section{Two-dimensional RMM-HWENO method}
\label{sec:2D-remapping-RMM-HWENO}

Similar to the one-dimensional case, the two-dimensional
RMM-HWENO method can also be decoupled into three independent components.
With the two-dimensional HWENO remapping procedure established in the preceding section, we focus here on extending the existing derivative-based
HWENO scheme on uniform rectangular meshes
\cite{ChenZhao2026} to general quadrilateral meshes
for solving two-dimensional hyperbolic conservation laws.

\subsection{Derivative-based HWENO scheme on fixed quadrilateral meshes}
\label{sec:2D-fixed}

Consider two-dimensional scalar hyperbolic conservation laws
\begin{equation}\label{2D-law}
\begin{cases}
u_t + \nabla \cdot\mathbf{F}= 0 , \quad \mathbf{F} = (f,g),  \\
u(\bm{x},0) = u_0 (\bm{x}) , \quad \bm{x}=(x,y).
\end{cases}
\end{equation}

Taking the partial derivative of \eqref{2D-law} with respect to $x$ and $y$, respectively, we have 
\begin{equation}\label{2D-law-uvw}
\begin{cases}
u_t + \nabla \cdot\mathbf{F}^{u}= 0 , 
\quad \mathbf{F}^{u} = (f,g),  \\
v_t + \nabla \cdot\mathbf{F}^{v}= 0 , 
\quad \mathbf{F}^{v} = (f^{v},g^{v}),  \\
w_t + \nabla \cdot\mathbf{F}^{w}= 0 , 
\quad \mathbf{F}^{w} = (f^{w},g^{w}),  \\
\end{cases}
\end{equation}
where $v = u_x$, $w = u_y$, $f^{v}(u,v) = f'(u) \cdot v$, 
$g^{v}(u,v) = g'(u) \cdot v$, $f^{w}(u,w) = f'(u) \cdot w$, $g^{w}(u,w) = g'(u) \cdot w$. We integrate \eqref{2D-law-uvw} over the target cell $I_{i,j}$ and use the Green's theorem to obtain the integral form as 
\begin{equation}\label{2D-law-integral}
\begin{cases}
\displaystyle
\frac{d \overline{U}_{i,j} (t)}{dt} =
-\frac{1}{| A_{i,j}|} 
\int_{\partial I_{i,j}}
\mathbf{F}^{u} \cdot \mathbf{n} dl, \\
\displaystyle
\frac{d \overline{V}_{i,j} (t)}{dt} =
-\frac{1}{| A_{i,j}|} \int_{\partial I_{i,j}}
\mathbf{F}^{v} \cdot \mathbf{n} dl, \\
\displaystyle
\frac{d \overline{W}_{i,j} (t)}{dt} =
-\frac{1}{| A_{i,j}|} \int_{\partial I_{i,j}}
\mathbf{F}^{w} \cdot \mathbf{n} dl. \\
\end{cases}
\end{equation}
Similar to \eqref{GL-4} and \eqref{LF-flux}, we adopt a four-point Gauss-Lobatto quadrature formula to approximate the line integrals on the $k$-th edge $e^{(k)}$ of $\partial I_{i,j}$ and a numerical flux to approximate the flux function on each edge, where $\vert e^{(k)} \vert$ and $\mathbf{n}^{(k)}$ are the length and unit outward normal of the $k$-th edge $e^{(k)}$, respectively. Then, we can get the semi-discrete finite volume HWENO scheme of \eqref{2D-law-integral} as
\begin{equation}\label{2D-law-semi}
\begin{cases}
\displaystyle
\frac{d \overline{U}_{i,j} (t)}{dt} =
-\frac{1}{| A_{i,j}|} 
\sum ^{4} \limits_{k=1} 
\vert e^{(k)} \vert
\sum ^{4} \limits_{s=1} \sigma_{s}^{(k)} 
\widehat{\mathbf{F}^{u}}(\bm{x}_s^{(k)})
\equiv \mathcal{L} ^u_{i,j}, \\
\displaystyle
\frac{d \overline{V}_{i,j} (t)}{dt} =
-\frac{1}{| A_{i,j}|} 
\sum ^{4} \limits_{k=1} 
\vert e^{(k)} \vert
\sum ^{4} \limits_{s=1} \sigma_{s}^{(k)} 
\widehat{\mathbf{F}^{v}}(\bm{x}_s^{(k)})
\equiv \mathcal{L} ^v_{i,j}, \\
\displaystyle
\frac{d \overline{W}_{i,j} (t)}{dt} =
-\frac{1}{| A_{i,j}|} 
\sum ^{4} \limits_{k=1} 
\vert e^{(k)} \vert
\sum ^{4} \limits_{s=1} \sigma_{s}^{(k)} 
\widehat{\mathbf{F}^{w}}(\bm{x}_s^{(k)})
\equiv \mathcal{L} ^w_{i,j}. \\
\end{cases}
\end{equation}
Here, for example, $\widehat{\mathbf{F}^{u}}(\bm{x}_s^{(k)})$ is the Lax-Friedrichs numerical flux \cite{Lax1954-LF-flux} defined by $\forall \bm{x}\in e^{(k)}$,
\begin{equation}\label{flux}
\widehat{\mathbf{F}^{u}}(\bm{x}) =
\frac{1}{2} \big( \mathbf{F}^{u} (u^{ext} ) + \mathbf{F}^{u} (u^{int} )\big)
\cdot \mathbf{n}^{(k)}
- \frac{\alpha}{2} (u^{ext} - u^{int}), \quad 
\alpha = \max_{u}\left( {\mathbf{F}^{u}}^{'} \cdot \mathbf{n}^{(k)} \right).
\end{equation}
The notations $u^{ext}=u^{ext}(\bm{x})$ and $u^{int}=u^{int}(\bm{x})$ are the values on the edge $e^{(k)}$ obtained from the exterior and the interior of $I_{i,j}$ respectively.

We use the same polynomial $P_{i,j}(x,y)$ \eqref{2D-p} mentioned in Subsection \ref{sec:2D-remapping-HWENO} to approximate all the required Gauss point values and adopt a strong stability preserving (SSP) Runge-Kutta method for time discretization. Finally, the fully-discrete scheme for \eqref{2D-law-semi} can be written as
\begin{equation}\label{2d-law-full-dis}
\begin{cases}
\mathbf{\Phi}_{i,j} ^{(1)} 
=
\mathbf{\Phi}_{i,j} ^{n,c} 
+ \Delta t \mathbf{L}_{i,j} (\mathbf{\Phi}_{i,j} ^{n} )
, \\
\mathbf{\Phi}_{i,j} ^{(2)} 
=
\dfrac{3}{4}
\mathbf{\Phi}_{i,j} ^{n,c} 
+
\dfrac{1}{4} 
\mathbf{\Phi}_{i,j} ^{(1),c}
+
\dfrac{1}{4}
\Delta t \mathbf{L}_{i,j} (\mathbf{\Phi}_{i,j} ^{(1)} )
, \\
\mathbf{\Phi}_{i,j} ^{n+1}
=
\dfrac{1}{3}
\mathbf{\Phi}_{i,j} ^{n,c} 
+
\dfrac{2}{3}
\mathbf{\Phi}_{i,j} ^{(2),c}
+
\dfrac{2}{3}
\Delta t \mathbf{L}_{i,j} (\mathbf{\Phi}_{i,j} ^{(2)} ).
\end{cases}
\end{equation}
where $\mathbf{\Phi}_{i,j} ^{*} = [
\overline{U}_{i,j} ^{*} ,
\overline{V}_{i,j} ^{*} ,
\overline{W}_{i,j} ^{*} ] $, 
$\mathbf{\Phi}_{i,j} ^{*,c} = [
\overline{U}_{i,j} ^{*} ,
\overline{V}_{i,j} ^{*,c} ,
\overline{W}_{i,j} ^{*,c} ] $ and 
$\mathbf{L}_{i,j} = [\mathcal{L}^u_{i,j},
\mathcal{L}^v_{i,j},
\mathcal{L}^w_{i,j}]$. 
It is worth pointing out that $\overline{V}_{i,j} ^{*,c}$ and $\overline{W}_{i,j} ^{*,c}$ ($\scriptstyle *=n,(1),(2)$) are the corrections of the first-order moments $\overline{V}_{i,j} ^{*}$ and $\overline{W}_{i,j} ^{*}$
\begin{equation*}\label{VW-correction}
\begin{split}
\displaystyle
\overline{V}_{i,j} ^{*,c}
&=
\frac{1}{A_{i,j}^{*}}
\iint_{I_{i,j} ^{*}} 
\frac{\partial P^* _{i,j}(x,y)}{\partial x} dxdy,\\
\displaystyle
\overline{W}_{i,j} ^{*,c}
&=
\frac{1}{A_{i,j}^{*}}
\iint_{I_{i,j} ^{*}} 
\frac{\partial P^* _{i,j}(x,y)}{\partial y} dxdy,
\end{split}
\end{equation*}
where $P^* _{i,j} (x,y)$ represents the reconstructed polynomial obtained in each Runge-Kutta stage.

\section{Numerical results}
\label{sec:tests}

\subsection{Numerical results of HWENO remapping}
\label{sec:tests for remapping}

In this section, numerical results of certain one- and two-dimensional benchmarks are provided to demonstrate the robustness, fifth-order accuracy, high resolution, high efficiency, positivity-preserving, and essentially non-oscillatory properties of the proposed HWENO remapping method with a scaling positivity-preserving limiter (PP-limiter). 

We perform the tests on a third-order MRWENO remapping algorithm (MRWENO-3) and a fifth-order MRWENO remapping algorithm (MRWENO-5) for comparison, which are designed by replacing the HWENO reconstruction with the MRWENO reconstruction \cite{ZhuShu2018,ZhuShu2019} in the previous section. 
The third-order MRWENO remapping method shares the same stencil size as the fifth-order HWENO remapping method since they only adopt the nearest neighboring cells. However, the fifth-order MRWENO remapping method adopts a much larger stencil.

To mimic dynamic point relocation, it is customary to remap the solutions on a sequence of meshes $\left \{ \mathcal{M} ^{l} \right \}_{l=1}^L$ by imposing small perturbations on internal vertices of uniform mesh $\mathcal{M}^0$ as in \cite{Berndt2011,GuLiChengShu2023}. To be specific, we take
\begin{subequations}
\begin{align}
&~~~x_{i} ^{l} = x_{i} ^{0} + \frac{l}{10L}
\sin(\pi x_{i} ^{0}),\label{mesh-m1}\\
&\begin{cases}
x_{i,j} ^{l} = x_{i,j} ^{0} + \frac{l}{10L}
\sin(\pi x_{i,j} ^{0}) \sin(\pi y_{i,j} ^{0}),
\\
y_{i,j} ^{l} = y_{i,j} ^{0} + \frac{l}{10L}
\sin(\pi x_{i,j} ^{0}) \sin(\pi y_{i,j} ^{0}),\label{mesh-m2}
\end{cases}
\end{align}
\end{subequations}
where $x_{i} ^{l}$ and $(x_{i,j} ^{l},y_{i,j} ^{l})$ are the actual node position of mesh $\mathcal{M} ^{l}$ for 1D and 2D cases, respectively. Note that the old and new meshes have the same number of nodes and cells, and here the boundary points of the meshes remain the same just for simplicity.

We compare different remapping methods using a cyclic remapping process. To that end, remapping is performed from $\mathcal{M}^k$ to $\mathcal{M}^{k+1}$ with $k = 0,\dots,L-1$, and then in reverse order back to $\mathcal{M}^0$. We use several remapping steps equal to the spatial resolution.

Our methodology of cyclic remapping is based on a set of pure scalar or multi-component remapping test cases. In both situations, initial and final meshes are the same uniform mesh $\mathcal{M}^0$, leading to a simple way to measure the error by monitoring the discrepancy between initial and final remapped cell information on the uniform mesh $\mathcal{M}^0$. For example, the errors for cell averages of density $\rho$ in 2D multi-component cases are given by
\begin{equation}
\begin{split}
&\epsilon_1 = \frac{1}{N_xN_y}
\sum\limits_{i=1}^{N_x}
\sum\limits_{j=1}^{N_y} 
\vert \overline{\rho}_{i,j}^{\text{initial}} -\overline{\rho}_{i,j}^{\text{final}} \vert ,\\
&\epsilon_{\infty} = \max_{i,j} 
\vert \overline{\rho}_{i,j}^{\text{initial}} -\overline{\rho}_{i,j}^{\text{final}} \vert .
\end{split}
\end{equation}

For the reconstructions of the spatial stencils at the boundaries, we generate the neighboring cells of the boundary cells as ghost cells (outside the computational domain), which is applicable for different types of boundary conditions (periodic, wall, inflow, and outflow, etc.). 
The linear weights of the low-degree polynomials in the HWENO reconstruction are set to $0.01$ both in one- and two-dimensional cases.

\begin{example}\label{ex:1D-remap}
(1D accuracy test)
\end{example}

We begin by verifying that the HWENO remapping method in the one-dimensional case can achieve fifth-order accuracy when the solution is sufficiently smooth. The following smooth function with periodic boundary conditions is chosen for the accuracy test
\begin{equation*}
u(x) = 1 + (1-10^{-10}) \sin(\pi x) , \quad x \in [0,2].
\end{equation*}
After conducting a cyclic remapping test, the errors and orders for cell averages of $u$ in the HWENO, MRWENO-3, and MRWENO-5 remapping methods are given in Table \ref{Tab:1D accuracy}. 
It shows that our HWENO remapping method achieves fifth-order accuracy both in $L^1$- and $L^{\infty}$-norms and is more accurate than both the MRWENO-3 and MRWENO-5 remapping methods in the sense that the former leads to a smaller error than the latter under the same mesh size.

Since the HWENO remapping method transfers not only cell averages but also first-order moments, we also list the errors and orders for first-order moments of $u$ in the HWENO remapping method in Table \ref{Tab:1D accuracy-V}. We can see that the first-order moments of the solution in our proposed HWENO remapping method can also achieve the expected fourth-order accuracy during the remapping process.

\begin{table}[ht!]\small
\centering
\caption{{\bf Example}~\ref{ex:1D-remap}.
The errors and orders in $L^1$- and $L^\infty$-norms for cell averages of $u$ in the HWENO, MRWENO-3, and MRWENO-5 remapping methods.}
\vspace{8pt}
\begin{tabular} {c|cccc}
\toprule
Mesh & $L^1$-error &  order & $L^\infty$-error & order \\
\midrule
HWENO &     &     &     &    \\
40 & 9.06E-7 & - & 4.59E-6 & - \\
80 & 5.66E-9 & 7.32 & 3.56E-8 & 7.01 \\
120 & 5.43E-10 & 5.78 & 2.25E-9 & 6.81 \\
160 & 1.30E-10 & 4.98 & 3.50E-10 & 6.47 \\
200 & 4.28E-11 & 4.97 & 1.05E-10 & 5.38 \\
240 & 1.73E-11 & 4.97 & 4.22E-11 & 5.02 \\
\midrule
MRWENO-3 &     &     &     &     \\
40 & 1.42E-4 & - & 2.74E-4 & - \\
80 & 1.78E-5 & 2.99 & 3.47E-5 & 2.98 \\
120 & 5.28E-6 & 3.00 & 1.03E-5 & 2.99 \\
160 & 2.23E-6 & 3.00 & 4.35E-6 & 3.00 \\
200 & 1.14E-6 & 3.00 & 2.23E-6 & 3.00 \\
240 & 6.60E-7 & 3.00 & 1.29E-6 & 3.00 \\
\midrule
MRWENO-5 &     &     &     &     \\
40 & 8.54E-7 & - & 2.23E-6 & - \\
80 & 2.84E-8 & 4.91 & 6.28E-8 & 5.15 \\
120 & 4.05E-9 & 4.80 & 8.94E-9 & 4.81 \\
160 & 1.06E-9 & 4.65 & 2.35E-9 & 4.64 \\
200 & 3.90E-10 & 4.49 & 8.74E-10 & 4.44 \\
240 & 1.77E-10 & 4.32 & 4.03E-10 & 4.24 \\
\bottomrule
\end{tabular}
\label{Tab:1D accuracy}
\end{table}

\begin{table}[ht!]\small
\centering
\caption{{\bf Example}~\ref{ex:1D-remap}.
The errors and orders in $L^1$- and $L^\infty$-norms for first-order moments of $u$ in the HWENO remapping method.}
\vspace{8pt}
\begin{tabular} {c|cccc}
\toprule
Mesh  & $L^1$-error &  order & $L^\infty$-error & order \\
\midrule
40 & 1.31E-4 & - & 1.05E-3 & - \\
80 & 6.40E-7 & 7.68 & 3.33E-6 & 8.30 \\
120 & 9.06E-8 & 4.82 & 1.32E-7 & 7.97 \\
160 & 2.73E-8 & 4.16 & 4.81E-8 & 3.50 \\
200 & 1.10E-8 & 4.06 & 1.91E-8 & 4.14 \\
240 & 5.29E-9 & 4.03 & 7.79E-9 & 4.91 \\
\bottomrule
\end{tabular}
\label{Tab:1D accuracy-V}
\end{table}

\begin{example}\label{ex:2D-remap}
(2D accuracy test)
\end{example}

This example is used to verify the fifth-order accuracy of the HWENO remapping method in a two-dimensional case. 
We test the cyclic remapping for the vector of conserved variables $\mathbf{U} = (\rho,m,n,E)^T$ with the ideal equation of state (EOS) for the perfect gas 
$E = \frac{p}{\gamma-1}
+\frac{m^2+n^2}{2\rho}$, where $p$ denotes the pressure and $\gamma$ denotes the ratio of specific heats. 
The initial condition is 
\begin{equation*}
(\rho,\mu,\nu,p,\gamma) = (
1 + (1-10^{-10}) \sin(\pi (x+y)) ,
1,1,1,1.4),
\quad x \in [0,2], \quad y \in [0,2]
\end{equation*}
with periodic boundary conditions in all directions.

In Tables \ref{Tab:2D accuracy-U} and \ref{Tab:2D accuracy-VW}, we summarize the remapping errors of cell averages and first-order moments in a cyclic remapping process and therefore see that the HWENO remapping method achieves fifth-order accuracy for cell averages and fourth-order accuracy for first-order moments. 
Similar to {\bf Example}~\ref{ex:1D-remap}, the errors of cell averages obtained by the HWENO remapping method are much smaller than both the MRWENO-3 and MRWENO-5 remapping methods under the same mesh size.

\begin{table}[ht!]\small
\centering
\caption{{\bf Example}~\ref{ex:2D-remap}.
The errors and orders in $L^1$- and $L^\infty$-norms for cell averages of density $\rho$ in the HWENO, MRWENO-3, and MRWENO-5 remapping methods.}
\vspace{8pt}
\begin{tabular} {c|ccccc}
\toprule
Mesh & $L^1$-error &  order & $L^\infty$-error & order & CPU \\
\midrule
HWENO &     &     &     &    &    \\
16 $\times$ 16 & 1.05E-3 & - & 1.16E-2 & - & 1.72E+0\\
32 $\times$ 32 & 3.05E-6 & 8.43 & 2.43E-5 & 8.89 & 4.00E+1\\
48 $\times$ 48 & 1.06E-7 & 8.29 & 3.82E-7 & 10.24 &2.60E+2\\
64 $\times$ 64 & 2.49E-8 & 5.03 & 9.12E-8 & 4.98 &9.61E+2\\
80 $\times$ 80 & 8.13E-9 & 5.01 & 3.01E-8 & 4.98 &2.71E+3\\
96 $\times$ 96 & 3.26E-9 & 5.01 & 1.21E-8 & 4.97 &5.60E+3\\
\midrule
MRWENO-3 &     &     &     &    &  \\
16 $\times$ 16 & 1.82E-2 & - & 6.44E-2 & - & 8.04E-2 \\
32 $\times$ 32 & 3.75E-3 & 2.28 & 2.29E-2 & 1.49 & 1.16E+0\\
48 $\times$ 48 & 5.49E-4 & 4.74 & 4.25E-3 & 4.16 & 5.62E+0\\
64 $\times$ 64 & 1.67E-4 & 4.14 & 9.22E-4 & 5.31 & 1.74E+1\\
80 $\times$ 80 & 8.43E-5 & 3.06 & 4.93E-4 & 2.80 & 4.44E+1\\
96 $\times$ 96 & 5.00E-5 & 2.86 & 2.95E-4 & 2.81 & 9.60E+1\\
\midrule
MRWENO-5 &     &     &     &    &  \\
16 $\times$ 16 & 1.14E-3 & - & 2.97E-3 & - & 3.52E+0\\
32 $\times$ 32 & 5.08E-5 & 4.49 & 1.50E-4 & 4.31 & 7.84E+1\\
48 $\times$ 48 & 7.27E-6 & 4.80 & 2.22E-5 & 4.72 & 4.87E+2\\
64 $\times$ 64 & 1.78E-6 & 4.89 & 5.50E-6 & 4.84 & 1.80E+3\\
80 $\times$ 80 & 5.92E-7 & 4.93 & 1.83E-6 & 4.93 & 5.01E+3\\
96 $\times$ 96 & 2.40E-7 & 4.95 & 7.43E-7 & 4.94 & 1.17E+4\\
\bottomrule
\end{tabular}
\label{Tab:2D accuracy-U}
\end{table}

\begin{table}[ht!]\small
\centering
\caption{{\bf Example}~\ref{ex:2D-remap}.
The errors and orders in $L^1$- and $L^\infty$-norms for first-order moments of density $\rho$ in the HWENO remapping method. The first-order moments in $x$- and $y$- directions are identical due to mesh symmetry in \eqref{mesh-m2}.}
\vspace{8pt}
\begin{tabular} {c|cccc}
\toprule
Mesh & $L^1$-error &  order & $L^\infty$-error & order  \\
\midrule
16 $\times$ 16 & 1.55E-2 & - & 1.10E-1 & - \\
32 $\times$ 32 & 8.05E-5 & 7.58 & 6.38E-4 & 7.43 \\
48 $\times$ 48 & 3.80E-6 & 7.53 & 7.50E-6 & 10.96 \\
64 $\times$ 64 & 1.12E-6 & 4.25 & 2.18E-6 & 4.30 \\
80 $\times$ 80 & 4.47E-7 & 4.11 & 8.45E-7 & 4.24 \\
96 $\times$ 96 & 2.12E-7 & 4.07 & 3.93E-7 & 4.20 \\
\bottomrule
\end{tabular}
\label{Tab:2D accuracy-VW}
\end{table}

\begin{example}\label{ex:2D-remap-CPU}
(2D efficiency test)
\end{example}

\begin{figure}[H]
\centering
\subfigure{
\includegraphics[width=0.45\textwidth]{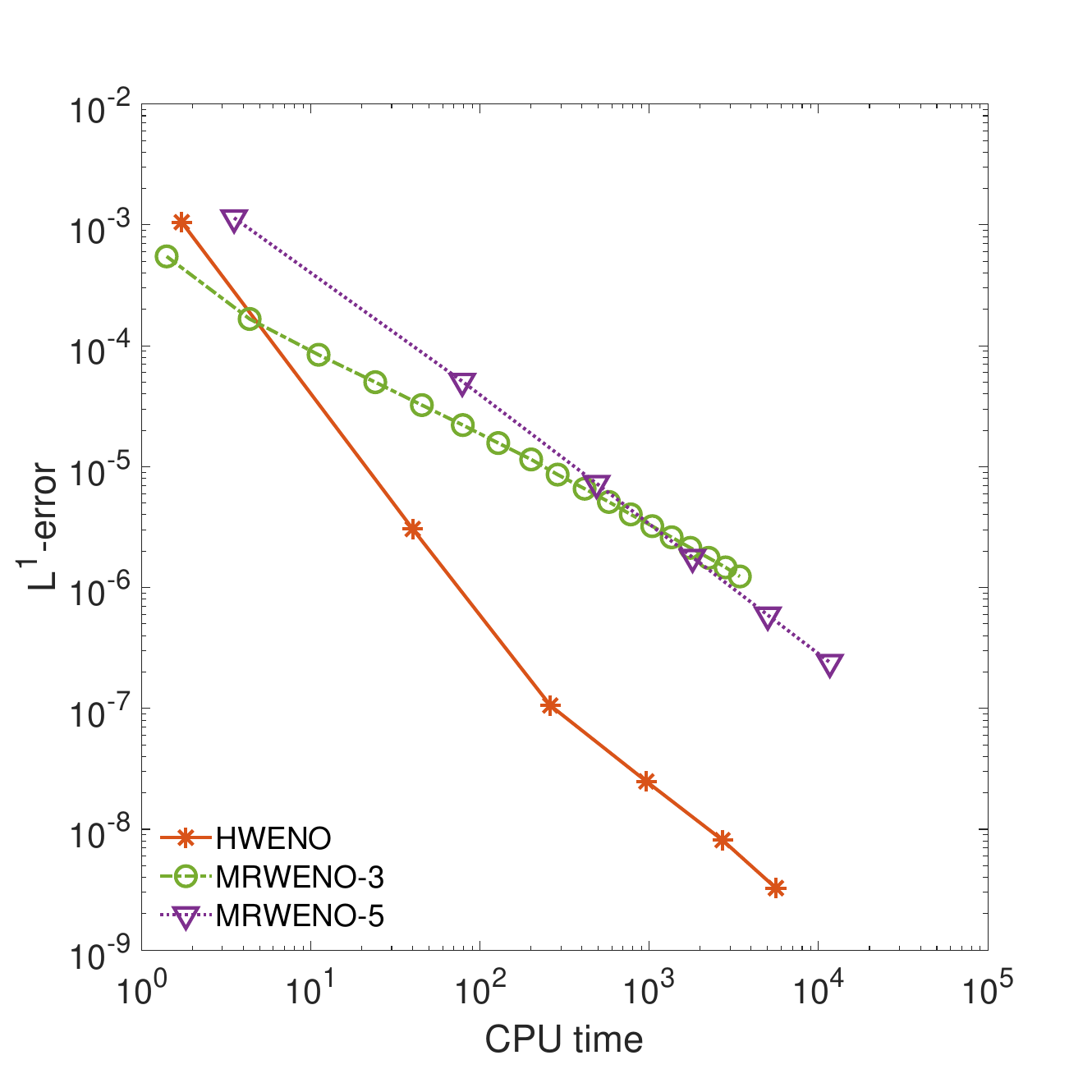}}
\subfigure{
\includegraphics[width=0.45\textwidth]{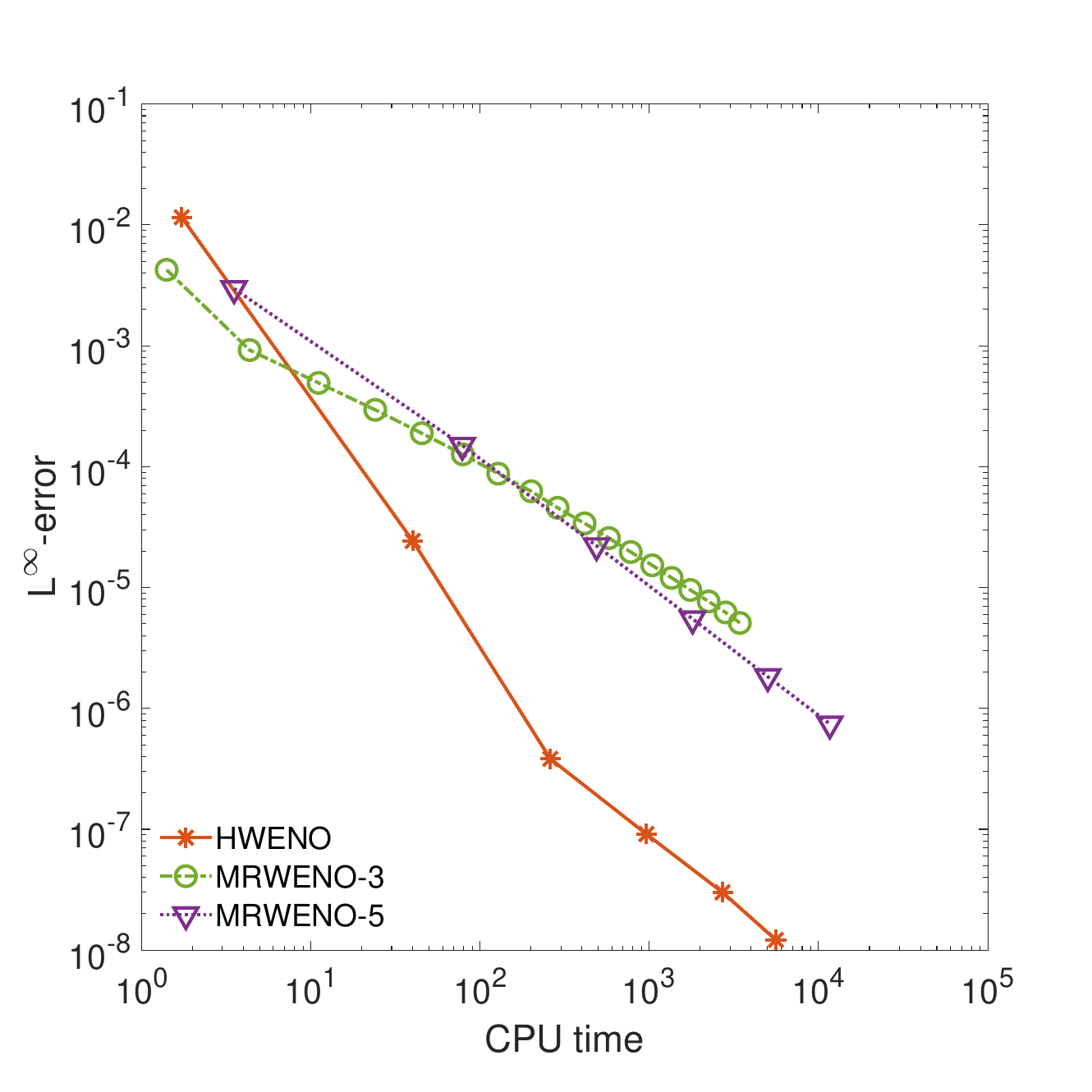}}
\caption{{\bf Example}~\ref{ex:2D-remap-CPU}. Comparison of $L^1$- and $L^{\infty}$-errors against total CPU time for the cyclic remapping by the HWENO, MRWENO-3, and MRWENO-5 remapping methods.}
\label{Fig:CPU}
\end{figure}

Now we consider the computational cost (measured in seconds, on the environment 12th Gen Intel(R) Core(TM) i7-12700H 2.30GHz by programming language Fortran 90). 
Higher-order methods inherently involve greater computational complexity compared to lower-order methods on the same mesh resolution. 
However, this computational investment is justified by the substantial gains in numerical accuracy and reduced numerical error. 
From Fig.~\ref{Fig:CPU}, we can intuitively see that to reduce the error in $L^1$-norm to $3\times10^{-6}$, the MRWENO-3 and MRWENO-5 remapping methods take more than 1040s and 1800s, respectively, while the HWENO remapping method requires only approximately 40s.
The total CPU time needed by the HWENO remapping method is only $3.85\%$ of that used by the MRWENO-3 remapping method and $2.22\%$ of that used by the MRWENO-5 remapping method.
On the other hand, the HWENO remapping method leads to a smaller error than both the MRWENO-3 and MRWENO-5 remapping methods under a fixed amount of CPU time. 
Thus, the HWENO remapping method is more accurate and highly efficient than both the MRWENO-3 and MRWENO-5 remapping methods.

\begin{example}\label{ex:2D-remap-dispp}
(Non-oscillatory and positivity-preserving test)
\end{example}

In this example, we test the following discontinuous functions on the cyclic remapping process to verify the essentially non-oscillatory and positivity-preserving properties of our HWENO remapping method (with the PP-limiter).

\begin{figure}[H]
\centering
\subfigure[HWENO without PP-limiter]{
\includegraphics[width=0.4\textwidth,trim=60 60 10 10,clip]{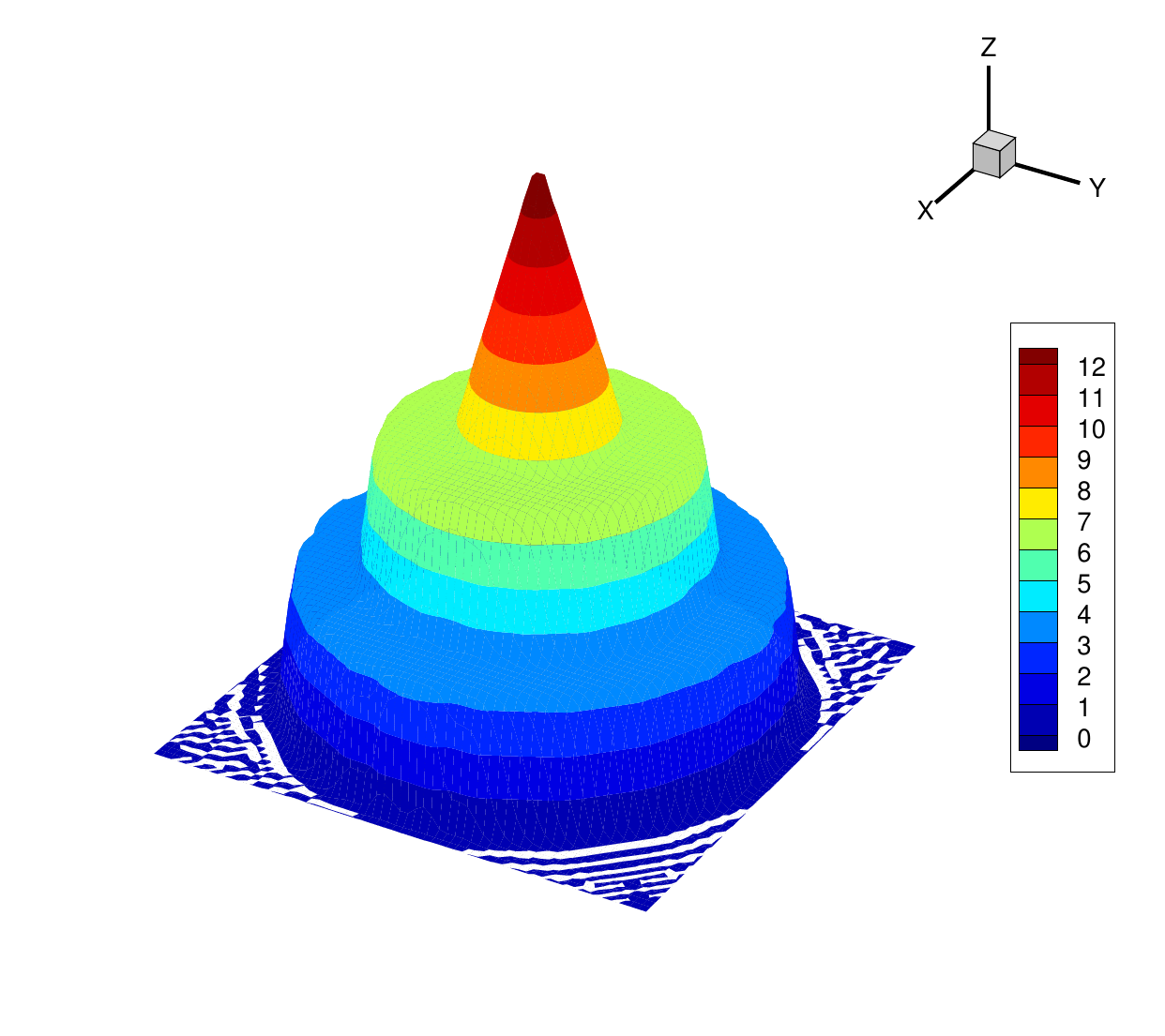}}
\subfigure[HWENO with PP-limiter]{
\includegraphics[width=0.4\textwidth,trim=60 60 10 10,clip]{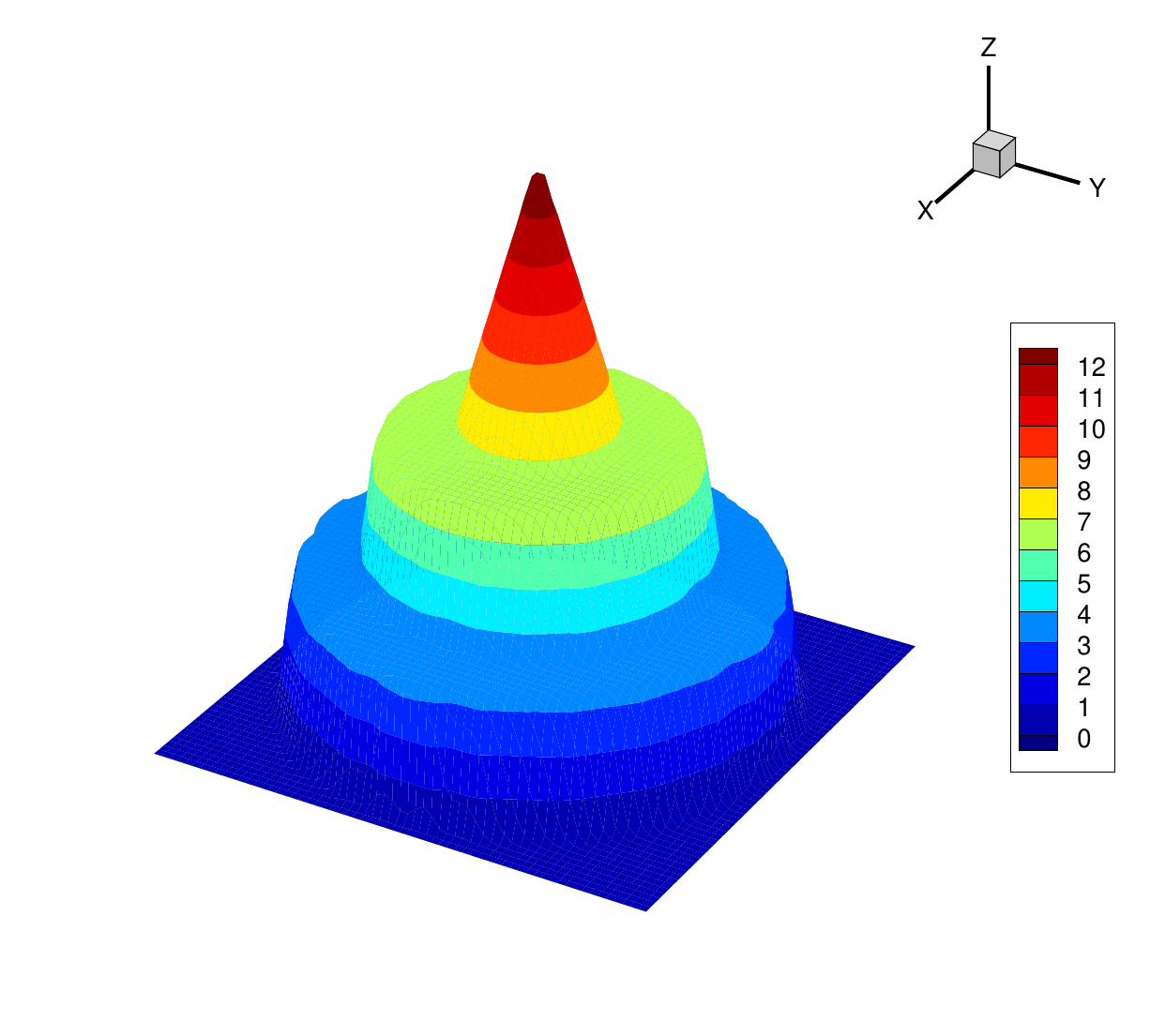}}
\subfigure[MRWENO-3 without PP-limiter]{
\includegraphics[width=0.4\textwidth,trim=60 60 10 10,clip]{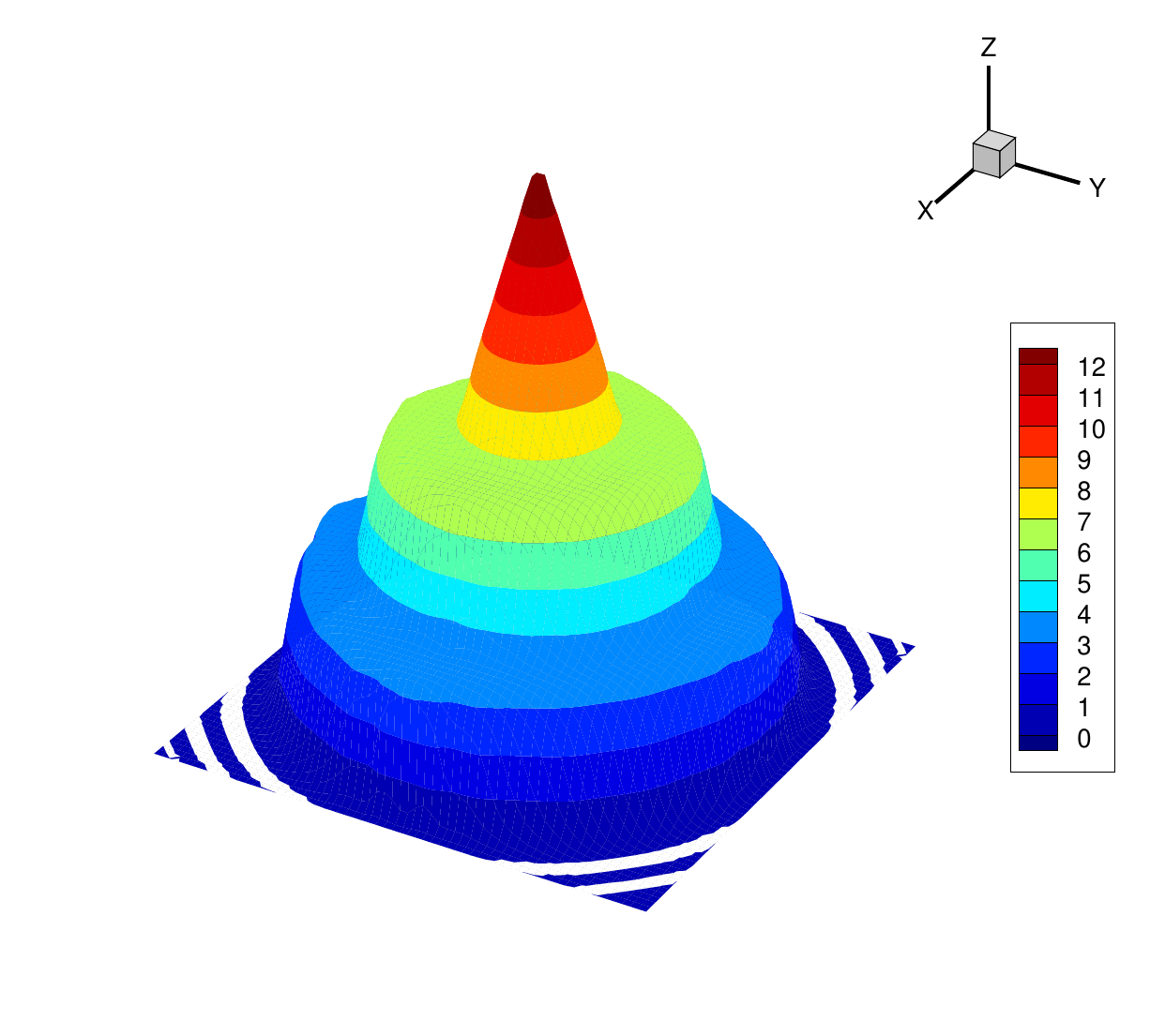}}
\subfigure[MRWENO-3 with PP-limiter]{
\includegraphics[width=0.4\textwidth,trim=60 60 10 10,clip]{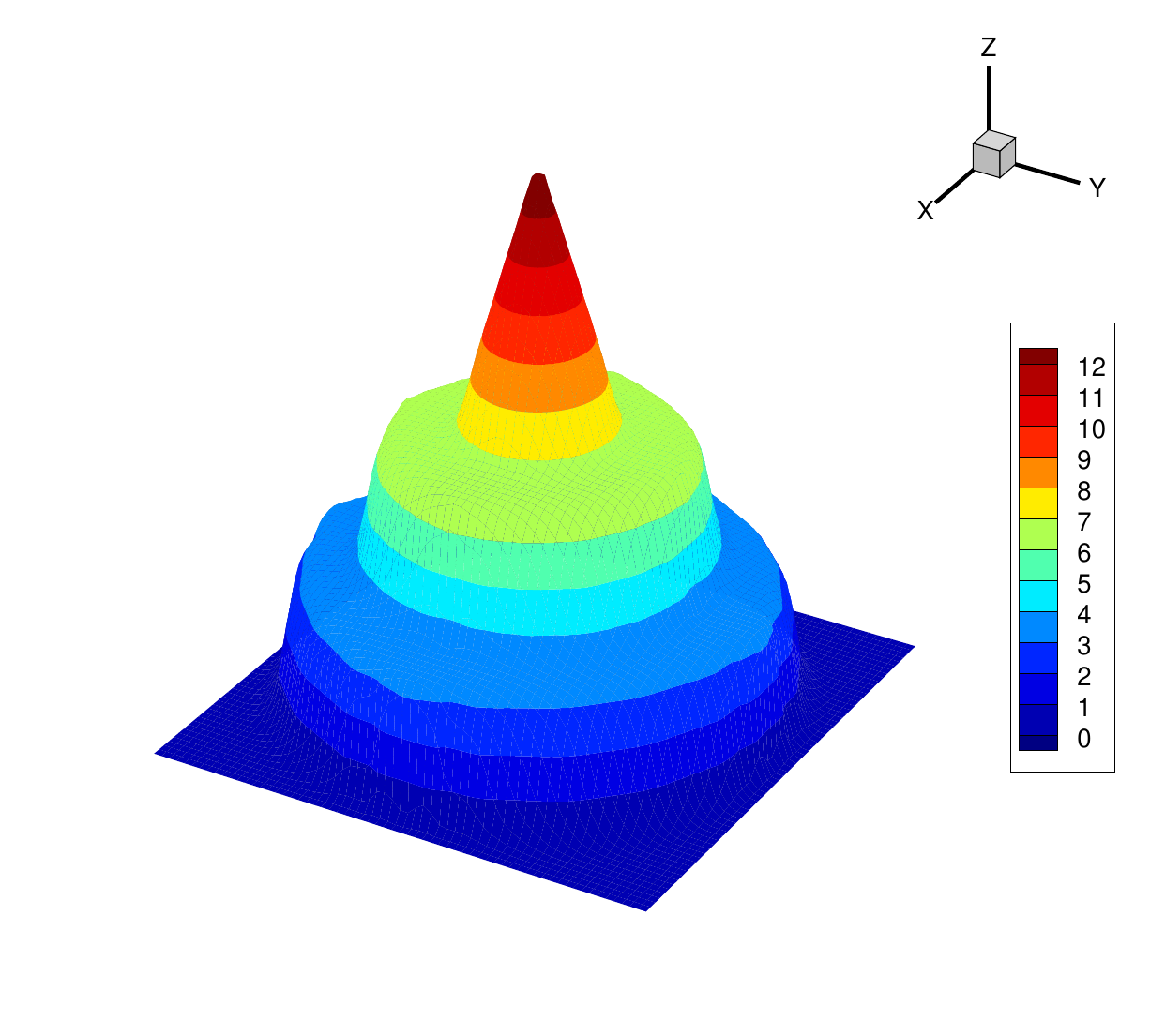}}
\subfigure[MRWENO-5 without PP-limiter]{
\includegraphics[width=0.4\textwidth,trim=60 60 10 10,clip]{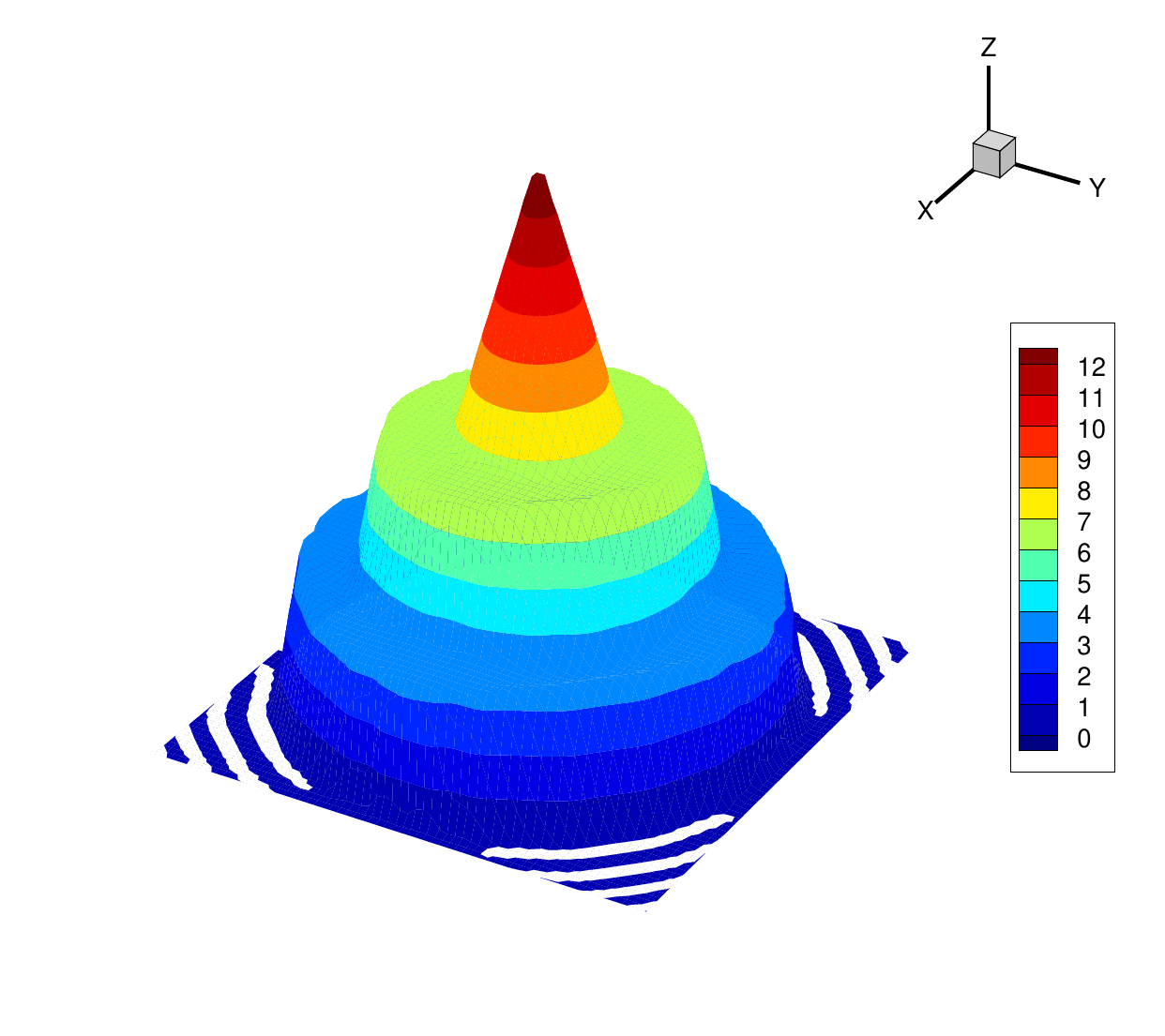}}
\subfigure[MRWENO-5 with PP-limiter]{
\includegraphics[width=0.4\textwidth,trim=60 60 10 10,clip]{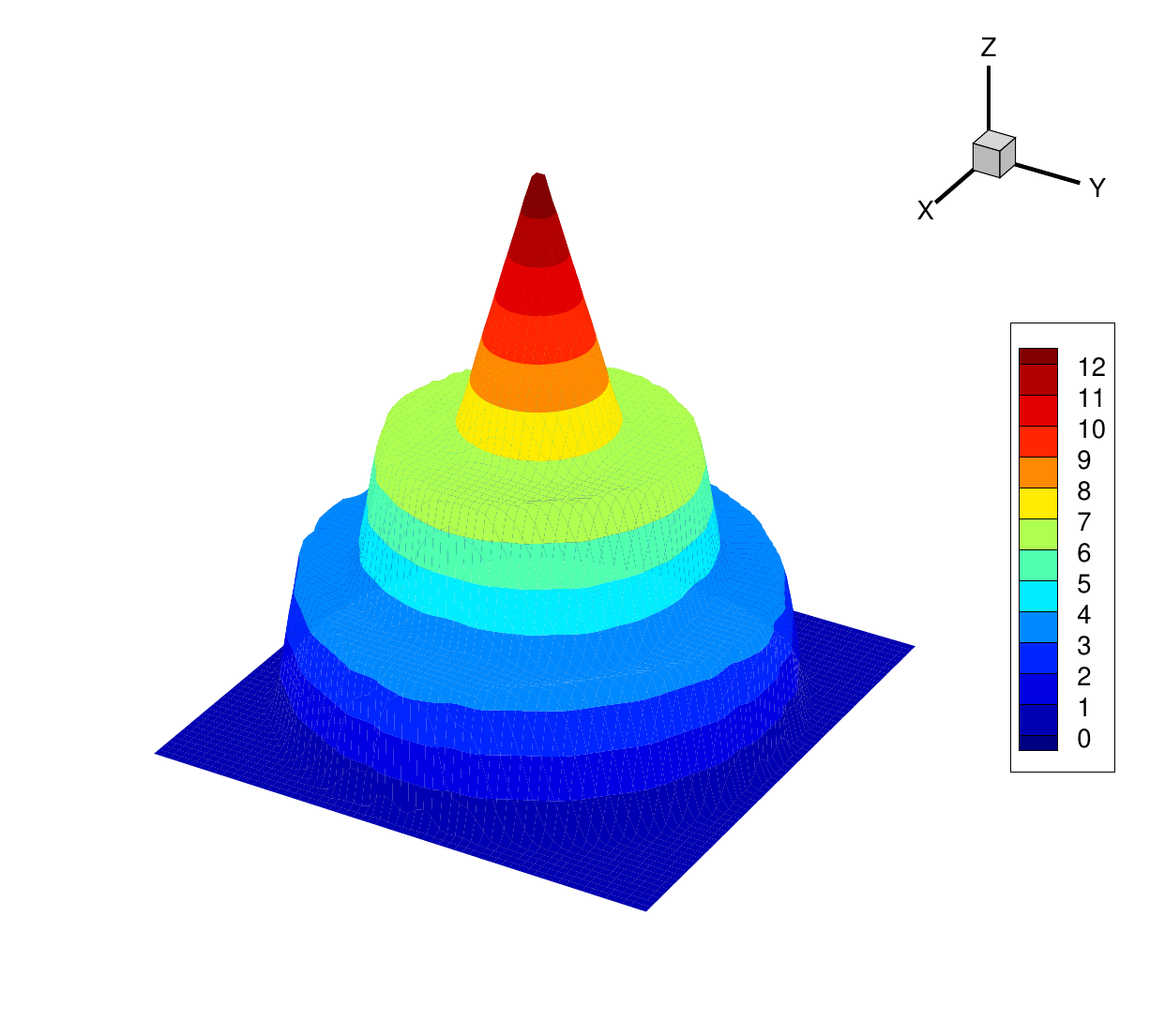}}
\caption{{\bf Example}~\ref{ex:2D-remap-dispp} with function \eqref{fun-d1}.
The solution $u$ obtained by the HWENO, MRWENO-3, and MRWENO-5 remapping methods with and without the PP-limiter. $N_x \times N_y=64\times64$. The white symbol indicates the cell with a negative cell average.}
\label{Fig:cake}
\end{figure}

\begin{figure}[H]
\centering
\subfigure[HWENO]{
\includegraphics[width=0.3\textwidth]{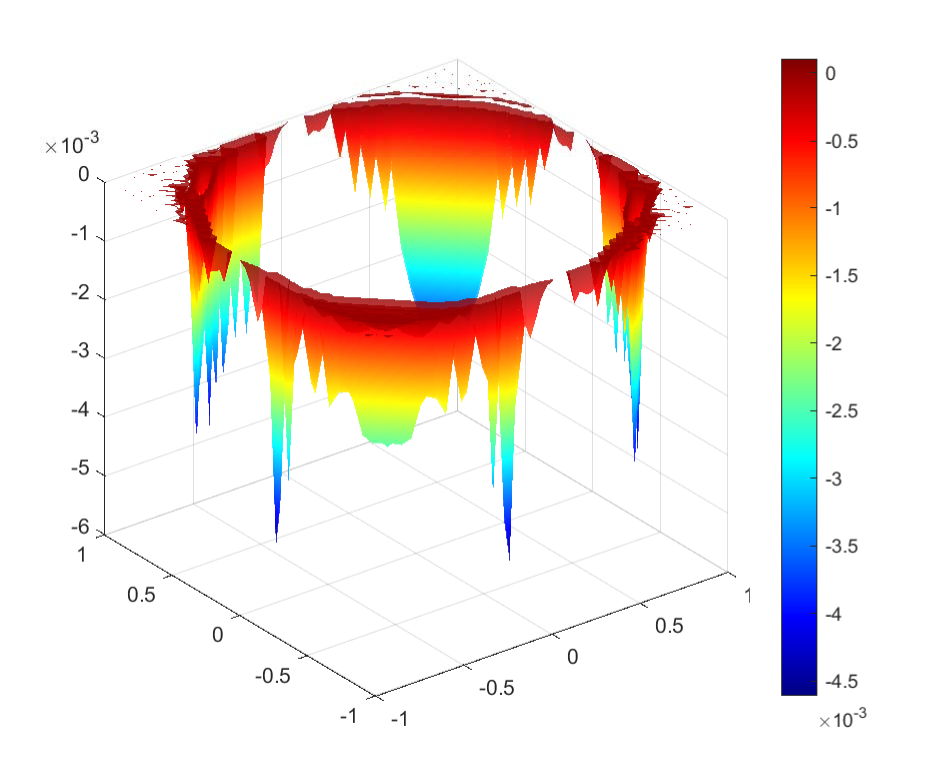}}
\subfigure[MRWENO-3]{
\includegraphics[width=0.3\textwidth]{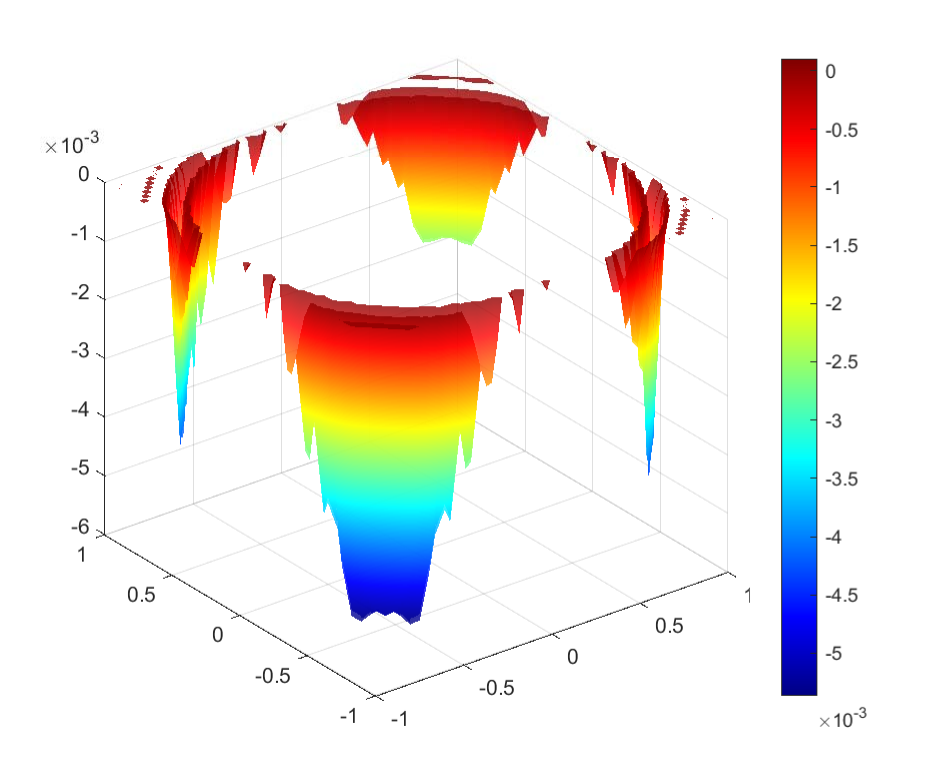}}
\subfigure[MRWENO-5]{
\includegraphics[width=0.3\textwidth]{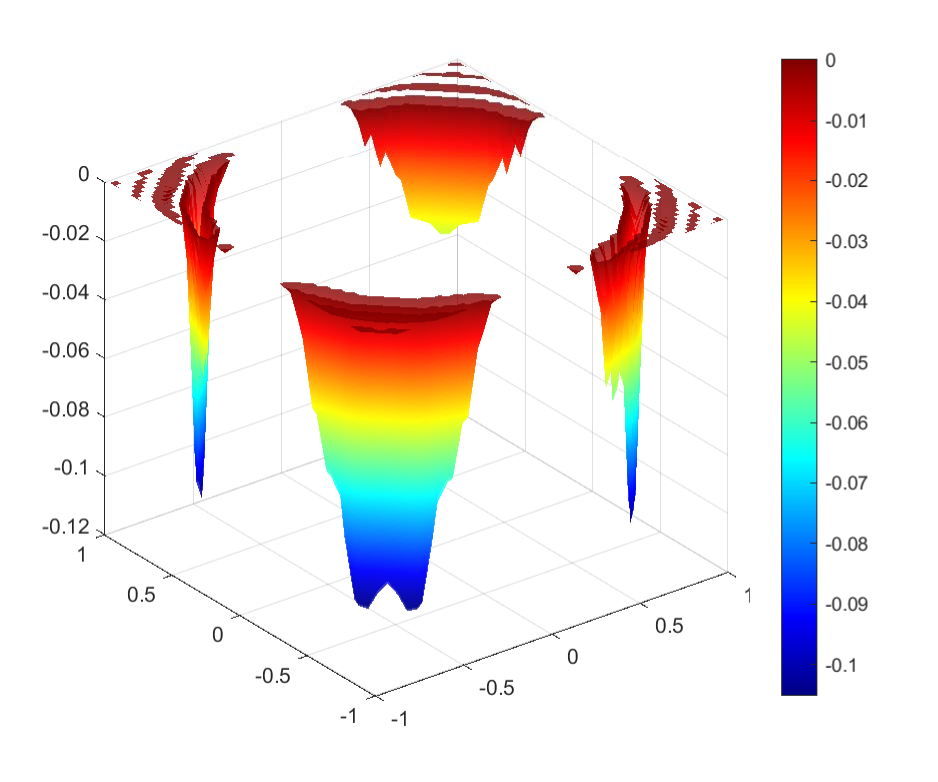}}
\caption{{\bf Example}~\ref{ex:2D-remap-dispp} with function \eqref{fun-d1}. The solution $u$ obtained by the HWENO, MRWENO-3, and MRWENO-5 remapping methods without the PP-limiter. $N_x \times N_y=64\times64$. The variation of negative cell averages in the white region in (a), (c), and (e) of Fig.~\ref{Fig:cake}.}
\label{Fig:cake_nega}
\end{figure}

The first function is defined as a pyramid function combined with a cylinder function on the bottom and interface layer, as well as a cone function at the top
\begin{equation}\label{fun-d1}
u(x,y) =
\begin{cases}
40/3 - 200R/9 , & R \leqslant 0.3\\
20/3 , & 0.3< R \leqslant 0.6\\
10/3 , & 0.6< R \leqslant 0.9\\
10^{-10} , &  R > 0.9\\
\end{cases}
,~ R = \sqrt{x^2 + y^2},
-1 \leqslant x,y \leqslant 1 .
\end{equation}
Fig.~\ref{Fig:cake} shows the remapping results by our HWENO, MRWENO-3, and MRWENO-5 remapping methods with and without the PP-limiter. We can see that the remapping methods with the PP-limiter can obtain positive cell averages, while the negative cell averages appear in the absence of the PP-limiter.
The white region represents the cells with negative cell averages, and the white cells account for $12.84\%$, $10.23\%$, and $12.77\%$ in Fig.~\ref{Fig:cake}(a), (c), and (e), respectively. 
The variation of negative cell averages in the white region is also shown in Fig.~\ref{Fig:cake_nega}.
Interestingly, we can observe that the HWENO remapping method generates almost the same number of cells with negative averages as the MRWENO-3 and MRWENO-5 remapping methods, but the negative cell average strength of the HWENO remapping method (value about $-4\times 10^{-3}$) is smaller than that of the MRWENO-3 remapping method (value about $-5\times 10^{-3}$) and the MRWENO-5 remapping method (value about $-0.1$). 
These indicate that the HWENO remapping method is more robust than the MRWENO-3 and MRWENO-5 remapping methods.

\begin{figure}[H]
\centering
\subfigure[Exact]{
\includegraphics[width=0.4\textwidth,trim=75 65 10 18,clip]{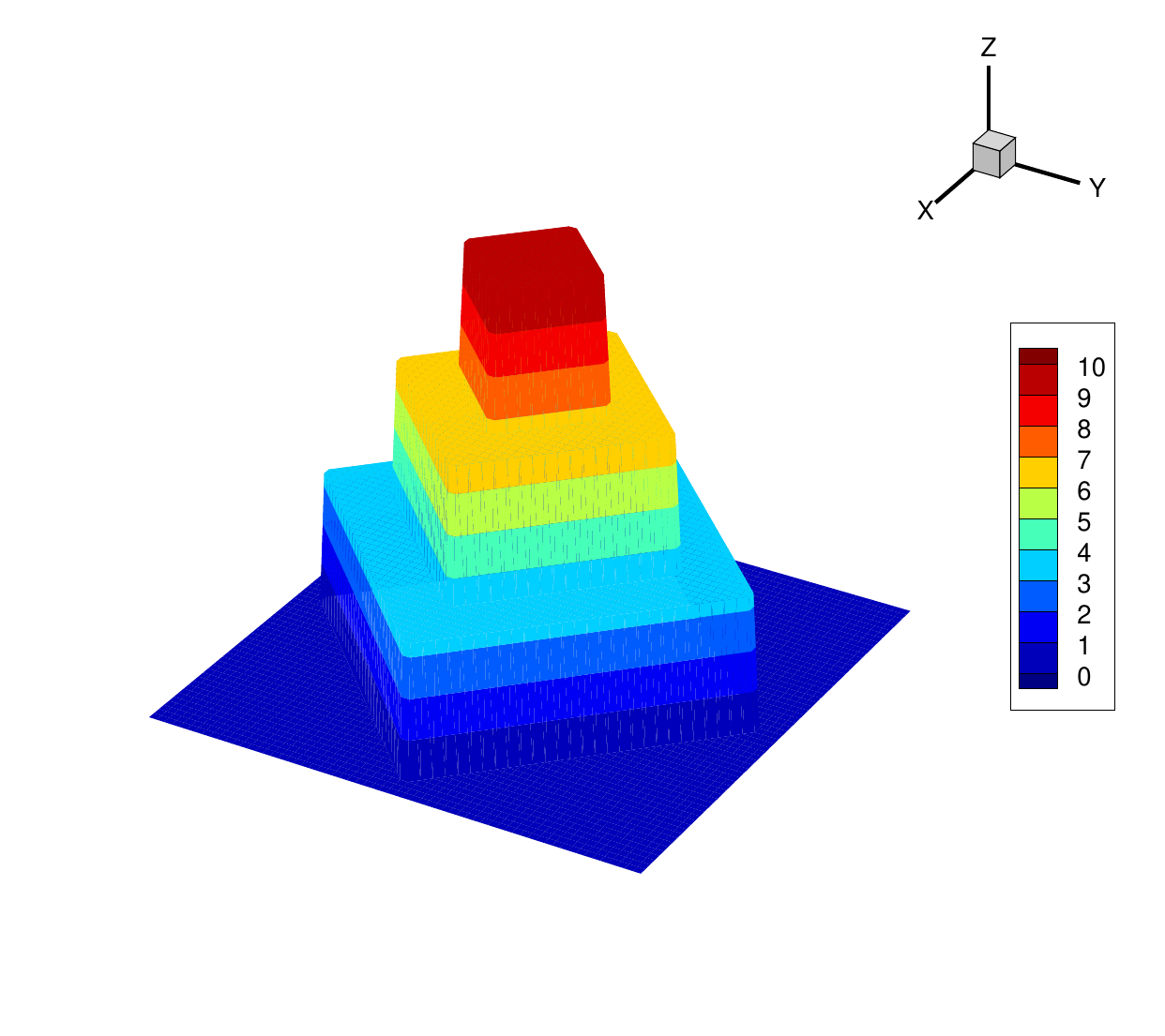}}
\subfigure[HWENO]{
\includegraphics[width=0.4\textwidth,trim=75 65 10 18,clip]{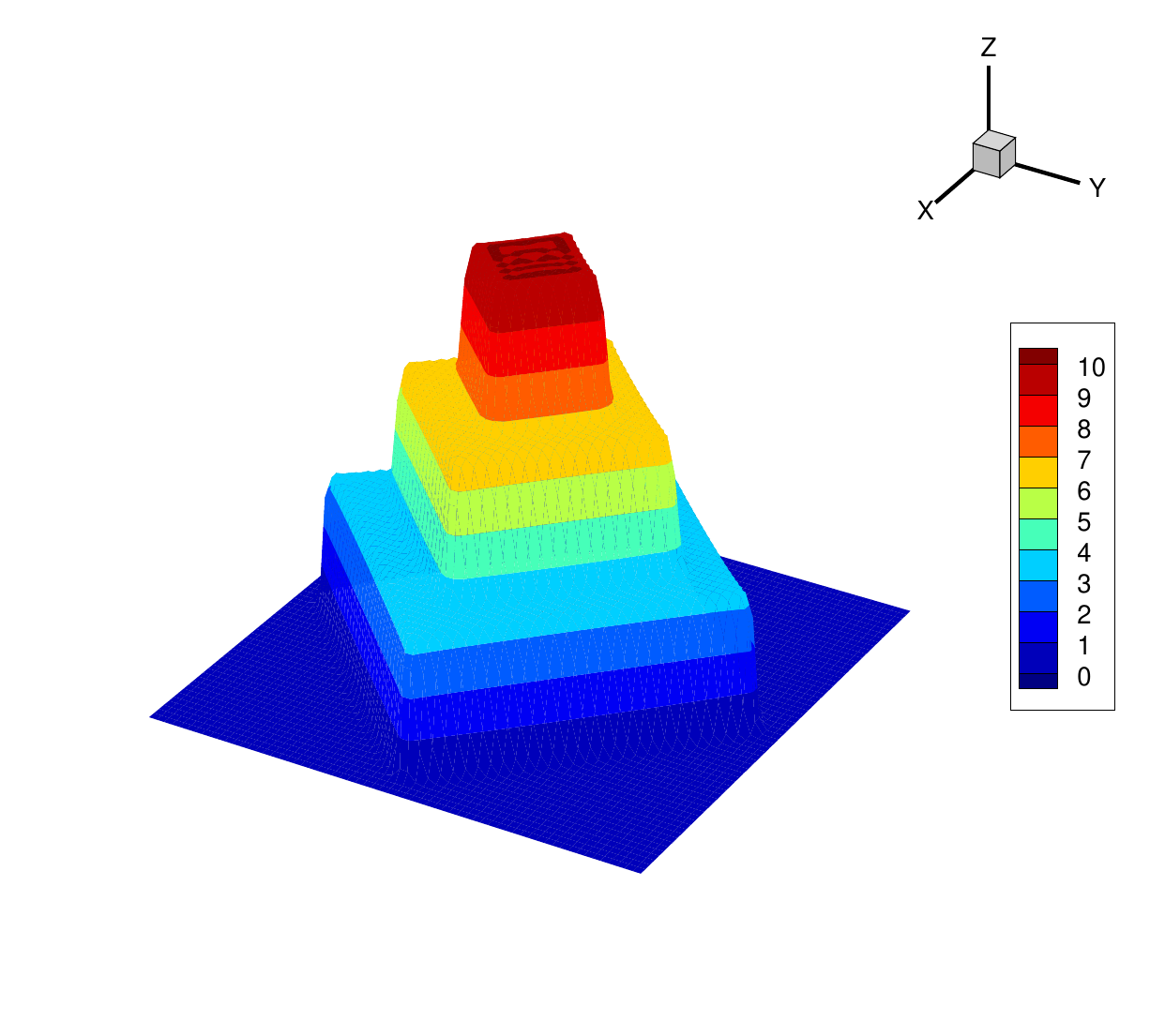}}
\subfigure[MRWENO-3]{
\includegraphics[width=0.4\textwidth,trim=75 65 10 18,clip]{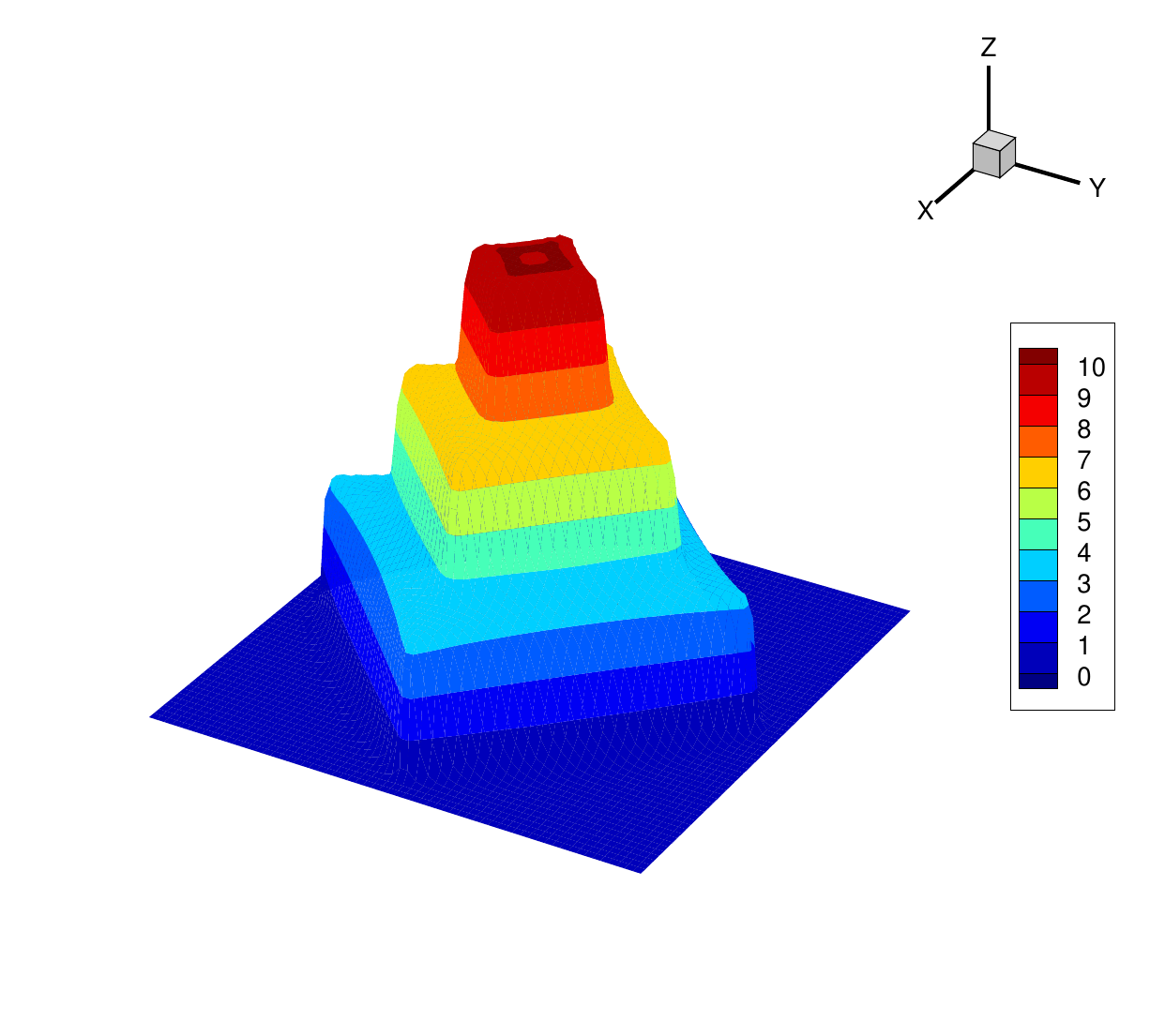}}
\subfigure[MRWENO-5]{
\includegraphics[width=0.4\textwidth,trim=75 65 10 18,clip]{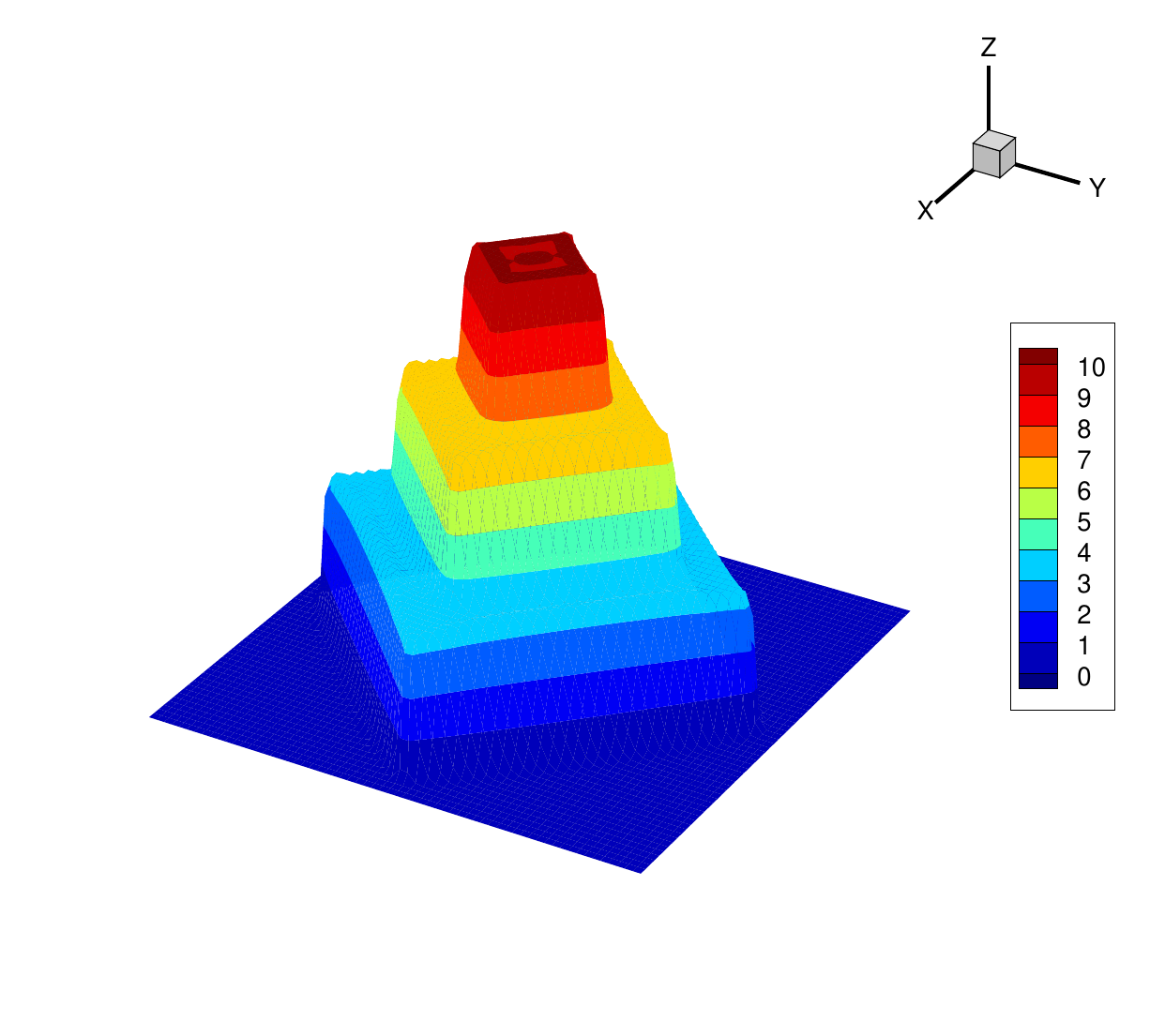}}
\caption{{\bf Example}~\ref{ex:2D-remap-dispp}  with function \eqref{fun-d2}.
The solution $u$ obtained by the HWENO, MRWENO-3, and MRWENO-5 remapping methods. $N_x \times N_y=64\times64$.}
\label{Fig:cubical pyramid}
\end{figure}

\begin{figure}[H]
\centering
\subfigure[$u$: cut along $x=y$]{
\includegraphics[width=6cm]{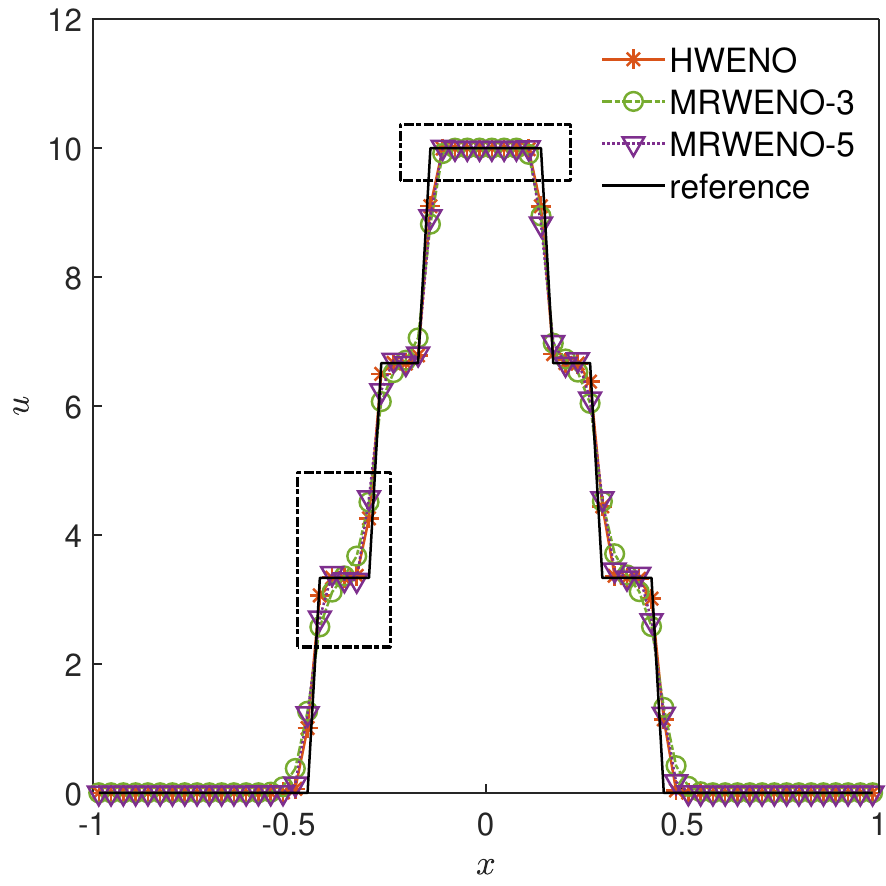}}
\subfigure[$x \in (-0.45,-0.28)$]{
\includegraphics[width=0.22\textwidth]{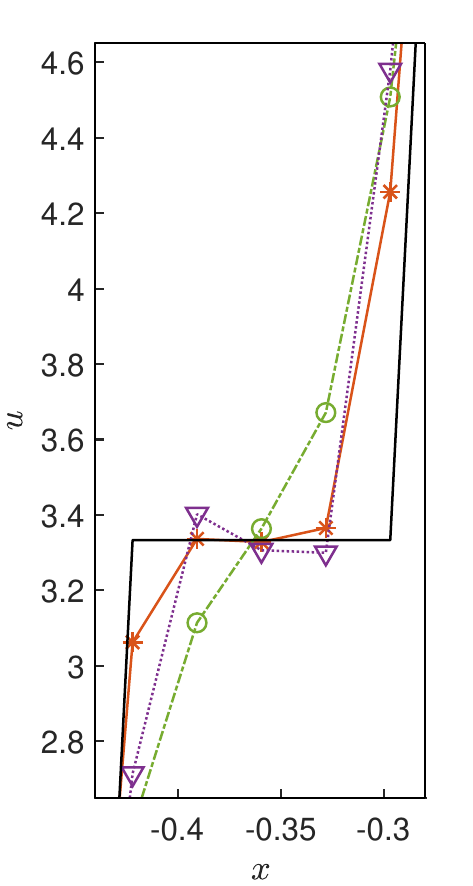}}
\subfigure[$x \in (-0.15,0.15)$]{
\includegraphics[width=0.22\textwidth]{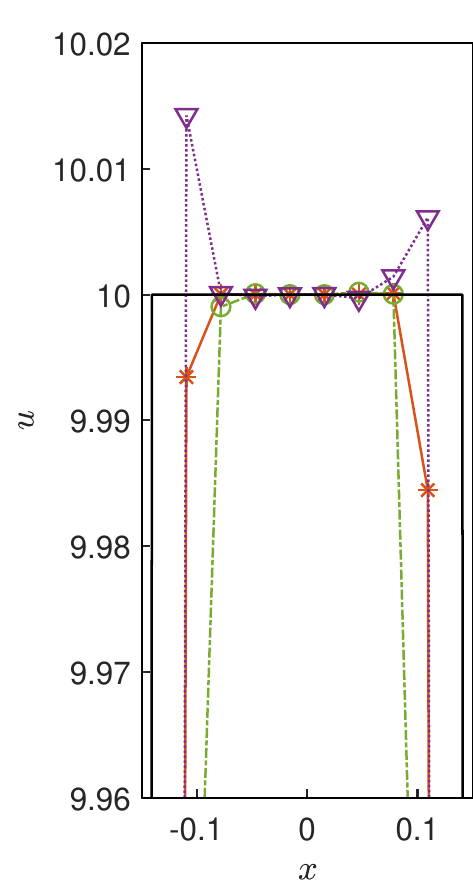}}
\caption{{\bf Example}~\ref{ex:2D-remap-dispp} with function \eqref{fun-d2}.
The comparison of the remapping results along the diagonal $x=y$ in Fig.~\ref{Fig:cubical pyramid} and close view of (a) near discontinuity.}
\label{Fig:cubical pyramid_cut}
\end{figure}

Next, to display the non-oscillatory property of the HWENO remapping, we choose the cubical pyramid function \cite{KucharikShashkovWendroff2003} as a test function, which varies between $0$ and $10$
\begin{equation}\label{fun-d2}
u(x,y) =
\begin{cases}
10 ,  &R \leqslant 0.3\\
20/3 , & 0.3< R \leqslant 0.58\\
10/3 , & 0.58< R \leqslant 0.9\\
10^{-10} , &  R > 0.9\\
\end{cases}
,~R = |x| + |y|, \
-1 \leqslant x,y \leqslant 1 .
\end{equation}
In tests below, all the remapping procedures are equipped with the PP-limiter unless otherwise stated.
In Fig.~\ref{Fig:cubical pyramid}, it is apparent that the remapping results obtained by the MRWENO-3 and MRWENO-5 remapping methods overshoot on the top layer. We take a cut of the remapping results along the diagonal $x=y$, see in Fig.~\ref{Fig:cubical pyramid_cut}. As expected, the MRWENO-5 remapping method gets sharp shock transitions, the MRWENO-3 remapping method gets a relatively smaller overshoot, and the HWENO remapping method has better resolution and could handle oscillations near discontinuities.

\begin{figure}[H]
\centering
\subfigure[Exact]{
\includegraphics[width=0.4\textwidth]{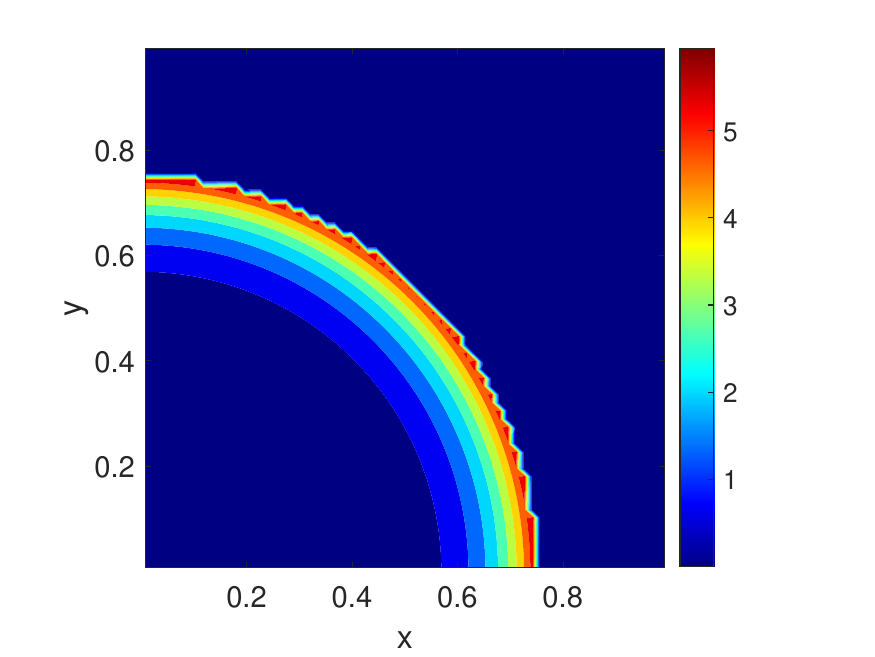}}
\subfigure[HWENO]{
\includegraphics[width=0.4\textwidth]{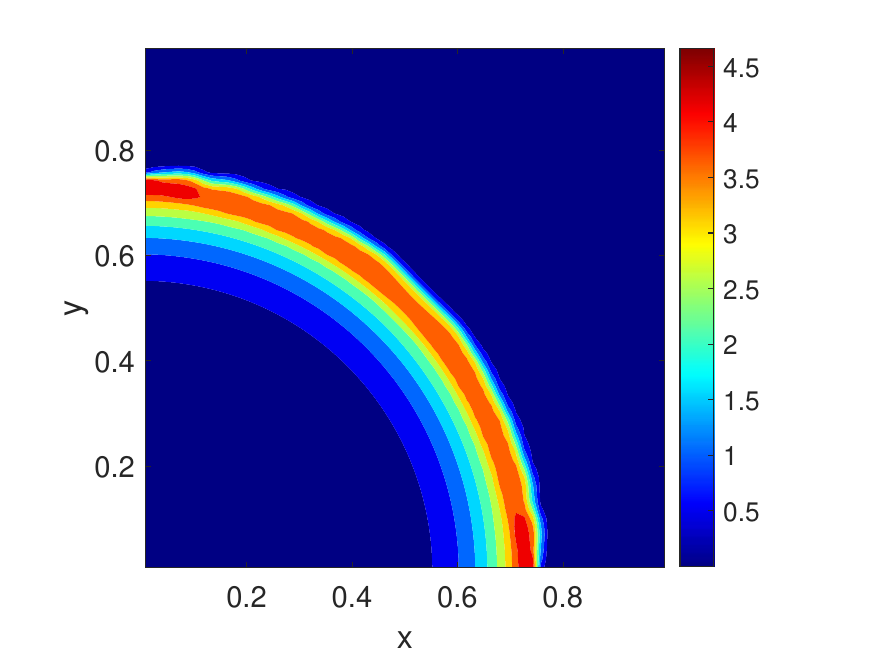}}
\subfigure[MRWENO-3]{
\includegraphics[width=0.4\textwidth]{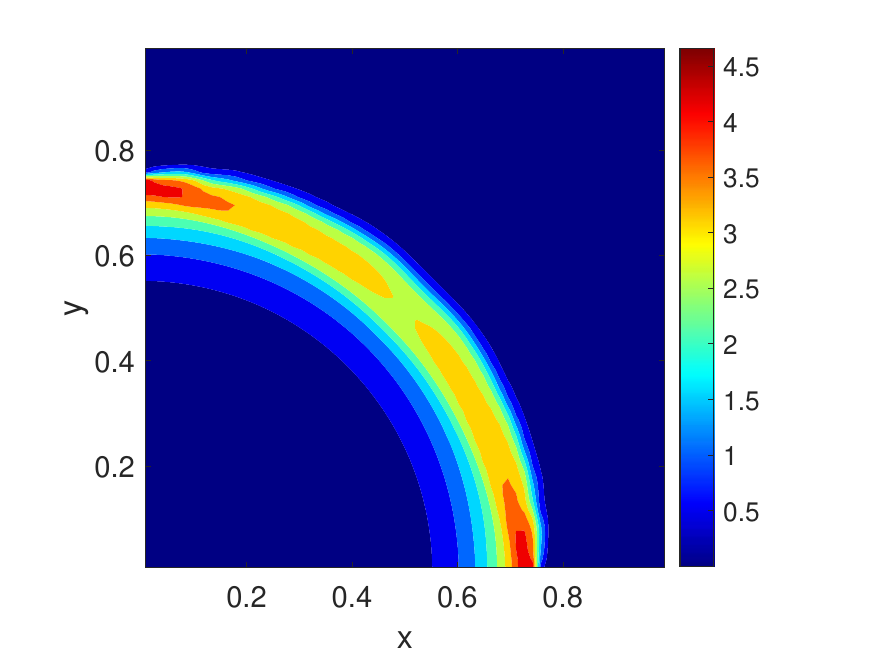}}
\subfigure[MRWENO-5]{
\includegraphics[width=0.4\textwidth]{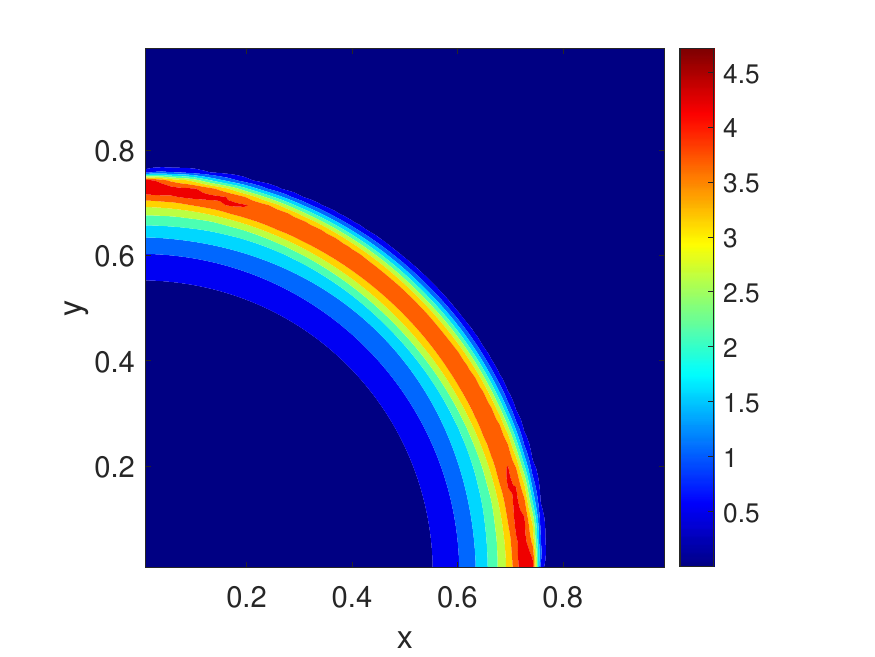}}
\caption{{\bf Example}~\ref{ex:2D-remap-dispp} with function \eqref{fun-d3}.
The contour of density $\rho$ obtained by the HWENO, MRWENO-3, and MRWENO-5 remapping methods. $N_x \times N_y=64\times64$.}
\label{Fig:sedov-rho}
\end{figure}

\begin{figure}[H]
\centering
\subfigure[$u$: cut along $x=y$]{
\includegraphics[width=6cm]{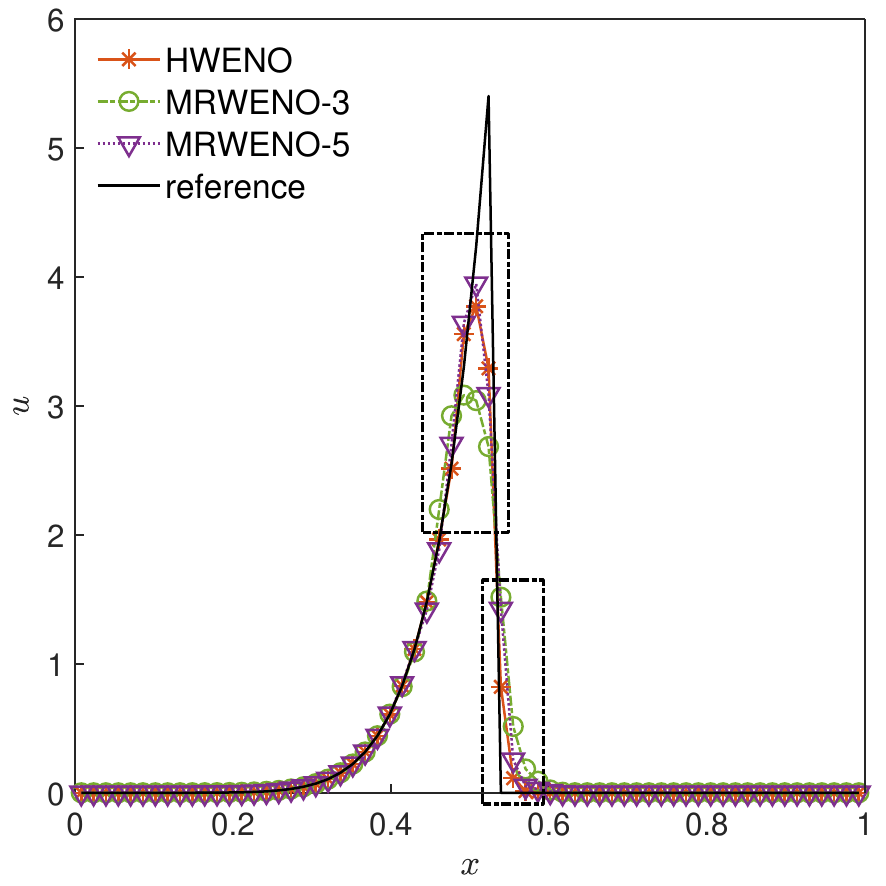}}
\subfigure[$x \in (0.45,0.54)$]{
\includegraphics[width=0.22\textwidth]{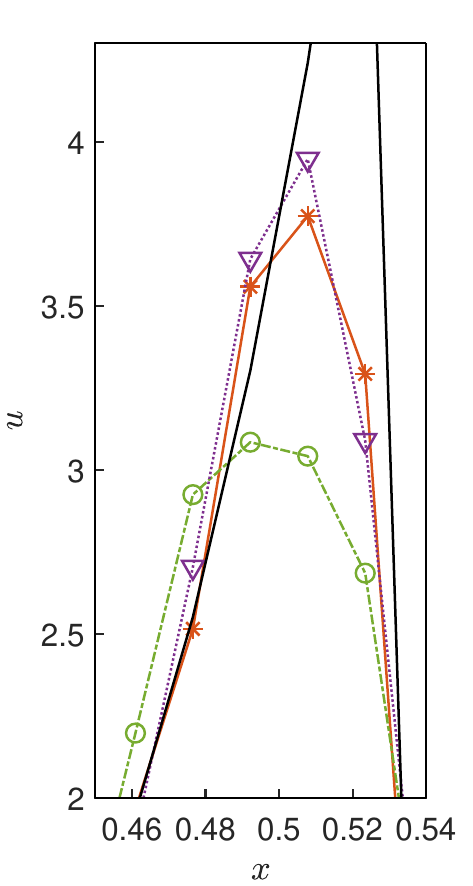}}
\subfigure[$x \in (0.52,0.595)$]{
\includegraphics[width=0.22\textwidth]{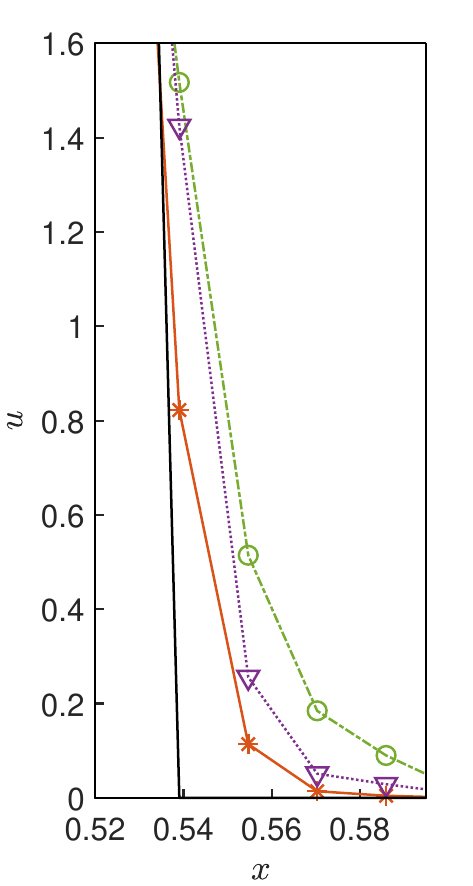}}
\caption{{\bf Example}~\ref{ex:2D-remap-dispp} with function \eqref{fun-d3}.
The comparison of density $\rho$ along the line $x=y$ in Fig.~\ref{Fig:sedov-rho} and close view of (a) near discontinuity.}
\label{Fig:rho_cut}
\end{figure}

\begin{figure}[H]
\centering
\subfigure[Exact]{
\includegraphics[width=0.4\textwidth]{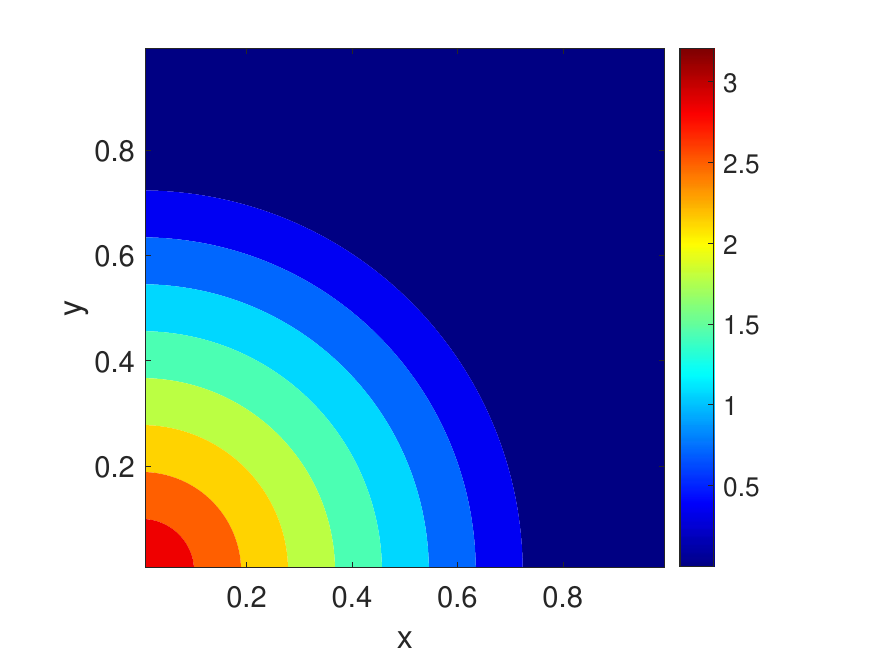}}
\subfigure[HWENO]{
\includegraphics[width=0.4\textwidth]{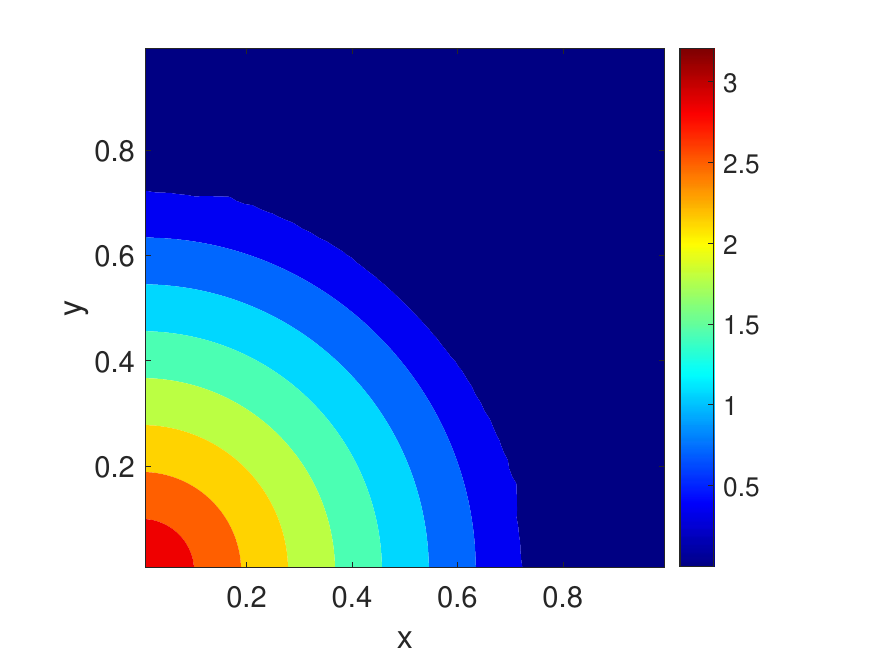}}
\subfigure[MRWENO-3]{
\includegraphics[width=0.4\textwidth]{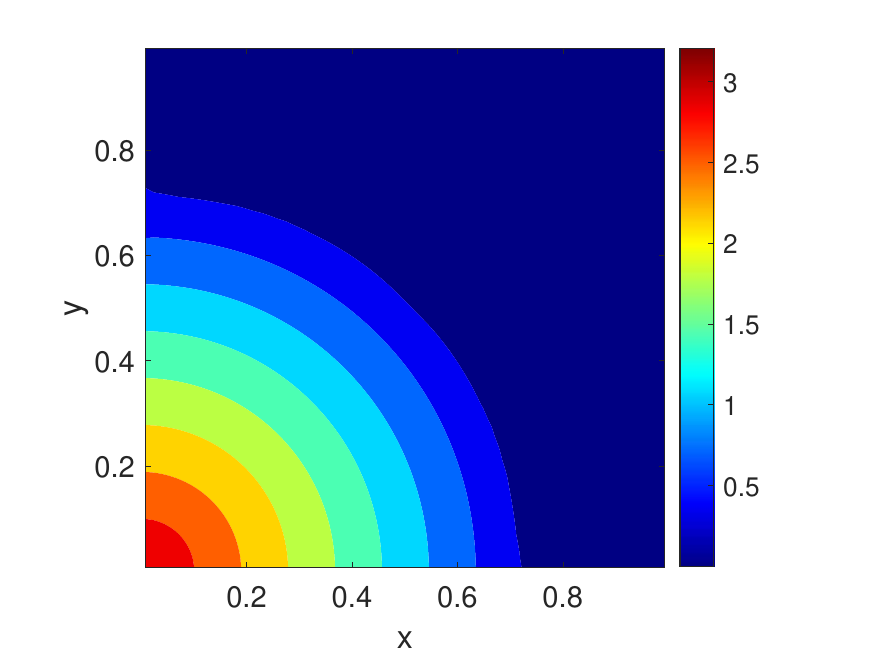}}
\subfigure[MRWENO-5]{
\includegraphics[width=0.4\textwidth]{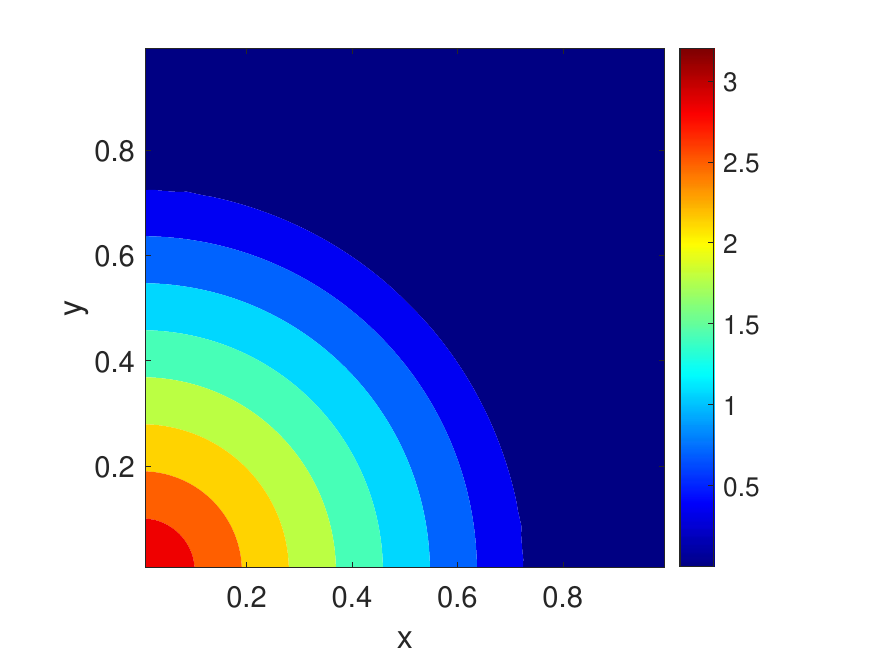}}
\caption{{\bf Example}~\ref{ex:2D-remap-dispp} with function \eqref{fun-d3}.
The contour of internal energy $e$ obtained by the HWENO, MRWENO-3, and MRWENO-5 remapping methods. $N_x \times N_y=64\times64$.}
\label{Fig:sedov-energy}
\end{figure}

\begin{figure}[H]
\centering
\subfigure[$e$: cut along $x=y$]{
\includegraphics[width=8cm]{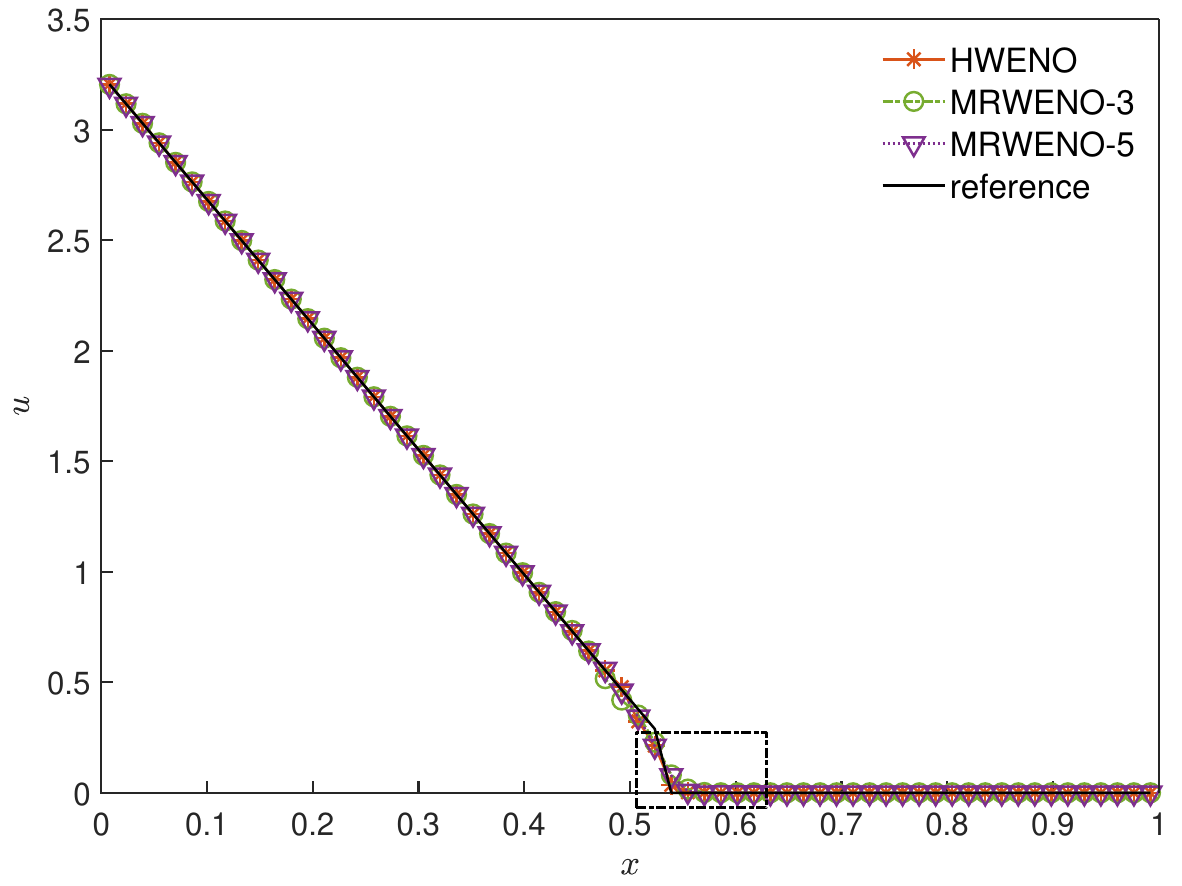}}
\subfigure[$x\in(0.535,0.62)$]{
\includegraphics[width=0.22\textwidth]{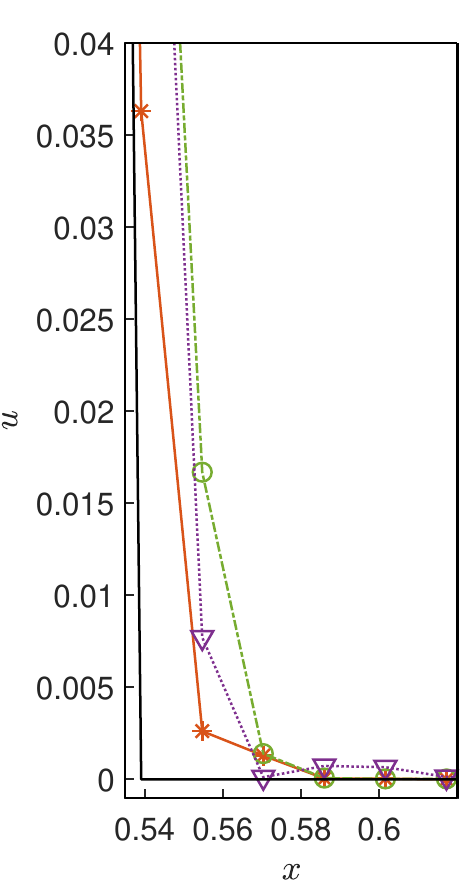}}
\caption{{\bf Example}~\ref{ex:2D-remap-dispp} with function \eqref{fun-d3}.
The comparison of internal energy $e$ along the line $x=y$ in Fig.~\ref{Fig:sedov-energy} and close view of (a) near discontinuity.}
\label{Fig:e_cut}
\end{figure}

Finally, we take a multi-component test which mimics the classical Sedov problem in fluid flow, given by
\begin{equation}\label{fun-d3}
(\rho,\mu,\nu,e)=
\begin{cases}
(\delta + 6s^8,~0.83x,~0.83y,~0.25 + 3(1-s)),&s=\frac{r}{r_0}\leqslant 1,\\
(\delta,~0,~0,~ \delta),&\text{otherwise},
\end{cases}
\end{equation}
where $r=\sqrt{x^2 + y^2}$, $r_0 = 0.75$, $\delta = 10^{-6}$.
Fig.~\ref{Fig:sedov-rho} and Fig.~\ref{Fig:sedov-energy} display the experimental data of density and internal energy for the mimetic Sedov problem. As shown in these contour maps, the remapping methods preserve positivity well both in density and internal energy with the help of the PP-limiter. We take cuts at $x=y$ in cell averages of density and internal energy, shown as Fig.~\ref{Fig:rho_cut} and Fig.~\ref{Fig:e_cut}. We can notice that the HWENO remapping method performs better near discontinuities.


\subsection{Numerical results of the application of HWENO remapping}
\label{sec:tests for RMM-HWENO}

The goal of this section is to show the performance of the HWENO remapping in the rezoning moving mesh HWENO (RMM-HWENO) method.
Notably, mesh quality also has a big impact on the numerical results.
Since we do not concentrate on the approaches of mesh redistribution, we simply demonstrate our RMM-HWENO method with mesh changing among a sequence of meshes $\left \{ \mathcal{M} ^{l} \right \}_{l=0}^{5}$ using \eqref{mesh-m1} and \eqref{mesh-m2} to investigate the effectiveness of the HWENO remapping method.
We compute the solution up to time $T$ and redistribute a new mesh at intervals of $T/10$, unless otherwise stated.
For comparison, we mainly consider the HWENO scheme \eqref{2d-law-full-dis} displayed on a fixed uniform mesh (FM-HWENO).
In all simulations, the CFL number is taken as 0.6.

\begin{example}\label{ex:2D-MM-accuracy}
(Accuracy test for 2D compressible Euler equations)
\end{example}

The first example is used to verify the fifth-order accuracy of our proposed RMM-HWENO method. Consider the 2D compressible Euler equations
\begin{equation}\label{2D-Euler}
\frac{\partial}{\partial t}
\left[
\begin{matrix}
\rho \\
\rho \mu \\
\rho \nu \\
E \\
\end{matrix}
\right]
+ \frac{\partial}{\partial x}
\left[
\begin{matrix}
\rho \mu\\
\rho \mu^2 +p  \\
\rho \mu \nu \\
\mu(E+p) \\
\end{matrix}
\right]
+ \frac{\partial}{\partial y}
\left[
\begin{matrix}
\rho \nu \\
\rho \mu \nu\\
\rho \nu^2 +p  \\
\nu(E+p) \\
\end{matrix}
\right]
=0,
\end{equation}
To close the above system, we use the ideal EOS for the perfect gas $E = \frac{p}{(\gamma-1)}+\frac{\rho(\mu^2+\nu^2)}{2}$ with $\gamma= 1.4$.
We conduct an accuracy test on the following initial condition with periodic boundary conditions on all boundaries
\begin{equation}
\left(
\begin{matrix}
\rho,
\mu,
\nu,
p,
\gamma
\end{matrix}
\right)
=
\left(
\begin{matrix}
1+0.2\sin(\pi(x+y)),
1,1,1,1.4
\end{matrix}
\right).
\end{equation}
The computational domain is $[0,2]\times[0,2]$ and we compute the solution up to time $T=1$. The errors and orders for density $\rho$ obtained by these HWENO methods are listed in Table~\ref{Tab:2D HWENO schemes}, showing that both the RMM-HWENO and FM-HWENO methods achieve the expected fifth-order accuracy.

\begin{table}[ht!]
\centering
\small
\caption{{\bf Example}~\ref{ex:2D-MM-accuracy}.
The errors in $L^1$- and $L^\infty$-norms for density $\rho$ obtained by the RMM-HWENO and FM-HWENO methods.}
\vspace{8pt}
\begin{tabular} {c|cccc|cccc}
\toprule
& \multicolumn{4}{c}{RMM-HWENO}&\multicolumn{4}{c}{FM-HWENO}\\
Mesh & $L^1$-error &  order & $L^\infty$-error & order &
$L^1$-error &  order & $L^\infty$-error  &order  \\
\midrule
16 $\times$ 16 & 8.98E-5 & - & 2.32E-4 & - & 9.34E-5 & - & 2.34E-4 & - \\
32 $\times$ 32 & 2.99E-6 & 4.91 & 5.09E-6 & 5.51 & 2.98E-6 & 4.97 & 5.17E-6 & 5.50 \\
48 $\times$ 48 & 3.79E-7 & 5.09 & 5.91E-7 & 5.31 & 3.93E-7 & 4.99 & 6.55E-7 & 5.09 \\
64 $\times$ 64 & 8.95E-8 & 5.02 & 1.40E-7 & 5.00 & 9.34E-8 & 5.00 & 1.55E-7 & 5.01 \\
80 $\times$ 80 & 3.00E-8 & 4.90 & 4.63E-8 & 4.97 & 3.06E-8 & 5.00 & 5.09E-8 & 5.00 \\
96 $\times$ 96 & 1.20E-8 & 5.03 & 1.86E-8 & 5.01 & 1.23E-8 & 5.00 & 2.05E-8 & 5.00 \\
\bottomrule
\end{tabular}
\label{Tab:2D HWENO schemes}
\end{table}

\section{Conclusions}
\label{sec:Conclusions}

In this paper, we have developed a fifth-order conservative
HWENO remapping method based on the numerical solution of
pseudo-time PDEs on deforming meshes with identical connectivity.
By introducing the spatial derivatives of the underlying
function as additional variables, the cell averages of the
solution and its spatial derivatives are simultaneously
transferred within a unified finite volume framework.
Compact derivative-based HWENO reconstructions have been
constructed on one-dimensional nonuniform meshes and
two-dimensional quadrilateral meshes, using stencils
consisting of only three and nine cells, respectively.
In particular, the genuinely two-dimensional reconstruction
directly accommodates the geometry of quadrilateral cells
without resorting to a dimension-by-dimension procedure.
Furthermore, by excluding the derivative information in the
target cell from spatial reconstruction and modifying it
during each stage of the SSP Runge--Kutta time discretization, both spatial discretization and derivative modification are accomplished within a unified reconstruction procedure.
Numerical experiments are conducted to examine the designed
fifth-order accuracy for smooth solutions, the non-oscillatory performance near discontinuities, and the conservation and positivity-preserving properties of the proposed remapping method.

The proposed HWENO remapping method has further been
incorporated into a finite volume rezoning moving mesh
framework to develop a high-order RMM-HWENO method for
one- and two-dimensional hyperbolic conservation laws.
An attractive feature of the resulting method is that
the same derivative-based HWENO reconstruction is employed
in both the remapping and physical evolution stages,
allowing the solution and its derivative information to
be consistently represented throughout the computation.
Meanwhile, the separation of mesh redistribution,
remapping, and physical evolution provides considerable
flexibility in the choice of numerical algorithms for
each individual stage.
Numerical experiments for the compressible Euler equations
are used to assess the capability of the RMM-HWENO method
to resolve discontinuities.
The present work provides a framework for combining compact
high-order HWENO schemes with moving mesh techniques
through pseudo-time-PDE-based remapping.
Possible directions for future research include extending
the proposed remapping framework to more general mesh
geometries and three-dimensional problems, as well as
exploring its application to adaptive moving mesh simulations of radiative transfer equations.

\appendix
\section{Appendix A. Gauss quadrature points and weights}
\label{app:A}

For the area integral terms over quadrilateral, we first need to convert the quadrilateral integration region $I_{i,j}$ in the $x$-$y$ coordinate system to the reference square cell $[-\frac{1}{2},\frac{1}{2}]^2$ in the $\xi$-$\eta$ coordinate system by transformation $(x,y) = \psi_{i,j} (\xi,\eta)$, then the area integral can be expressed as repeated integral. 


For a polynomial $p (x,y)$ of degree $k$, we require the Gauss quadrature to be exact for polynomials of degree $k+1$ because the Jacobian of the coordinate transformation is a linear function. The general $K \times K$-point Gauss quadrature rule for the area integral of function $u$ with sufficient accuracy can be expressed as
\begin{equation}\label{general-gauss}
\begin{split}
\iint_{I_{i,j}} p (x,y) dxdy
&=
\int_{-\frac{1}{2}} ^{\frac{1}{2}}
\int_{-\frac{1}{2}} ^{\frac{1}{2}}
p (\psi_{i,j} (\xi,\eta))
\bigg| \frac{\partial \psi_{i,j} (\xi,\eta)}
{\partial(\xi,\eta)} \bigg|
d \xi d \eta \\
&= 
\sum\limits_{\alpha=1} ^K 
\sum\limits_{\beta=1} ^K
\omega_{\alpha} \omega_{\beta} 
p (\psi_{i,j} (\xi_{\alpha},\eta_{\beta}))
\bigg| \frac{\partial \psi_{i,j} (\xi,\eta)}
{\partial(\xi,\eta)} \bigg|_{(\xi_{\alpha},\eta_{\beta})}
\end{split}
\end{equation}

For example in \eqref{2D-p0-lsq}, to exactly compute the area integral of a quartic polynomial $p (x,y)$ over $I_{i,j}$, the $3 \times 3$-point tensor product Gauss quadrature rule can be applied, where the weights are 
\begin{equation*}
\omega_1 = \omega_3 = \frac{5}{18} ,\quad ~~
\omega_2 = \frac{4}{9},
\end{equation*}
and the quadrature points are
\begin{equation*}
\xi_1 = \eta_1 = -\xi_3 = -\eta_3 = - \frac{\sqrt{15}}{10}, \quad ~~
\xi_2 = \eta_2 = 0.
\end{equation*}

In order to make our remapping method \eqref{2D-semi} positivity-preserving, we apply the $4 \times 4$-point tensor product Gauss-Lobatto quadrature rule for the area integrals in the proof of positivity, where the quadrature points consist of vertices in the cell interior as well as those on the cell boundaries. 
The weights are 
\begin{equation*}
\omega_1 = \omega_4 = \frac{1}{12},\quad ~~
\omega_2 = \omega_3 = \frac{5}{12},
\end{equation*}
and the quadrature points are
\begin{equation*}
\begin{split}
&\xi_1 = \eta_1 = -\xi_4 = -\eta_4 = - \frac12, \\
&\xi_2 = \eta_2 = -\xi_3 = -\eta_3 = - \frac{\sqrt{5}}{10}.
\end{split}
\end{equation*}
Naturally, the line integrals in \eqref{2D-semi} take the quadrature points on the cell boundaries.




\end{document}